\documentclass[10pt,a4paper]{article}
\usepackage[T1]{fontenc}
\usepackage{lmodern}
\usepackage[margin=27mm]{geometry}
\usepackage{amsmath,amssymb,amsthm,mathtools}
\usepackage{xcolor}
\usepackage[colorlinks=true,linkcolor=blue!45!black,citecolor=blue!45!black,urlcolor=blue!45!black]{hyperref}

 \usepackage{tikz}
\usetikzlibrary{arrows.meta}

\allowdisplaybreaks[2]
\numberwithin{equation}{section}
\newtheorem{theorem}{Theorem}[section]
\newtheorem{lemma}[theorem]{Lemma}
\newtheorem{proposition}[theorem]{Proposition}
\newtheorem{corollary}[theorem]{Corollary}
\theoremstyle{remark}
\newtheorem{remark}[theorem]{Remark}
\newcommand{\R}{\mathbb R}
\renewcommand{\P}{\mathbb P_{\mathrm L}}
\newcommand{\dd}{\,\mathrm d}

\newcommand{\BUC}{\mathrm{BUC}}

\title{Global Existence in Planar
Chemotaxis--Navier--Stokes Systems with Signal Consumption}
\author{%
  Jaewook Ahn\textsuperscript{a,*}, Kyungkeun Kang\textsuperscript{b}, Jihoon Lee\textsuperscript{c}\\[3mm]
  \parbox{.92\textwidth}{\centering\small
    \textsuperscript{a}Department of Mathematics, Dongguk University, Seoul 04620, Republic of Korea\\
    \textsuperscript{b}School of Mathematics \& Computing (Mathematics), Yonsei University, Seoul 03722, Republic of Korea\\
    \textsuperscript{c}Department of Mathematics, Chung-Ang University, Seoul 06974, Republic of Korea\\[2mm]
    \textsuperscript{*}Corresponding author.
    \textit{E-mail addresses:} \texttt{jaewookahn@dgu.ac.kr} (J.~Ahn),
    \texttt{kkang@yonsei.ac.kr} (K.~Kang), \texttt{jhleepde@cau.ac.kr} (J.~Lee)}%
}\date{}

\begin{document}
\maketitle

\begin{abstract}
We establish global existence and uniqueness of classical solutions to the two-dimensional chemotaxis--Navier--Stokes system with signal consumption, both in the whole plane and in arbitrary smoothly bounded domains subject to no-flux boundary conditions for the cell density and signal, together with a no-slip boundary condition for the fluid. The result allows initial data of arbitrary size and requires no monotonicity or structural relation between the chemotactic sensitivity and the consumption rate. In particular, the sensitivity may change sign.

Our proof combines a Liouville argument with a blow-up rescaling at  the times at which the maximal cell density first reaches successively higher levels, under which the fluid component vanishes in the limit. Ancient solutions of the resulting fluid-free system have identically vanishing cell density, which contradicts the nontriviality of the blow-up limit. The Liouville theorem relies on a logarithmic non-concentration estimate at the natural heat scale and a backward adjoint comparison.
\end{abstract}

\section{Introduction}
\label{sec:main}
In the present manuscript we
consider the chemotaxis--Navier--Stokes system
\begin{equation}\label{eq:system}
\begin{cases}
 n_t+u\cdot\nabla n=\Delta n-\nabla\cdot\big(n\chi(c)\nabla c\big),\\
 c_t+u\cdot\nabla c=\Delta c-n\kappa(c),\\
 u_t+(u\cdot\nabla)u=\Delta u-\nabla p+n\nabla\Phi,\\
 \nabla\cdot u=0,
\end{cases}
\end{equation}
in which the cell density \(n=n(x,t)\) responds to gradients of the
signal concentration \(c=c(x,t)\) and consumes the signal at rate
\(n\kappa(c)\), and in which the velocity field \(u=u(x,t)\), with
associated pressure \(p=p(x,t)\), transports both quantities and is
forced by the cell density through a given potential \(\Phi\).

\medskip\noindent
\textbf{Chemotaxis-consumption-fluid model.}\quad
The consumption-type signal evolution in \eqref{eq:system} goes back
to the modeling of oxygen transport and depletion in suspensions of
swimming bacteria by Tuval et al.~\cite{Tuval}. In the whole
plane, global weak solutions were constructed for a
chemotaxis--Stokes variant under smallness conditions
\cite{DuanLorzMarkowich}, and for the full Navier--Stokes coupling
with large initial data under structural assumptions on sensitivity
and consumption \cite{LiuLorz}. Global smooth solutions in the two-dimensional whole space were also obtained by Chae, Kang and Lee \cite{ChaeKangLee}, under monotonicity assumptions on both coefficients and an approximate proportionality condition between the sensitivity and the consumption rate. Results on small-data decay, asymptotic
profiles, regularity criteria and solvability in critical Besov
spaces can be found in \cite{ChaeKangLeeDecay,ChaeKangLeeProfiles,ChaeKangLeeLee,ZhaiYin}. In smoothly bounded convex domains, global classical
solutions for the planar Navier--Stokes coupling were obtained by
Winkler without any smallness assumption on the initial data
\cite[Theorem~1.1]{Winkler}, for suitably regular \(\chi\) and
\(\kappa\) fulfilling \(\chi>0\) on \([0,\infty)\), \(\kappa(0)=0\)
and \(\kappa>0\) on \((0,\infty)\) as well as
\[
 \bigg(\frac{\kappa}{\chi}\bigg)'>0,\qquad
 \bigg(\frac{\kappa}{\chi}\bigg)''\le0
 \qquad\text{and}\qquad
 (\chi\kappa)'\ge0
 \qquad\text{on }[0,\infty),
\]
which play an essential role in the coupled entropy estimates underlying the proof.\\ For results on
stabilization, on the three-dimensional Navier--Stokes coupling and
on related consumption systems we refer to
\cite{AhnKangLee,KangLeeWinkler,WinklerStabilization,WinklerWeakNS,WinklerEventualNS},  and to the survey \cite{LankeitWinkler}. In contrast, our results establish global classical solvability for arbitrarily large initial data without imposing any monotonicity or structural relation between the sensitivity and the consumption rate. Apart from local regularity, the only conditions on these coefficients are the nonnegativity of $\kappa$ and the compatibility condition \(\kappa(0)=0\). The sensitivity $\chi$ may change sign, the
consumption rate $\kappa$ may have positive zeros, and bounded domains $\Omega$ need
not be convex.  

\medskip\noindent
When \(\chi(c)=ac^{-p}\) with \(a>0\) and \(p>0\), the drift can
remain strong as the signal is depleted, and collapse may occur.  Indeed, finite-time blow-up and chemotactic collapse have been demonstrated for certain consumption models with singular sensitivity, even in the absence of fluid coupling. For fully diffusive fluid-free consumption
models, Jin constructed backward self-similar solutions exhibiting
one-dimensional Dirac concentration and higher-dimensional
everywhere blow-up~\cite{Jin2024}, as well as collapse into a
Dirac measure under signal depletion with arbitrary prescribed
positive cell mass~\cite{Jin2026}. These results illustrate the importance of the regularity assumption on $\chi$ near 0.

\medskip\noindent
\textbf{Ancient solutions and blow-up rescaling.}\quad
Ancient solutions, that is, solutions defined on time intervals
extending to \(-\infty\), typically arise as limits of blow-up
rescalings, and Liouville theorems can then be used to rule out the
resulting nontrivial profiles. For the Navier--Stokes equations,
this is reflected in the spatial constancy of bounded planar ancient
solutions~\cite{KNSS}, in the endpoint \(L^\infty_tL^3_x\)
regularity theory~\cite{ESS}, and in the link between local Type~I
singularities and mild bounded ancient solutions~\cite{AlbrittonBarker}. For the semilinear heat equation
\(v_t-\Delta v=v^q\), corresponding developments include the
analysis in similarity variables~\cite{GigaKohn1985,GigaKohn1987}, the classification of positive ancient
solutions fulfilling \(v(x,t)\le K(T-t)^{-\frac1{q-1}}, \,q>1, \) in the
Sobolev-subcritical range~\cite[Corollary~3]{MerleZaag}, the
doubling and rescaling approach linking parabolic Liouville theorems
to universal estimates~\cite{PolacikQuittnerSouplet}, and the
nonexistence of positive entire solutions throughout the
Sobolev-subcritical range~\cite{Quittner}.

The first objective of the present paper is to show that
in the Cauchy problem for \eqref{eq:system} in \(\R^2\times(0,\infty)\)
under the initial conditions
\begin{equation}\label{eq:initial-conditions}
 n(x,0)=n_0(x),\qquad c(x,0)=c_0(x),\qquad u(x,0)=u_0(x),
 \qquad x\in\R^2,
\end{equation}
finite-time singularities do not occur, provided that  
\begin{equation}\label{eq:coefficients}
 \chi\in C^{1,\theta}_{\mathrm{loc}}([0,\infty))\quad \text{ with some } \theta\in(0,1),\qquad
 0\le \kappa\in C^1_{\mathrm{loc}}([0,\infty)),\quad
 \text{and}\quad \kappa(0)=0,
\end{equation}
 that
\begin{equation}\label{eq:Phi}
 \Phi\in C^2(\R^2)
 \quad\text{is such that}\quad \nabla\Phi\in L^\infty(\R^2;\R^2),
\end{equation}
and that
\begin{equation}\label{eq:init}
 \begin{cases}
 n_0\in C_0^\infty(\R^2)\ \text{ and }\ c_0\in C_0^\infty(\R^2)
 \ \text{ are nonnegative,}\\
 u_0\in C_0^\infty(\R^2;\R^2)\ \text{ is such that }\ \nabla\cdot u_0=0.
 \end{cases}
\end{equation}
In this framework, the first of our main results reads as follows.
\begin{theorem}\label{thm:main}
Suppose that \eqref{eq:coefficients}, \eqref{eq:Phi} and
\eqref{eq:init} hold. Then the problem \eqref{eq:system},
\eqref{eq:initial-conditions} possesses a unique global classical solution
  in the sense of
Lemma~\ref{prop:local-continuation}.  Moreover, this solution satisfies
	\[
	n\ge 0,\qquad
	0\le c\le \|c_0\|_{L^\infty(\R^2)}
	\]
	and
	\[
	\int_{\R^2}n(x,t)\dd x
	=\int_{\R^2}n_0(x)\dd x
	\qquad\text{for all }t>0.
	\]
	Furthermore, there exists \(K>0\) such that
	\[
	\|n(\cdot,t)\|_{L^\infty(\R^2)}
	\le K
	\qquad\text{for all }t>0.
	\]
\end{theorem}

\begin{remark}[Relaxation of the initial data assumptions.] The smoothness and compact support requirements in \eqref{eq:init} can be relaxed. More precisely, it is sufficient to assume
\[
\begin{aligned}
&n_0\in L^1(\mathbb R^2)\cap BUC(\mathbb R^2),\
&c_0\in L^1(\mathbb R^2)\cap BUC^1(\mathbb R^2),\
&u_0\in H^1(\mathbb R^2;\mathbb R^2)
\cap BUC(\mathbb R^2;\mathbb R^2),
\end{aligned}
\]
with $n_0,c_0\ge0$ and $\nabla\cdot u_0=0$. Under these weaker assumptions, the conclusion of Theorem~\ref{thm:main} remains valid, with the solution understood as a global mild solution that becomes classical for positive times. This extension requires a corresponding adjustment of the local solvability argument in Lemma \ref{prop:local-continuation} and Appendix~\ref{app:local-proof}, while the subsequent blow-up and Liouville arguments remain unchanged.

\end{remark}

 Our second objective is to extend this result to bounded
domains \(\Omega\subset\R^2\) with smooth boundary, without assuming
convexity. To this end, we supplement \eqref{eq:system}, posed in
\(\Omega\times(0,\infty)\), with no-flux boundary conditions for the cell density
and the signal, the no-slip boundary condition for the velocity, and
initial conditions, that is,
	\begin{equation}\label{eq:bd-problem}
		\begin{cases}
			\partial_\nu c=0,\quad
			\big(\nabla n-n\chi(c)\nabla c\big)\cdot\nu=0,\quad u=0,
			& x\in\partial\Omega,\ t>0,\\[1mm]
			n(x,0)=n_0(x),\quad c(x,0)=c_0(x),\quad u(x,0)=u_0(x),
			& x\in\Omega,
		\end{cases}
	\end{equation}
where \(\nu\) denotes the outward unit normal on \(\partial\Omega\),
and we assume that
\begin{equation}\label{eq:bd-init}
 \begin{cases}
 \Phi\in C^2(\overline\Omega),\quad
 n_0\in C^\infty(\overline\Omega)\ \text{ and }\
 c_0\in C^\infty(\overline\Omega)\ \text{ are nonnegative,}\\
 u_0\in C^\infty(\overline\Omega;\R^2)\ \text{ satisfies }\
 \nabla\cdot u_0=0\ \text{ in }\Omega,\ \text{ and}\\
 \partial_\nu c_0=0,\quad
 \big(\nabla n_0-n_0\chi(c_0)\nabla c_0\big)\cdot\nu=0
 \quad\text{and}\quad u_0=0\quad\text{on }\partial\Omega.
 \end{cases}
\end{equation}
In this setting, the second of our main results reads as follows.

\begin{theorem}\label{thm:bounded-domain}
Let \(\Omega\subset\R^2\) be a bounded domain with smooth boundary and
suppose that  \eqref{eq:coefficients} and \eqref{eq:bd-init} hold. Then
the initial-boundary problem consisting of \eqref{eq:system} and \eqref{eq:bd-problem} admits a unique global classical solution in the sense of
Lemma~\ref{lem:bd-local}. Moreover, this solution satisfies \[
	n\ge 0,\qquad
	0\le c\le \|c_0\|_{L^\infty(\Omega)}
	\]
	and
	\[
	\int_{\Omega}n(x,t)\dd x
	=\int_{\Omega}n_0(x)\dd x
	\qquad\text{for all }t>0.
	\]
	Furthermore, there exists \(K>0\) such that
	\[
	\|n(\cdot,t)\|_{L^\infty(\Omega)}
	\le K
	\qquad\text{for all }t>0.
	\]
\end{theorem}
 
\begin{remark}[Relaxation of the initial data assumptions]
The smoothness assumptions on the initial data
in \eqref{eq:bd-init} can be weakened. More precisely,
it suffices to assume
\[
n_0\in C^0(\overline{\Omega}),\qquad
c_0\in C^1(\overline{\Omega}),\qquad
u_0\in L^4_\sigma(\Omega):=\{\varphi\in L^{4}(\Omega;\R^2)\,|\, \nabla \cdot \varphi=0\,\mbox{ in }\,\Omega\},
\]
where $n_0,c_0\geq 0$ and
$\partial_\nu c_0=0$ on $\partial\Omega$.
No classical boundary compatibility conditions
are required for $n_0$ or $u_0$.
Under these weaker assumptions, the conclusions
of Theorem~\ref{thm:bounded-domain} remain valid, with the solution
understood as a global mild solution that is
classical for positive times.
The local mild-solution construction can be
adapted to these initial data, while the
subsequent blow-up and Liouville arguments
remain unchanged.

\end{remark}

\medskip\noindent
\textbf{Strategy of the proofs.}\quad
Both theorems are proved by contradiction along the same lines, and
we first describe the argument in the whole-plane case. Local
classical solutions exist and can cease to exist at a finite time
\(T_{\max}\) only if \(n\) becomes unbounded
(Lemma~\ref{prop:local-continuation}, with proof given in
Appendix~\ref{app:local-proof}). Assuming that \(T_{\max}<\infty\),
we let \(t_j\) denote the first time at which
\(\|n(\cdot,t)\|_{L^\infty(\R^2)}\) reaches the level \(j\), and
consider
\[
 (N_j,C_j,U_j)(y,s)
 :=\big(\lambda_j^2n,c,\lambda_ju\big)
   \big(x_j+\lambda_jy,t_j+\lambda_j^2s\big),
 \qquad \lambda_j:=j^{-\frac12},
\]
with \(x_j\) being an approximate maximum point of \(n(\cdot,t_j)\),
so that \(0\le N_j\le1\) throughout the rescaled past, while
\(N_j(0,0)\to1\) as \(j\to\infty\). The use of the first hitting times \(t_j\) is crucial. It guarantees a uniform bound for the rescaled density throughout the rescaled past, without requiring any a priori Type I bound on the blow-up rate.

The fluid disappears in this limit. Indeed, since \(n\nabla\Phi\) is
controlled in \(L^1\) by the conserved mass, splitting off the
corresponding linear Stokes response shows that \(u\) belongs to
\(L^4\) in space-time up to \(T_{\max}\)
(Lemma~\ref{lem:finite-fluid-l4}). As this norm is invariant under
the planar rescaling, estimates for the Oseen kernel yield uniform
convergence \(U_j\to0\) in \(\R^2\times(-T,0)\) for each \(T>0\)
(Lemma~\ref{lem:rescaled-fluid-uniformly-zero}). In the limit we thus
obtain a bounded nonzero ancient solution \((N,C)\) of the fluid-free
system
\[
 N_t=\Delta N-\nabla\cdot\big(N\chi(C)\nabla C\big),\qquad
 C_t=\Delta C-N\kappa(C),
 \qquad x\in\R^2,\ t<0,
\]
which has uniformly bounded density mass (Lemma~\ref{lem:ancient-limit}).

The core of our analysis shows that every bounded nonnegative ancient solution of the limiting system with uniformly bounded density mass must satisfy \(N\equiv0\) (Proposition~\ref{thm:ancient-liouville} and
Corollary~\ref{cor:weak-liouville}). For \(T\ge1\), we split
\(C=H-Z\) on \([-3T,-T]\) into a solution \(H\) of the heat equation
and a consumption potential \(Z\) for which
\(\int_{-3T}^{-T}\int_{\R^2}|\nabla Z|^2\dd x\dd t\) grows at most
linearly in \(T\) (Lemma~\ref{lem:ancient-signal-splitting}). An
identity for \(\ln(1+TN)\) then provides \(\Gamma_0>0\) independent
of \(T\) such that
\[
 \frac1T\int_{-2T}^{-T}\int_{\R^2}
 \big|\nabla\ln(1+TN)\big|^2\dd x\dd t\le\Gamma_0
\]
(Lemma~\ref{lem:ancient-log-budget}), whence the subcritical
Adachi--Tanaka inequality~\cite{AdachiTanaka} shows that on average
over \((-2T,-T)\), only a small portion of the mass is located where
\(N\) exceeds a large multiple of \(T^{-1}\)
(Lemma~\ref{lem:ancient-log-concentration}). Consequently, there are
\(\Lambda\ge2\) and times \(t_T\in[-2T,-T]\) such that
\(\mu_T:=\min\{N(\cdot,t_T),\Lambda/T\}\) carries at least half of
the mass, and such that for the heat evolution
\(\varrho_T(\cdot,t):=e^{(t-t_T)\Delta}\mu_T\), the weighted drift energy
\(\int_{t_T}^0\int_{\R^2}\varrho_T|\chi(C)\nabla C|^2\dd x\dd t\)
remains bounded as \(T\to\infty\), with this bound obtained by applying the signal decomposition
once more on \([2t_T,0]\) (Lemma~\ref{lem:ancient-subdensity}). A backward adjoint test finally
compares \(\varrho_T(\cdot,0)\) with \(N(\cdot,0)\) through a
relative-entropy type inequality. Since \(\varrho_T(\cdot,0)\)
escapes every fixed ball as \(T\to\infty\), whereas \(N(\cdot,0)\) is
a fixed integrable function, this leads to a contradiction
(Section~\ref{subsec:ancient-proof}). This argument uses neither a
density power larger than one nor any relation between \(\chi\) and
\(\kappa\), and it requires no spatial moments or tightness
properties of the ancient trajectory.

In bounded domains, the same sequence of steps is followed
	(Lemma~\ref{lem:bd-local}--Lemma~\ref{lem:bd-limit}, with the proof
	of Lemma~\ref{lem:bd-local} given in
	Appendix~\ref{app:bd-local-proof}), with two modifications.
	Firstly, the rescaled velocity is only shown to be small in
	\(L^\infty((-T,0);L^4(\Omega_j))\), which is nevertheless
	sufficient for compactness of the rescaled scalars up to the
	hitting time and the boundary, thanks to semigroup estimates
	that are uniform on the dilated domains
	(Lemma~\ref{lem:bd-semigroups} and
	Lemma~\ref{lem:neumann-kernel}).
	Secondly, when the distance of the maximum point \(x_j\) to
	\(\partial\Omega\) is of order at most \(\lambda_j\),
	the limiting domain is a half-plane, and the limiting
	scalar solution is extended to all of \(\R^2\) by an even
	reflection performed at the level of the weak formulation,
	before invoking classical regularity theory
	(Lemma~\ref{lem:bd-limit}).

\section{Preliminaries. Local solvability and extensibility}
\label{sec:kernels}
For the whole space problem, we abbreviate
\begin{equation}\label{eq:mb}
 m_0:=\int_{\R^2}n_0\dd x,\quad
 b:=\|c_0\|_{L^\infty(\R^2)},\quad
 \chi_b:=\max_{\xi\in[0,b]}|\chi(\xi)|
 \quad\text{and}\quad
 \kappa_b:=\max_{\xi\in[0,b]}\kappa(\xi).
\end{equation}

\subsection{Heat and Stokes kernels in the plane}
\label{subsec:kernels}

Let us first collect some elementary properties of the kernels to be
used throughout the sequel. For \(t>0\) we let
\[
 G_t(x):=(4\pi t)^{-1}e^{-\frac{|x|^2}{4t}},
 \qquad x\in\R^2,
\]
denote the Gauss kernel, so that the heat semigroup
\((e^{t\Delta})_{t\ge0}\) on \(\R^2\) is represented according to
\(e^{t\Delta}\varphi=G_t*\varphi\). Moreover, we let \(\P\) denote the
Leray projection, with Fourier symbol
\(I-\frac{\xi\otimes\xi}{|\xi|^2}\), and for \(t>0\) we let
\(\mathbb G_t=((\mathbb G_t)_{ik})_{i,k\in\{1,2\}}\) denote the
kernel of \(e^{t\Delta}\P\), that is, the Oseen kernel given by
\[
 (\mathbb G_t)_{ik}:=\delta_{ik}G_t+
       \int_t^\infty \partial_i\partial_k G_\sigma\dd\sigma,
 \qquad i,k\in\{1,2\}.
\]
Finally, we fix \(\eta\in C_0^\infty(\R^2)\) such that
\(0\le\eta\le1\) in \(\R^2\), that \(\eta\equiv1\) in \(B_1(0)\) and
\(\eta\equiv0\) in \(\R^2\setminus B_2(0)\), and for \(R>0\) we let
\(\eta_R(x):=\eta(\frac xR)\), \(x\in\R^2\), noting that then with
some \(K_\eta>0\) we have
\begin{equation}\label{eq:cutoff}
 \|\nabla\eta_R\|_{L^\infty(\R^2)}\le\frac{K_\eta}{R}
 \qquad\text{and}\qquad
 \|\Delta\eta_R\|_{L^\infty(\R^2)}\le\frac{K_\eta}{R^2}
 \qquad\text{for all }R>0.
\end{equation}
The following statement summarizes those features of the above
kernels, as well as a planar interpolation inequality, on which our
subsequent analysis will rely.

\begin{lemma}\label{lem:kernels}
\begin{itemize}
\item[i)]
For all \(k\in\{0,1,2,\dots\}\) and \(r\in[1,\infty]\) there exists
\(K(k,r)>0\) such that
\begin{equation}\label{eq:heat-kernel}
 \|\nabla^k G_t\|_{L^r(\R^2)}\le K(k,r)\,t^{-\frac k2-1+\frac1r}
 \qquad\text{for all }t>0,
\end{equation}
and for each \(\gamma\in(0,1)\) one can find \(K(\gamma)>0\)
fulfilling
\begin{equation}\label{eq:kernel-shift}
 \|\nabla G_t(\cdot+z)-\nabla G_t\|_{L^1(\R^2)}
 \le K(\gamma)|z|^\gamma t^{-\frac{1+\gamma}2}
 \qquad\text{for all \(z\in\R^2\) and }t>0.
\end{equation}
Moreover, there exists \(K_0\ge1\) such that
\begin{equation}\label{eq:ancient-heat-constant}
 \|\nabla G_t\|_{L^1(\R^2)}\le K_0t^{-\frac12}
 \qquad\text{and}\qquad
 \int_{\R^2} G_t(z)|z|\dd z\le K_0t^{\frac12}
 \qquad\text{for all }t>0.
\end{equation}
\item[ii)]
For all \(r\in(1,\infty]\) there exists \(K(r)>0\) such that
\begin{equation}\label{eq:oseen}
 \|\mathbb G_t\|_{L^r(\R^2)}\le K(r)\,t^{-1+\frac1r}
 \qquad\text{for all }t>0,
\end{equation}
and for all \(k\in\{1,2,\dots\}\) and \(r\in[1,\infty]\) one can
find \(K(k,r)>0\) satisfying
\begin{equation}\label{eq:oseen-derivatives}
 \|\nabla^k\mathbb G_t\|_{L^r(\R^2)}
 \le K(k,r)\,t^{-\frac k2-1+\frac1r}
 \qquad\text{for all }t>0.
\end{equation}
Furthermore,
\begin{equation}\label{eq:oseen-l2}
 \|e^{t\Delta}\P\varphi\|_{L^2(\R^2)}\le\|\varphi\|_{L^2(\R^2)}
 \qquad\text{for all \(\varphi\in L^2(\R^2;\R^2)\) and }t>0.
\end{equation}
\item[iii)]
There exists \(K>0\) such that
\begin{equation}\label{eq:planar-l4}
 \|\varphi\|_{L^4(\R^2)}^4
 \le K\|\varphi\|_{L^2(\R^2)}^2\|\nabla\varphi\|_{L^2(\R^2)}^2
 \qquad\text{for all }\varphi\in W^{1,2}(\R^2).
\end{equation}
\end{itemize}
\end{lemma}

\begin{proof}
The estimates in \eqref{eq:heat-kernel} and
\eqref{eq:ancient-heat-constant} directly result from the scaling
properties of the Gauss kernel, whereas \eqref{eq:kernel-shift}
follows by interpolation between the inequalities
\(\|\nabla G_t(\cdot+z)-\nabla G_t\|_{L^1(\R^2)}
\le2\|\nabla G_t\|_{L^1(\R^2)}\) and
\(\|\nabla G_t(\cdot+z)-\nabla G_t\|_{L^1(\R^2)}
\le|z|\cdot\|\nabla^2G_t\|_{L^1(\R^2)}\), using 
\eqref{eq:heat-kernel}. As the integral defining \(\mathbb G_t\)
converges in \(L^r(\R^2)\) for each \(r\in(1,\infty]\), and after one or more
further spatial differentiations also in \(L^1(\R^2)\), both
\eqref{eq:oseen} and \eqref{eq:oseen-derivatives} follow by
applying \eqref{eq:heat-kernel} under the integral, while
\eqref{eq:oseen-l2} is a consequence of Plancherel's theorem.
Finally, \eqref{eq:planar-l4} is the two-dimensional version of the
Ladyzhenskaya inequality.
\end{proof}

We remark that in the whole-space arguments below, the Stokes response will always be
estimated through the kernel \(\mathbb G_t\) itself, rather than by
applying the Leray projection separately in an endpoint space. For
instance, the inclusion \(\mathbb G_t\in L^4(\R^2)\) asserted by
\eqref{eq:oseen} directly yields an \(L^1\)-\(L^4\) estimate for
\(e^{t\Delta}\P\) by means of Young's inequality.

\subsection{Local solvability and an extensibility criterion}
\label{sec:local}

By means of a straightforward adaptation of well-established fixed
point arguments, the Cauchy problem for \eqref{eq:system} can be seen
to admit local solutions which can be extended as long as the density component remains bounded in \(L^\infty\). Let
\(\BUC(\R^2)\) denote the space of all bounded and uniformly
continuous functions on \(\R^2\), and let \(\BUC^1(\R^2)\) consist
of all functions which together with their first-order derivatives
belong to \(\BUC(\R^2)\). Solutions will be understood in the
following mild sense: Given \(a\ge0\) and \(h>0\), we call a triple
\((n,c,u)\) of functions which have the regularity properties in
\eqref{eq:local-class} below, with \([0,T_{\max})\) replaced by
\([a,a+h]\), and which satisfy \(\nabla\cdot u=0\), a mild solution
of \eqref{eq:system} on \([a,a+h]\) if
\begin{align}
 n(\cdot,t)&=e^{(t-a)\Delta}n(\cdot,a)-\int_a^t\nabla\cdot
   e^{(t-\sigma)\Delta}\big[n(u+\chi(c)\nabla c)\big](\cdot,\sigma)
   \dd\sigma,
   \label{eq:local-mild-n}\\
 c(\cdot,t)&=e^{(t-a)\Delta}c(\cdot,a)-\int_a^t e^{(t-\sigma)\Delta}
   \big[u\cdot\nabla c+n\kappa(c)\big](\cdot,\sigma)\dd\sigma
   \qquad\text{and}
   \label{eq:local-mild-c}\\
 u(\cdot,t)&=e^{(t-a)\Delta}u(\cdot,a)
   -\int_a^t \nabla\mathbb G_{t-\sigma}*(u\otimes u)(\cdot,\sigma)
   \dd\sigma
   +\int_a^t \mathbb G_{t-\sigma}*(n\nabla\Phi)(\cdot,\sigma)
   \dd\sigma
   \label{eq:local-mild-u}
\end{align}
for all \(t\in[a,a+h]\), where the tensor contraction in
\eqref{eq:local-mild-u} represents
\(e^{(t-\sigma)\Delta}\P\nabla\cdot(u\otimes u)\).

\begin{lemma}\label{prop:local-continuation}
Assume \eqref{eq:coefficients}, \eqref{eq:Phi} and \eqref{eq:init}. Then there exist
\(T_{\max}\in(0,\infty]\) and a uniquely determined triple
\((n,c,u)\) of functions
\begin{equation}\label{eq:local-class}
 \begin{cases}
 n\in C^0\big([0,T_{\max});L^1(\R^2)\cap\BUC(\R^2)\big),\\
 c\in C^0\big([0,T_{\max});L^1(\R^2)\cap\BUC^1(\R^2)\big),\\
 u\in C^0\big([0,T_{\max});L^2(\R^2;\R^2)\cap\BUC(\R^2;\R^2)\big)
 \end{cases}
\end{equation}
which solve \eqref{eq:system}, \eqref{eq:initial-conditions} in the
 sense of
\eqref{eq:local-mild-n}--\eqref{eq:local-mild-u}, and satisfy $n,c\in  C^{2,1} (\R^2\times(0,T_{\max}) ) $,  $u\in C^{2,1}\big(\R^2\times(0,T_{\max});\R^2\big)$.
Moreover, \(n\ge0\) and \(0\le c\le b\) in
\(\R^2\times(0,T_{\max})\),  
\begin{equation}\label{eq:local-mass}
 \int_{\R^2}n(x,t)\dd x=m_0
 \qquad\text{for all }t\in(0,T_{\max}),
\end{equation}
\begin{equation}\label{eq:local-cmass}
 \int_{\R^2}c(x,t)\dd x
 +\int_0^t\int_{\R^2}n\kappa(c)\dd x\dd\sigma
 =\int_{\R^2}c_0\dd x
 \qquad\text{for all }t\in(0,T_{\max}),
\end{equation}
and
\begin{equation}\label{eq:local-continuation}
 \text{if \(T_{\max}<\infty\),\quad then\quad}
 \limsup_{t\nearrow T_{\max}}\|n(\cdot,t)\|_{L^\infty(\R^2)}=\infty.
\end{equation}
\end{lemma}

The proof of Lemma~\ref{prop:local-continuation} is given in
Appendix~\ref{app:local-proof}.

\section{Vanishing of the fluid in backward rescalings}
\label{sec:fluid-vanishes}
The following two lemmas explain why the fluid component will
disappear in the rescaling procedure to be performed in
Section~\ref{sec:reduction}. The conserved mass of
\(n\) alone is sufficient to control the velocity field up to a
finite maximal existence time, in a space-time norm which in the
plane is invariant under the natural parabolic scaling.

\begin{lemma}\label{lem:finite-fluid-l4}
Suppose that \(T_{\max}<\infty\). Then there exists \(K>0\)  depending on $ T_{\max}$, $m_0\|\nabla\Phi\|_{L^\infty(\R^2)}$, and $\|u_0\|_{L^2(\R^2)}$
 such
that
\begin{equation}\label{eq:fluid-l2}
 \|u(\cdot,t)\|_{L^2(\R^2)}\le K
 \qquad\text{for all }t\in(0,T_{\max}),
\end{equation}
\begin{equation}\label{eq:fluid-l4}
 \int_0^{T_{\max}}\int_{\R^2}|u(x,t)|^4\dd x\dd t\le K.
\end{equation}
\end{lemma}

\begin{proof}
Writing \(f:=n\nabla\Phi\), we separate the linear Stokes response
to this force from a nonlinear remainder by letting
\[
 w(\cdot,t):=\int_0^te^{(t-\sigma)\Delta}\P f(\cdot,\sigma)\dd\sigma
 \qquad\text{and}\qquad
 v(\cdot,t):=u(\cdot,t)-w(\cdot,t),
 \qquad t\in[0,T_{\max}).
\]
Since \eqref{eq:oseen} and Young's inequality show that
\(e^{t\Delta}\P\) maps \(L^1(\R^2;\R^2)\) into \(L^2(\R^2;\R^2)\) and
into \(L^4(\R^2;\R^2)\), with norms controlled by multiples of
\(t^{-\frac12}\) and \(t^{-\frac34}\), respectively, and since
\(\|f(\cdot,t)\|_{L^1(\R^2)}\le m_0\|\nabla\Phi\|_{L^\infty(\R^2)}\)
for all \(t\in(0,T_{\max})\) by \eqref{eq:local-mass}, we can find
\(k_1>0\) such that
\begin{equation}\label{eq:fluid-w}
 \|w(\cdot,t)\|_{L^2(\R^2)}\le k_1t^\frac12
 \qquad\text{and}\qquad
 \|w(\cdot,t)\|_{L^4(\R^2)}\le k_1t^\frac14
 \qquad\text{for all }t\in(0,T_{\max}).
\end{equation}
Now both \(v\) and \(w\) are divergence free, and subtracting the
Stokes equation for \(w\) from the third equation in
\eqref{eq:system} shows that
\[
 v_t-\Delta v+\P\nabla\cdot\big((v+w)\otimes(v+w)\big)=0
 \quad\text{in }\R^2\times(0,T_{\max})
 \qquad\text{and}\qquad v(\cdot,0)=u_0.
\]
We test this by \(v\) and observe that the contributions of the
self-advection term and of the advection of \(v\) by \(w\) vanish,
and that in the remaining cross term an integration by parts
transfers the derivative from \(w\) to \(v\). Therefore,
\[
 \frac12\frac{\dd}{\dd t}\int_{\R^2}|v|^2\dd x
 +\int_{\R^2}|\nabla v|^2\dd x
 \le\|w\|_{L^4(\R^2)}\|v\|_{L^4(\R^2)}\|\nabla v\|_{L^2(\R^2)}
 +\|w\|_{L^4(\R^2)}^2\|\nabla v\|_{L^2(\R^2)}
\]
for all \(t\in(0,T_{\max})\), so that by \eqref{eq:planar-l4} and Young's inequality we obtain
\(k_2>0\) fulfilling
\begin{equation}\label{eq:fluid-v-ode}
 \frac{\dd}{\dd t}\int_{\R^2}|v|^2\dd x
 +\int_{\R^2}|\nabla v|^2\dd x
 \le k_2\|w\|_{L^4(\R^2)}^4\cdot
 \bigg\{1+\int_{\R^2}|v|^2\dd x\bigg\}
 \qquad\text{for all }t\in(0,T_{\max}).
\end{equation}
Here we note that this testing procedure is justified, because for
each \(T\in(0,T_{\max})\) we know that
\(f\in L^2(\R^2\times(0,T))\), whence
\(w\in L^2((0,T);W^{1,2}(\R^2))\) by a linear energy estimate, and
because the regularity properties of \(u\) asserted by Step~3 in
the proof of Lemma~\ref{prop:local-continuation} in
Appendix~\ref{app:local-proof}, together with \eqref{eq:planar-l4},
ensure that
\(u\otimes u\in L^2(\R^2\times(0,T))\), and that thus
\(v_t\in L^2((0,T);(W^{1,2}(\R^2))^\star)\).

As \eqref{eq:fluid-w} warrants integrability of
\(\|w\|_{L^4(\R^2)}^4\) over the full interval \((0,T_{\max})\), an
application of Gronwall's lemma to \eqref{eq:fluid-v-ode} yields
\(k_3>0\) such that
\[
 \int_{\R^2}|v(x,t)|^2\dd x\le k_3
 \quad\text{for all }t\in(0,T_{\max})
 \qquad\text{and}\qquad
 \int_0^{T_{\max}}\int_{\R^2}|\nabla v|^2\dd x\dd t\le k_3,
\]
and that hence also \(v\in L^4(\R^2\times(0,T_{\max}))\) by a second
application of \eqref{eq:planar-l4}. In view of \eqref{eq:fluid-w},
this entails both \eqref{eq:fluid-l2} and \eqref{eq:fluid-l4}.
\end{proof}

By combining \eqref{eq:fluid-l4} with smoothing properties of the Stokes
semigroup, we    show that velocity fields rescaled in a
parabolic manner decay uniformly on fixed
backward time slabs, provided that the correspondingly rescaled
densities remain bounded on every fixed backward time slab.
\begin{lemma}\label{lem:rescaled-fluid-uniformly-zero}
Suppose that \(T_{\max}<\infty\), and let
\((x_j)_{j\in\mathbb N}\subset\R^2\),
\((t_j)_{j\in\mathbb N}\subset(0,T_{\max})\) and
\((\lambda_j)_{j\in\mathbb N}\subset(0,1]\) be such that
\(\lambda_j\to0\) and \(\lambda_j^{-2}t_j\to\infty\) as
\(j\to\infty\). For \(j\in\mathbb N\), let
\begin{equation}\label{eq:fluid-rescaling}
 \begin{cases}
 U_j(y,s):=\lambda_j u(x_j+\lambda_j y,t_j+\lambda_j^2s)
 \qquad\text{and}\\[1mm]
 N_j(y,s):=\lambda_j^2 n(x_j+\lambda_j y,t_j+\lambda_j^2s),
 \end{cases}
 \qquad y\in\R^2,\ s\in(-\lambda_j^{-2}t_j,0],
\end{equation}
and assume that for each \(T>0\) there exist \(j_0(T)\in\mathbb N\)
and \(K(T)>0\) such that
\begin{equation}\label{eq:fluid-N-bound}
 \|N_j\|_{L^\infty(\R^2\times(-T,0))}\le K(T)
 \qquad\text{for all }j\ge j_0(T).
\end{equation}
Then
\begin{equation}\label{eq:fluid-vanishes}
 \|U_j\|_{L^\infty(\R^2\times(-T,0))}\to0
 \quad\text{as }j\to\infty
 \qquad\text{for all }T>0.
\end{equation}
\end{lemma}

\begin{proof}
Fix \(T>0\) and note that   \([-T-3,0]\) is contained
in the rescaled time interval for all sufficiently large \(j\). The
additional time span will be used for two smoothing arguments.

\medskip\noindent
\textbf{Step 1. A small initial slice and a small force.}
Since  the 
\(L^4(\R^2\times(\cdot,\cdot))\)-norm of the velocity is invariant under
the rescaling in \eqref{eq:fluid-rescaling},
Lemma~\ref{lem:finite-fluid-l4} and the absolute continuity of the
integral show that
\[
 \int_{-T-3}^{0}\|U_j(\cdot,s)\|_{L^4(\R^2)}^4\dd s
 =\int_{t_j-\lambda_j^2(T+3)}^{t_j}
 \|u(\cdot,t)\|_{L^4(\R^2)}^4\dd t
 \to0
 \qquad\text{as }j\to\infty,
\]
so that we can pick \(\sigma_j\in[-T-3,-T-2]\) such that
\begin{equation}\label{eq:fluid-initial-slice}
 \|U_j(\cdot,\sigma_j)\|_{L^4(\R^2)}\to0
 \qquad\text{as }j\to\infty.
\end{equation}
The force in the rescaled fluid equation is \(\P f_j\), where
\(f_j(y,s):=\lambda_j N_j(y,s)\nabla\Phi(x_j+\lambda_j y)\), and
since the planar change of variables preserves the mass of the
density, from \eqref{eq:local-mass} and \eqref{eq:fluid-N-bound} we
obtain that
\begin{equation}\label{eq:fluid-force-small}
 \begin{cases}
 \displaystyle
 \sup_{s\in(-T-3,0)}\|f_j(\cdot,s)\|_{L^1(\R^2)}
 \le\lambda_jm_0\|\nabla\Phi\|_{L^\infty(\R^2)},
 \\[3mm]
 \displaystyle
 \sup_{s\in(-T-3,0)}\|f_j(\cdot,s)\|_{L^4(\R^2)}
 \le\lambda_j\|\nabla\Phi\|_{L^\infty(\R^2)}
 m_0^\frac14\cdot\big(K(T+3)\big)^\frac34
 \end{cases}
\end{equation}
for all \(j\ge j_0(T+3)\), because
\(\|N_j\|_{L^4(\R^2)}^4\le\|N_j\|_{L^\infty(\R^2)}^3
\|N_j\|_{L^1(\R^2)}\). Thus, both these quantities tend to zero as
\(j\to\infty\).

\medskip\noindent
\textbf{Step 2. Propagation of the smallness in \(L^4\).}
According to Lemma~\ref{lem:kernels} and Young's inequality, both
the action of \(e^{t\Delta}\P\nabla\cdot\) from \(L^2\) into
\(L^4\) and that of \(e^{t\Delta}\P\) from \(L^1\) into \(L^4\) are
controlled by multiples of \(t^{-\frac34}\). Therefore, the mild
formulation of the rescaled fluid equation yields \(k_1>0\) such
that
\[
 \|U_j(\cdot,s)\|_{L^4(\R^2)}
 \le\varepsilon_j
 +k_1\int_{\sigma_j}^s(s-\sigma)^{-\frac34}
 \|U_j(\cdot,\sigma)\|_{L^4(\R^2)}^2\dd\sigma
 \qquad\text{for all }s\in[\sigma_j,0]
\]
with
\[
 \varepsilon_j:=\frac1j+\|U_j(\cdot,\sigma_j)\|_{L^4(\R^2)}
 +4k_1(T+3)^\frac14
 \sup_{s\in(-T-3,0)}\|f_j(\cdot,s)\|_{L^1(\R^2)},
\]
where \(\varepsilon_j\to0\) as \(j\to\infty\) by
\eqref{eq:fluid-initial-slice} and \eqref{eq:fluid-force-small}.
Consequently,
\[
X_j(s):=\sup_{\sigma\in[\sigma_j,s]}
\|U_j(\cdot,\sigma)\|_{L^4(\R^2)}, \qquad s\in[\sigma_j,0],
\]
 satisfies
\[
 X_j(s)\le\varepsilon_j+4k_1(T+3)^\frac14X_j^2(s)
 \qquad\text{for all }s\in[\sigma_j,0].
\]
As \(X_j(\sigma_j)\le\varepsilon_j\), and as for all sufficiently
large \(j\) the right-hand side of the
	above inequality is strictly smaller than
	\(2\varepsilon_j\) whenever \(X_j(s)=2\varepsilon_j\), by continuity of \(X_j\) we conclude that
\begin{equation}\label{eq:fluid-l4-small}
 \sup_{s\in[\sigma_j,0]}\|U_j(\cdot,s)\|_{L^4(\R^2)}
 \le2\varepsilon_j
 \qquad\text{for all sufficiently large }j.
\end{equation}
 \medskip\noindent
\textbf{Step 3. Smoothing from \(L^4\) to \(L^\infty\).}
We first apply the mild formula in \(L^8(\R^2)\). For
\(s\ge-T-1\), the time distance from \(\sigma_j\) is at least one,
so that the contribution of the initial data is controlled by a
multiple of \(\|U_j(\cdot,\sigma_j)\|_{L^4(\R^2)}\), while for the
tensor and for the force, the respective \(L^2\)-\(L^8\) and
\(L^1\)-\(L^8\) kernel bounds both involve the integrable time
factor \(t^{-\frac78}\). Thus, \eqref{eq:fluid-initial-slice},
\eqref{eq:fluid-force-small} and \eqref{eq:fluid-l4-small} guarantee
that
\begin{equation}\label{eq:fluid-l8-small}
 Y_j:=\sup_{s\in[-T-1,0]}\|U_j(\cdot,s)\|_{L^8(\R^2)}\to0
 \qquad\text{as }j\to\infty.
\end{equation}
Restarting the mild formula at the time \(a:=-T-1\), by means of
Lemma~\ref{lem:kernels} and Young's inequality we thereupon find
\(k_2>0\) such that
\begin{align*}
 \|U_j(\cdot,s)\|_{L^\infty(\R^2)}
 &\le k_2(s-a)^{-\frac18}\|U_j(\cdot,a)\|_{L^8(\R^2)}
 +k_2\int_a^s(s-\sigma)^{-\frac34}
 \|U_j(\cdot,\sigma)\|_{L^8(\R^2)}^2\dd\sigma\\
 &\quad+k_2\int_a^s(s-\sigma)^{-\frac14}
 \|f_j(\cdot,\sigma)\|_{L^4(\R^2)}\dd\sigma\\
 &\le k_2Y_j+4k_2(T+1)^\frac14Y_j^2
 +\frac{4k_2}{3}(T+1)^\frac34
 \sup_{\sigma\in(-T-3,0)}\|f_j(\cdot,\sigma)\|_{L^4(\R^2)}
\end{align*}
for all \(s\in[-T,0]\), because \(s-a\ge1\) for any such \(s\). By
\eqref{eq:fluid-l8-small} and \eqref{eq:fluid-force-small}, this
shows \eqref{eq:fluid-vanishes}.
\end{proof}

\section{ 
Proof of Theorem~\texorpdfstring{\ref{thm:main}}{1.1}}
\label{sec:ancient-liouville}

\subsection{Liouville property.
Mass conservation and a signal decomposition}
\label{subsec:ancient-statement}
  We first establish a Liouville theorem for the fluid-free system arising in the blow-up limit. Under the hypotheses stated below, every bounded nonnegative ancient solution with uniformly bounded density mass has identically zero density.

The main step in this direction
will consist in finding, arbitrarily far in the past, a fixed
positive amount of mass whose free heat evolution has bounded weighted drift energy. This mass will be obtained from a logarithmic concentration
estimate, and a backward adjoint test will thereafter compare its
heat evolution with the terminal density. 

As our reasoning will only
rely on boundedness of the sensitivity and on nonnegativity and
boundedness of the consumption term, together with a uniform spatial \(L^1\) bound for the latter, we formulate the essential part
of our result for a slightly more general class of systems.

\begin{proposition}\label{thm:ancient-liouville}
Let \(b\ge0\) and \(\chi_\star \ge0\), and suppose that \(N\) and \(C\) are
bounded and nonnegative functions on \(\R^2\times(-\infty,0]\) which
form a classical solution of
\begin{equation}\label{eq:ancient-general-system}
 \begin{cases}
 N_t=\Delta N-\nabla\cdot(NV),\\
 C_t=\Delta C-F,
 \end{cases}
 \qquad x\in\R^2,\ t\le0,
 \qquad\text{with}\quad V= A(x,t)\nabla C,
\end{equation}
where \(A\) and \(F\) are functions on \(\R^2\times(-\infty,0]\)
such that \(| A |\le  \chi_\star \), that \(F\) is nonnegative and bounded,
that \(C\le b\) in \(\R^2\times(-\infty,0]\), and that
\begin{equation}\label{eq:ancient-hypotheses}
 \sup_{t\le0}\int_{\R^2}N(x,t)\dd x<\infty
 \qquad\text{and}\qquad
 M_F:=\sup_{t\le0}\int_{\R^2}F(x,t)\dd x<\infty.
\end{equation}
Assume moreover that \(V\) is locally H\"older continuous in
\(\R^2\times(-\infty,0]\) and continuously differentiable with
respect to \(x\in\R^2\), with \(\nabla V\) being bounded on compact
subsets of \(\R^2\times(-\infty,0]\). Then
\[
N\equiv0.
\]
In particular, if \( A =\chi(C)\) and \(F=N\kappa(C)\) with  \(\chi\) and \(\kappa\) satisfying \eqref{eq:coefficients},
 then the above requirements on \(A\) and \(F\) are fulfilled with
\(\chi_\star:=\max_{\xi\in[0,b]}|\chi(\xi)|\), the second property in
\eqref{eq:ancient-hypotheses} being implied by the first, so that if
\(V\) has the above regularity properties, then \(N\equiv0\), and
\(C\) is constant.
\end{proposition}

The proof of Proposition \ref{thm:ancient-liouville} will be given in
Section~\ref{subsec:ancient-proof}. In preparing this, throughout
Section~\ref{subsec:ancient-statement},
Section~\ref{subsec:ancient-log} and
Section~\ref{subsec:ancient-proof} we shall assume that \(b\),
\( \chi_\star \), \(N\), \(C\), \(V\), \( A \), \(F\) and \(M_F\) are as in
the first part of Proposition~\ref{thm:ancient-liouville}, and we
  let \(K_0\) and \((\eta_R)_{R>0}\) be as in
\eqref{eq:ancient-heat-constant} and \eqref{eq:cutoff}.

Let us first derive a global bound for the drift which, besides
implying conservation of mass, will justify all spatial cut-off
arguments to be performed below.

\begin{lemma}\label{lem:ancient-mass}
Let
\begin{equation}\label{eq:ancient-KV}
 K_V:= \chi_\star  K_0\cdot
 \big\{b+2\|F\|_{L^\infty(\R^2\times(-\infty,0))}\big\}.
\end{equation}
Then
\begin{equation}\label{eq:ancient-drift-bound}
  \chi_\star \|\nabla C(\cdot,t)\|_{L^\infty(\R^2)}\le K_V
 \qquad\text{and}\qquad
 \|V(\cdot,t)\|_{L^\infty(\R^2)}\le K_V
 \qquad\text{for all }t\le0.
\end{equation}
Moreover, there exists \(M\ge0\) such that
\begin{equation}\label{eq:ancient-mass}
 \int_{\R^2}N(x,t)\dd x=M
 \qquad\text{for all }t\le0,
\end{equation}
and \(N\) belongs to \(C^0((-\infty,0];L^1(\R^2))\).
\end{lemma}

\begin{proof}
According to the second equation in
\eqref{eq:ancient-general-system}, for each \(t\le0\) we have
\[
 C(\cdot,t)=e^{\Delta}C(\cdot,t-1)
 -\int_{t-1}^te^{(t-\sigma)\Delta}F(\cdot,\sigma)\dd\sigma,
\]
so that \eqref{eq:ancient-heat-constant} and the inequality
\(0\le C\le b\) imply that
\begin{align*}
 \|\nabla C(\cdot,t)\|_{L^\infty(\R^2)}
 &\le\|\nabla G_1\|_{L^1(\R^2)}\cdot b
 +\|F\|_{L^\infty(\R^2\times(-\infty,0))}
 \int_0^1\|\nabla G_\sigma\|_{L^1(\R^2)}\dd\sigma\\
 &\le K_0b+2K_0\|F\|_{L^\infty(\R^2\times(-\infty,0))}
 \qquad\text{for all }t\le0,
\end{align*}
and that thus both inequalities in \eqref{eq:ancient-drift-bound}
hold, because \(| A |\le  \chi_\star \).

To verify \eqref{eq:ancient-mass}, we abbreviate
\(k_1:=\sup_{t\le0}\int_{\R^2}N(x,t)\dd x\), and test the first
equation in \eqref{eq:ancient-general-system} by \(\eta_R\) to see
that due to \eqref{eq:cutoff} and \eqref{eq:ancient-drift-bound},
\begin{align}\label{eq:ancient-mass-cutoff}
 \bigg|\int_{\R^2}\eta_RN(\cdot,t_2)\dd x
 -\int_{\R^2}\eta_RN(\cdot,t_1)\dd x\bigg|
 &=\bigg|\int_{t_1}^{t_2}\int_{\R^2}N\Delta\eta_R\dd x\dd t
 +\int_{t_1}^{t_2}\int_{\R^2}NV\cdot\nabla\eta_R\dd x\dd t\bigg|
 \notag\\
 &\le K_\eta k_1\cdot(t_2-t_1)\cdot
 \Big\{\frac1{R^2}+\frac{K_V}{R}\Big\}
\end{align}
whenever \(t_1<t_2\le0\) and \(R>0\). In the limit \(R\to\infty\),
this shows that \(\int_{\R^2}N(x,t)\dd x\) indeed is independent of
\(t\le0\). Since \(N\) is continuous, and since
\(\min\{N(\cdot,t),N(\cdot,t_\star)\}\le N(\cdot,t_\star)\) for all
\(t\le0\) and \(t_\star\le0\), from \eqref{eq:ancient-mass} and the
dominated convergence theorem we moreover obtain that
\[
 \|N(\cdot,t)-N(\cdot,t_\star)\|_{L^1(\R^2)}
 =2M-2\int_{\R^2}\min\big\{N(\cdot,t),N(\cdot,t_\star)\big\}\dd x
 \to0
 \qquad\text{as }t\to t_\star,
\]
which completes the proof.
\end{proof}

A second preparation splits the signal into an old part which solves
the heat equation, and a recent consumption potential. Starting this
decomposition one time interval earlier ensures that the old part
has already diffused when the corresponding estimates are used.

\begin{lemma}\label{lem:ancient-signal-splitting}
Let \(T\ge1\) and \(t_1\le0\), and let \(t_0:=t_1-2T\) as well as
\begin{equation}\label{eq:ancient-signal-splitting}
 H(\cdot,t):=e^{(t-t_0)\Delta}C(\cdot,t_0)
 \qquad\text{and}\qquad
 Z(\cdot,t):=H(\cdot,t)-C(\cdot,t),
 \qquad t\in[t_0,t_1].
\end{equation}
Then \(0\le Z\le H\le b\) in \(\R^2\times[t_0,t_1]\), and
\begin{equation}\label{eq:ancient-V-splitting}
 V= A \nabla H- A \nabla Z
 \qquad\text{in }\R^2\times(t_0,t_1].
\end{equation}
Moreover,
\begin{equation}\label{eq:ancient-Z-energy}
 \int_{t_0}^{t_1}\int_{\R^2}|\nabla Z|^2\dd x\dd t\le2bM_FT
\end{equation}
and
\begin{equation}\label{eq:ancient-old-gradient}
 \|\nabla H(\cdot,t)\|_{L^\infty(\R^2)}\le K_0bT^{-\frac12}
 \qquad\text{for all }t\in[t_1-T,t_1].
\end{equation}
\end{lemma}

\begin{proof}
Since \(Z\) can be represented as
\[
 Z(\cdot,t)=\int_{t_0}^te^{(t-\sigma)\Delta}F(\cdot,\sigma)\dd\sigma
 \qquad\text{for all }t\in[t_0,t_1],
\]
the nonnegativity of \(F\) and \(C\) together with the inequality
\(C\le b\) ensures that \(0\le Z\le H\le b\), while
\eqref{eq:ancient-V-splitting} is obvious from
\eqref{eq:ancient-signal-splitting}. We moreover see that, unlike
  \(C\) itself, the function \(Z\) is spatially integrable,
for the positivity and the mass conservation property of the heat
semigroup imply that
\[
 \|Z(\cdot,t)\|_{L^1(\R^2)}\le(t-t_0)M_F
 \quad\text{and hence}\quad
 \|Z(\cdot,t)\|_{L^2(\R^2)}^2\le b(t-t_0)M_F
 \quad\text{for all }t\in[t_0,t_1].
\]
Now multiplying the identity \(Z_t-\Delta Z=F\) by \(\eta_RZ\), and
using that \(-\int_{\R^2}Z\nabla Z\cdot\nabla\eta_R\dd x
=\frac12\int_{\R^2}Z^2\Delta\eta_R\dd x\) as well as
\(Z(\cdot,t_0)\equiv0\), we obtain that
\begin{align*}
 &\frac12\int_{\R^2}\eta_RZ^2(\cdot,t_1)\dd x
 +\int_{t_0}^{t_1}\int_{\R^2}\eta_R|\nabla Z|^2\dd x\dd t\\
 &\qquad=\int_{t_0}^{t_1}\int_{\R^2}\eta_RFZ\dd x\dd t
 +\frac12\int_{t_0}^{t_1}\int_{\R^2}Z^2\Delta\eta_R\dd x\dd t
 \qquad\text{for all }R>0,
\end{align*}
where by \eqref{eq:cutoff}, the absolute value of the last summand does not exceed \(K_\eta bM_FT^2R^{-2}\). As \(0\le FZ\le bF\), and as
thus the first integral on the right-hand side is bounded by
\(b\cdot M_F\cdot2T\), by means of Fatou's lemma we infer
\eqref{eq:ancient-Z-energy} on letting \(R\to\infty\). Since \(t-t_0\ge T\) for all
\(t\in[t_1-T,t_1]\), the inequality in
\eqref{eq:ancient-old-gradient}   is a direct consequence of
\eqref{eq:ancient-heat-constant} and the fact that
\(0\le C(\cdot,t_0)\le b\).
\end{proof}

 \begin{remark}
The decomposition $C=H-Z$ in Lemma~\ref{lem:ancient-signal-splitting} separates
the old signal, which has undergone sufficient heat
diffusion, from the recent consumption effect.
The main advantage is that these two components
admit complementary estimates:
\[
\|\nabla H\|_{L^\infty}\lesssim T^{-1/2},
\qquad
\int |\nabla Z|^2 \lesssim T.
\]
These estimates are used in two crucial steps.
First, combined with
$\Theta_T^2\leq \min\{1,TN\}$,
they yield the logarithmic gradient estimate
in Lemma~\ref{lem:ancient-log-budget}, which leads to the concentration
estimate in Lemma~\ref{lem:ancient-log-concentration}.
Second, combined with the mass bound and
$\|\varrho_T\|_{L^\infty}\leq \Lambda/T$,
 they provide the  uniform bound for the weighted drift energy 
in Lemma~\ref{lem:ancient-subdensity}, which is essential for the
backward adjoint argument.
In particular, this approach avoids requiring
smallness of $\nabla C$ itself or any special
structural relation between $\chi$ and $\kappa$.
\end{remark}

\subsection{Logarithmic concentration at the heat scale}
\label{subsec:ancient-log}

The recent part of the drift thus enjoys an unweighted space-time
gradient bound, whereas its old part is uniformly small after long
diffusion times and can hence be controlled in combination with the
density mass. The following lemma now shows that both these
estimates can adequately be accommodated by a logarithmic multiplier
adapted to the density scale \(T^{-1}\).

\begin{lemma}\label{lem:ancient-log-budget}
There exists \(\Gamma_0>0\) such that
\begin{equation}\label{eq:ancient-log-gradient-budget}
 \frac1T\int_{-2T}^{-T}\int_{\R^2}
 \big|\nabla\ln\big(1+TN(x,t)\big)\big|^2\dd x\dd t\le\Gamma_0
 \qquad\text{for all }T\ge1.
\end{equation}
\end{lemma}
\begin{proof}
We let $M$ be as in Lemma~\ref{lem:ancient-mass}, fix $T\ge1$ and let  
\begin{equation}\label{eq:ancient-log-definitions}
 v_T:=\ln(1+TN)
 \qquad\text{and}\qquad
 \Theta_T:=\frac{TN}{1+TN},
\end{equation}
noting that then
\begin{equation}\label{eq:ancient-log-mass-bounds}
 0\le v_T\le TN,\quad
 0\le\Theta_T\le\min\{1,TN\}
 \quad\text{and}\quad
 \Theta_T^2\le\min\{1,TN\}
 \quad\text{in }\R^2\times(-\infty,0].
\end{equation}
Since \(\nabla\Theta_T=(1-\Theta_T)\nabla v_T\), from the first
equation in \eqref{eq:ancient-general-system} we obtain the identity
\begin{align}\label{eq:ancient-log-density-identity}
 (\partial_t-\Delta)v_T
 &=|\nabla v_T|^2-\frac{T\nabla\cdot(NV)}{1+TN}\notag\\
 &=-\nabla\cdot(\Theta_TV)+|\nabla v_T|^2
 -\Theta_TV\cdot\nabla v_T
 \qquad\text{in }\R^2\times(-\infty,0],
\end{align}
which by Young's inequality entails that
\begin{equation}\label{eq:ancient-log-density-inequality}
 (\partial_t-\Delta)v_T
 \ge-\nabla\cdot(\Theta_TV)+\frac12|\nabla v_T|^2
 -\frac12\Theta_T^2|V|^2
 \qquad\text{in }\R^2\times(-\infty,0].
\end{equation}
In order to control the rightmost summand herein, we employ
Lemma~\ref{lem:ancient-signal-splitting} with \(t_1:=-T\) to see
that with \(H\) and \(Z\) as accordingly defined on
\(\R^2\times[-3T,-T]\), from \eqref{eq:ancient-old-gradient} and
\eqref{eq:ancient-mass} we obtain that
\begin{equation}\label{eq:ancient-old-weighted}
 \int_{-2T}^{-T}\int_{\R^2}N| A \nabla H|^2\dd x\dd t
 \le  \chi_\star^2  M\int_{-2T}^{-T}
 \|\nabla H(\cdot,t)\|_{L^\infty(\R^2)}^2\dd t
 \le K_0^2 \chi_\star^2 b^2M.
\end{equation}
Using that \(\Theta_T^2\le1\) in estimating the recent potential,
and that \(\Theta_T^2\le TN\) when controlling the old signal part,
from \eqref{eq:ancient-V-splitting}, \eqref{eq:ancient-Z-energy} and
\eqref{eq:ancient-old-weighted} we thus infer that
\begin{align}\label{eq:ancient-log-drift-cost}
 \int_{-2T}^{-T}\int_{\R^2}\Theta_T^2|V|^2\dd x\dd t
 &\le2 \chi_\star^2 \int_{-2T}^{-T}\int_{\R^2}|\nabla Z|^2\dd x\dd t
 +2T\int_{-2T}^{-T}\int_{\R^2}N| A \nabla H|^2\dd x\dd t\notag\\
 &\le\big\{4 \chi_\star^2 bM_F+2K_0^2 \chi_\star^2 b^2M\big\}\cdot T.
\end{align}
We now multiply \eqref{eq:ancient-log-density-inequality} by
\(\eta_R\) and integrate by parts to find that
\begin{align*}
 \frac12\int_{-2T}^{-T}\int_{\R^2}\eta_R|\nabla v_T|^2\dd x\dd t
 &\le\int_{\R^2}\eta_Rv_T(\cdot,-T)\dd x
 -\int_{\R^2}\eta_Rv_T(\cdot,-2T)\dd x\\
 &\quad+\frac12\int_{-2T}^{-T}\int_{\R^2}
 \eta_R\Theta_T^2|V|^2\dd x\dd t\\
 &\quad-\int_{-2T}^{-T}\int_{\R^2}
 \big\{v_T\Delta\eta_R+\Theta_TV\cdot\nabla\eta_R\big\}\dd x\dd t
 \qquad\text{for all }R>0,
\end{align*}
where by \eqref{eq:cutoff}, \eqref{eq:ancient-log-mass-bounds},
\eqref{eq:ancient-mass} and \eqref{eq:ancient-drift-bound},
\[
 \bigg|\int_{-2T}^{-T}\int_{\R^2}
 \big\{v_T\Delta\eta_R+\Theta_TV\cdot\nabla\eta_R\big\}\dd x\dd t
 \bigg|
 \le K_\eta MT^2\cdot\Big\{\frac1{R^2}+\frac{K_V}{R}\Big\}
 \to0
 \qquad\text{as }R\to\infty.
\]
Since \(\int_{\R^2}v_T(\cdot,-T)\dd x\le MT\) by
\eqref{eq:ancient-log-mass-bounds} and \eqref{eq:ancient-mass}, and
since \(v_T\ge0\), in view of Fatou's lemma and
\eqref{eq:ancient-log-drift-cost} this shows that
\[
 \frac12\int_{-2T}^{-T}\int_{\R^2}|\nabla v_T|^2\dd x\dd t
 \le MT+\frac12\big\{4 \chi_\star^2 bM_F+2K_0^2 \chi_\star^2 b^2M\big\}
 \cdot T,
\]
and thereby yields \eqref{eq:ancient-log-gradient-budget} if we let
\(\Gamma_0:=1+2M+4 \chi_\star^2 bM_F+2K_0^2 \chi_\star^2 b^2M\).
\end{proof}

\begin{remark}
The main advantage of the logarithmic gradient
estimate \eqref{eq:ancient-log-gradient-budget} is that it provides control at
the natural heat scale $T^{-1}$ without relying
on a corresponding $L^{1+p}$ estimate for the
density.  Its role is to make the  two-dimensional
Adachi--Tanaka inequality  applicable to $\ln(1+TN)$,
which is how  the non-concentration estimate
\eqref{eq:ancient-log-concentration} will be obtained.
\end{remark}

We note that \eqref{eq:ancient-log-gradient-budget} is an estimate
for a temporal average, and hence does not assert a uniform bound
for \(\|\nabla\ln(1+TN(\cdot,t))\|_{L^2(\R^2)}\) at each individual
time. Our next step will therefore separate those times at which
this gradient is controlled from the remaining ones, whose relative measure is small for a sufficiently large threshold. Here we shall rely on the fact that bounds in \(W^{1,2} (\R^2)\) for a function
control an exponential of its square. More precisely, we  
use   the subcritical Adachi--Tanaka inequality~\cite{AdachiTanaka} according to which there exists
\(K_{AT}>0\) such that
\begin{equation}\label{eq:ancient-adachi-tanaka-normalized}
 \int_{\R^2}\big(e^{2w^2}-1\big)\dd x
 \le K_{AT}\int_{\R^2}w^2\dd x
 \qquad\text{for all \(w\in W^{1,2}(\R^2)\) with }
 \int_{\R^2}|\nabla w|^2\dd x=1.
\end{equation}
In the form to be applied below, the normalization herein can be
relaxed. Indeed, since for each \(\xi\ge0\) the function
\([0,2]\ni\alpha\mapsto e^{\alpha\xi}-1\) is convex and vanishes at
\(\alpha=0\), we have
\[
 e^{\alpha\xi}-1\le\frac\alpha2\cdot\big(e^{2\xi}-1\big)
 \qquad\text{for all \(\alpha\in[0,2]\) and }\xi\ge0.
\]
Therefore, if \(\varphi\in W^{1,2}(\R^2)\setminus\{0\}\) is such that
\(g:=\|\nabla\varphi\|_{L^2(\R^2)}\) satisfies \(g\le1\), then
\(g>0\), and an application of
\eqref{eq:ancient-adachi-tanaka-normalized} to
\(w:=\frac\varphi g\) shows that
\begin{align*}
 \int_{\R^2}\big(e^{2\varphi^2}-1\big)\dd x
 =\int_{\R^2}\big(e^{2g^2w^2}-1\big)\dd x
 &\le g^2\int_{\R^2}\big(e^{2w^2}-1\big)\dd x\\
 &\le g^2K_{AT}\int_{\R^2}w^2\dd x
 =K_{AT}\int_{\R^2}\varphi^2\dd x.
\end{align*}
Consequently,
\begin{equation}\label{eq:ancient-adachi-tanaka}
 \int_{\R^2}\big(e^{2\varphi^2}-1\big)\dd x
 \le K_{AT}\int_{\R^2}\varphi^2\dd x
 \qquad\text{for all \(\varphi\in W^{1,2}(\R^2)\) with }
 \int_{\R^2}|\nabla\varphi|^2\dd x\le1.
\end{equation}

\begin{lemma}\label{lem:ancient-log-concentration}
Let \(M\) and \(\Gamma_0\) be as in Lemma~\ref{lem:ancient-mass}
and Lemma~\ref{lem:ancient-log-budget}, let \(K_{AT}\) be as in
\eqref{eq:ancient-adachi-tanaka}, and let
\(\Gamma_1:=K_{AT}+\Gamma_0\). Then
\begin{equation}\label{eq:ancient-log-concentration}
 \frac1T\int_{-2T}^{-T}\int_{\{N(\cdot,t)>\frac\Lambda T\}}
 N(x,t)\dd x\dd t
 \le\frac{\Gamma_1M}{\ln(1+\Lambda)}
 \qquad\text{for all \(T\ge1\) and }\Lambda\ge2.
\end{equation}
\end{lemma}

\begin{proof}
We fix \(T\ge1\) and \(\Lambda\ge2\), let \(v_T\) be as in
\eqref{eq:ancient-log-definitions}, and abbreviate
\(L:=\ln(1+\Lambda)\). Since
\[
 \frac{\dd}{\dd\xi}\big\{\sqrt\xi-\ln(1+\xi)\big\}
 =\frac{(\sqrt\xi-1)^2}{2\sqrt\xi(1+\xi)}\ge0
 \qquad\text{for all }\xi>0,
\]
we have \(\ln^2(1+\xi)\le\xi\) for all \(\xi\ge0\), so that
\eqref{eq:ancient-mass} implies that
\begin{equation}\label{eq:ancient-log-L2}
 \int_{\R^2}v_T^2(\cdot,t)\dd x
 \le T\int_{\R^2}N(\cdot,t)\dd x=MT
 \qquad\text{for all }t\le0.
\end{equation}
We now compare the gradient energy of \(v_T\) with the same
logarithmic level \(L\) which describes the density superlevel set
in \eqref{eq:ancient-log-concentration}, and let
\[
 S_T:=\bigg\{t\in(-2T,-T)\ \bigg|\
 \int_{\R^2}|\nabla v_T(\cdot,t)|^2\dd x\le L\bigg\}.
\]
Then for each \(t\in S_T\), the function
\(\varphi:=L^{-\frac12}v_T(\cdot,t)\) is admissible in
\eqref{eq:ancient-adachi-tanaka}, whence \eqref{eq:ancient-log-L2}
shows that
\begin{equation}\label{eq:ancient-log-exponential}
 \int_{\R^2}\Big(e^{\frac{2v_T^2(\cdot,t)}L}-1\Big)\dd x
 \le\frac{K_{AT}}L\int_{\R^2}v_T^2(\cdot,t)\dd x
 \le\frac{K_{AT}MT}L
 \qquad\text{for all }t\in S_T.
\end{equation}
As \(\{N(\cdot,t)>\frac\Lambda T\}=\{v_T(\cdot,t)>L\}\), and as
\[
 e^{\frac{2\xi^2}L}-1\ge e^{2\xi}-1
 =(e^\xi-1)(e^\xi+1)\ge e^L(e^\xi-1)
 \qquad\text{for all }\xi>L,
\]
recalling that \(N=T^{-1}(e^{v_T}-1)\) we infer from
\eqref{eq:ancient-log-exponential} that
\begin{equation}\label{eq:ancient-good-time-mass}
 \int_{\{N(\cdot,t)>\frac\Lambda T\}}N(\cdot,t)\dd x
 \le\frac{e^{-L}}T\int_{\R^2}
 \Big(e^{\frac{2v_T^2(\cdot,t)}L}-1\Big)\dd x
 \le\frac{K_{AT}Me^{-L}}L
 \qquad\text{for all }t\in S_T.
\end{equation}
At times belonging to \((-2T,-T)\setminus S_T\), we only use
\eqref{eq:ancient-mass} to estimate the integral under
consideration by \(M\), but the contribution of these times is
small, because the Chebyshev inequality and
\eqref{eq:ancient-log-gradient-budget} guarantee that
\[
 \big|(-2T,-T)\setminus S_T\big|
 \le\frac1L\int_{-2T}^{-T}\int_{\R^2}|\nabla v_T|^2\dd x\dd t
 \le\frac{\Gamma_0T}L.
\]
Together with \eqref{eq:ancient-good-time-mass}, this shows that
\[
 \frac1T\int_{-2T}^{-T}\int_{\{N(\cdot,t)>\frac\Lambda T\}}
 N\dd x\dd t
 \le\frac{K_{AT}Me^{-L}}L
 +\frac MT\cdot\frac{\Gamma_0T}L
 \le\frac{(K_{AT}+\Gamma_0)M}L,
\]
and hence establishes \eqref{eq:ancient-log-concentration}.
\end{proof}

\begin{remark}
The significance of
Lemma~\ref{lem:ancient-log-concentration} is that one can fix
$\Lambda\geq 2$ independently of $T$ such that,
for every $T\geq 1$, there exists
$t_T\in[-2T,-T]$ for which the truncated density
$\displaystyle
\mu_T=\min\left\{N(\cdot,t_T),  \Lambda/T \right\}$
has at least half of the mass of $N(\cdot,t_T)$, that is,
$\int_{\R^2}\mu_T\dd x\ge\frac M2$ with $M$ as in
Lemma~\ref{lem:ancient-mass}, while
satisfying $\|\mu_T\|_{L^\infty}\leq\Lambda/T$.
 This is the starting point of Lemma~\ref{lem:ancient-subdensity},
where the  weighted drift energy of the  free heat evolution of $\mu_T$
is shown to  be bounded uniformly in $T$, as needed in 
the backward adjoint argument  for 
Proposition~\ref{thm:ancient-liouville}.
\end{remark}

Thus, on average over \((-2T,-T)\), only a small part of the mass
can be located above a sufficiently large multiple of \(T^{-1}\),
where the corresponding multiplier can be chosen independently of
how far back in time the considered interval lies. We can now turn
this averaged estimate into a statement on a single subdensity,
by which we mean a function \(\mu\) on \(\R^2\) such that
\(0\le\mu\le N(\cdot,t)\) in \(\R^2\) for some \(t\le0\).

\begin{lemma}\label{lem:ancient-subdensity}
Let \(M\) be as in Lemma~\ref{lem:ancient-mass}. Then there exist
\(\Lambda\ge2\) and \(\Gamma_2\ge0\) with the property that for all
\(T\ge1\) one can find \(t_T\in[-2T,-T]\) such that the functions
given by
\begin{equation}\label{eq:ancient-heat-scale-subdensity}
 \begin{cases}
 \displaystyle
 \mu_T(x):=\min\Big\{N(x,t_T)\,,\,\frac\Lambda T\Big\},
 \qquad & x\in\R^2,
 \qquad\text{and}\\[2mm]
 \varrho_T(\cdot,t):=e^{(t-t_T)\Delta}\mu_T,
 \qquad & t\in[t_T,0],
 \end{cases}
\end{equation}
satisfy
\begin{equation}\label{eq:ancient-subdensity-mass}
 \frac M2\le m_T:=\int_{\R^2}\mu_T\dd x\le M
\end{equation}
as well as
\begin{equation}\label{eq:ancient-subdensity-bounds}
 \int_{\R^2}\varrho_T(x,t)\dd x=m_T
 \qquad\text{and}\qquad
 0\le\varrho_T(\cdot,t)\le\frac\Lambda T
 \qquad\text{for all }t\in[t_T,0]
\end{equation}
and
\begin{equation}\label{eq:ancient-reference-cost}
 \int_{t_T}^0\int_{\R^2}\varrho_T|V|^2\dd x\dd t\le\Gamma_2.
\end{equation}
\end{lemma}

\begin{proof}
Taking \(\Gamma_1\) from Lemma~\ref{lem:ancient-log-concentration},
we fix \(\Lambda\ge2\) large enough such that
\(\frac{\Gamma_1}{\ln(1+\Lambda)}\le\frac12\). Then given
\(T\ge1\), we infer from \eqref{eq:ancient-log-concentration} that
there exists \(t_T\in[-2T,-T]\) such that
\[
 \int_{\{N(\cdot,t_T)>\frac\Lambda T\}}N(\cdot,t_T)\dd x
 \le\frac M2,
\]
and that hence the function \(\mu_T\) defined in
\eqref{eq:ancient-heat-scale-subdensity} satisfies
\(0\le\mu_T\le N(\cdot,t_T)\) and
\[
 \int_{\R^2}\mu_T\dd x
 =M-\int_{\R^2}\Big(N(\cdot,t_T)-\frac\Lambda T\Big)_+\dd x
 \ge M-\int_{\{N(\cdot,t_T)>\frac\Lambda T\}}N(\cdot,t_T)\dd x
 \ge\frac M2,
\]
so that \eqref{eq:ancient-subdensity-mass} holds, whereas
\eqref{eq:ancient-subdensity-bounds} results from the positivity
and mass conservation properties of the heat semigroup, and from
the maximum principle.

To control the drift cost up to the time zero, we apply
Lemma~\ref{lem:ancient-signal-splitting} with \(t_1:=0\) and with
\(T\) replaced by \(|t_T|\ge1\), so that \(t_0=2t_T\), which leaves a
time span of length at least \(|t_T|\) for diffusion before the
interval \([t_T,0]\) begins. With \(H\) and \(Z\) as correspondingly
defined, the estimates in \eqref{eq:ancient-old-gradient} and
\eqref{eq:ancient-Z-energy} then say that
\[
 \|\nabla H(\cdot,t)\|_{L^\infty(\R^2)}^2
 \le\frac{K_0^2b^2}{|t_T|}
 \quad\text{for all }t\in[t_T,0]
 \qquad\text{and}\qquad
 \int_{2t_T}^0\int_{\R^2}|\nabla Z|^2\dd x\dd t\le2bM_F|t_T|.
\]
Using the first identity in \eqref{eq:ancient-subdensity-bounds} in
estimating the old-signal term, and the second property therein
when treating the recent-signal part, from
\eqref{eq:ancient-V-splitting} we thus obtain that
\begin{align*}
 \int_{t_T}^0\int_{\R^2}\varrho_T|V|^2\dd x\dd t
 &\le2 \chi_\star^2 \int_{t_T}^0\int_{\R^2}\varrho_T|\nabla H|^2
 \dd x\dd t
 +2 \chi_\star^2 \int_{t_T}^0\int_{\R^2}\varrho_T|\nabla Z|^2
 \dd x\dd t\\
 &\le2 \chi_\star^2 \cdot\Big\{K_0^2b^2m_T
 +\frac\Lambda T\cdot2bM_F|t_T|\Big\}.
\end{align*}
As \(m_T\le M\) and \(|t_T|\le2T\), this yields
\eqref{eq:ancient-reference-cost} with
\(\Gamma_2:=2 \chi_\star^2 \cdot\{K_0^2b^2M+4bM_F\Lambda\}\), which is
independent of \(T\) although the comparison interval becomes
arbitrarily long as \(T\to\infty\).
\end{proof}

\subsection{A backward adjoint comparison.
Proof of Proposition~\texorpdfstring{\ref{thm:ancient-liouville}}{4.1}}
\label{subsec:ancient-proof}

The heat evolution \(\varrho_T\) found in
Lemma~\ref{lem:ancient-subdensity} spreads out as \(T\to\infty\),
whereas \(N(\cdot,0)\) is a fixed integrable function. Our
derivation of Proposition~\ref{thm:ancient-liouville} will now
compare these two objects by means of a positive solution of the
backward adjoint equation in \(\R^2\times(t_T,0)\), the logarithm of
which satisfies an equation containing a favorably signed square.

\begin{proof}[Proof of Proposition~\ref{thm:ancient-liouville}]
We let \(M\) be as in Lemma~\ref{lem:ancient-mass}, and assume for
contradiction that \(M>0\). For \(T\ge1\), we then take
\(\Lambda\), \(\Gamma_2\), \(t_T\), \(\mu_T\), \(m_T\) and
\(\varrho_T\) from Lemma~\ref{lem:ancient-subdensity}, and recall
that \(0\le\mu_T\le N(\cdot,t_T)\) and \(m_T\ge\frac M2>0\). In the
first three steps, we will show that
\begin{equation}\label{eq:heat-drift-comparison}
 \frac1{m_T}\int_{\R^2}\varrho_T(\cdot,0)\varphi\dd x
 -\ln\bigg\{\frac1{m_T}\int_{\R^2}N(\cdot,0)e^\varphi\dd x\bigg\}
 \le\frac{1}{4m_T}\int_{t_T}^0\int_{\R^2}\varrho_T|V|^2\dd x\dd t
\end{equation}
for all \(T\ge1\) and each \(\varphi\in C^\infty(\R^2)\) which is
bounded together with all its derivatives.

\medskip\noindent
\textbf{Step 1. Construction of a backward test function.}
Given any such \(\varphi\), we let \(h\) denote the solution of
\begin{equation}\label{eq:ancient-adjoint}
 \begin{cases}
 h_t+\Delta h+V\cdot\nabla h=0,
 \qquad & x\in\R^2,\ t\in(t_T,0),\\
 h(x,0)=e^{\varphi(x)},
 \qquad & x\in\R^2,
 \end{cases}
\end{equation}
which can be obtained by a fixed point argument applied to the
problem
\[
 \widehat h(\cdot,\tau)=e^{\tau\Delta}e^\varphi
 +\int_0^\tau e^{(\tau-\sigma)\Delta}
 \big[V(\cdot,-\sigma)\cdot\nabla\widehat h(\cdot,\sigma)\big]
 \dd\sigma,
 \qquad\tau\in[0,|t_T|],
\]
for \(\widehat h(\cdot,\tau):=h(\cdot,-\tau)\): Indeed, since
\(|V|\le K_V\) by Lemma~\ref{lem:ancient-mass}, and since by
\eqref{eq:ancient-heat-constant} the map on the right-hand side
herein, when considered on a time interval of length \(\delta>0\),
has a Lipschitz constant not larger than
\(K_V\cdot(\delta+2K_0\delta^\frac12)\) with respect to the norm
\(\sup_\tau\{\|\widehat h(\cdot,\tau)\|_{L^\infty(\R^2)}
+\|\nabla\widehat h(\cdot,\tau)\|_{L^\infty(\R^2)}\}\), an iteration
yields a bounded solution with bounded gradient on the full
interval \([0,|t_T|]\). The same formula, again combined with
\eqref{eq:ancient-heat-constant}, shows that
\[
 \|\widehat h(\cdot,\tau+\delta)
 -\widehat h(\cdot,\tau)\|_{L^\infty(\R^2)}
 \le K_0\delta^\frac12
 \|\nabla\widehat h(\cdot,\tau)\|_{L^\infty(\R^2)}
 +\delta K_V\sup_{\sigma\in(0,|t_T|)}
 \|\nabla\widehat h(\cdot,\sigma)\|_{L^\infty(\R^2)}
\]
whenever \(\tau\ge0\) and \(\delta>0\) are such that
\(\tau+\delta\le|t_T|\). As \(V\) is locally H\"older continuous
and  continuously differentiable  with respect to the spatial
variable, local parabolic regularity theory and the maximum
principle moreover ensure that \(h\) is a classical solution of
\eqref{eq:ancient-adjoint} which satisfies
\(e^{\inf\varphi}\le h\le e^{\sup\varphi}\). In particular, the
function
\begin{equation}\label{eq:ancient-ell}
 \ell:=\ln h
\end{equation}
is bounded and continuous in \(\R^2\times[t_T,0]\), and
\(\nabla\ell\) is bounded in \(\R^2\times(t_T,0)\).

\medskip\noindent
\textbf{Step 2. Duality and a logarithmic identity.}
From \eqref{eq:ancient-adjoint} and \eqref{eq:ancient-ell} it
follows that
\begin{equation}\label{eq:ancient-log-adjoint}
 \ell_t+\Delta\ell
 =-V\cdot\nabla\ell-|\nabla\ell|^2
 =\frac14|V|^2-\Big|\nabla\ell+\frac12V\Big|^2
 \qquad\text{in }\R^2\times(t_T,0).
\end{equation}
We now pair \(h\) with the density \(N\), and \(\ell\) with the heat
evolution \(\varrho_T\). Indeed, using the cut-off functions from
\eqref{eq:cutoff} we see that by
\eqref{eq:ancient-general-system}, \eqref{eq:ancient-adjoint} and
\eqref{eq:ancient-log-adjoint},
\begin{equation}\label{eq:ancient-cutoff-adjoint-N}
 \frac{\dd}{\dd t}\int_{\R^2}\eta_RNh\dd x
 =\int_{\R^2}N\cdot\big\{h\Delta\eta_R
 +(2\nabla h+hV)\cdot\nabla\eta_R\big\}\dd x
\end{equation}
and
\begin{equation}\label{eq:ancient-cutoff-adjoint-U}
 \frac{\dd}{\dd t}\int_{\R^2}\eta_R\varrho_T\ell\dd x
 =\int_{\R^2}\eta_R\varrho_T\cdot\Big\{\frac14|V|^2
 -\Big|\nabla\ell+\frac12V\Big|^2\Big\}\dd x
 +\int_{\R^2}\varrho_T\cdot\big\{\ell\Delta\eta_R
 +2\nabla\ell\cdot\nabla\eta_R\big\}\dd x
\end{equation}
for all \(t\in(t_T,0)\) and \(R>0\). Here the expressions which
contain derivatives of \(\eta_R\) are bounded in modulus by
\(k_1M\cdot(R^{-2}+R^{-1})\) and \(k_1m_T\cdot(R^{-2}+R^{-1})\),
respectively, with some \(k_1>0\) which depends on \(T\) and
\(\varphi\) through the bounds for \(h\), \(\nabla h\), \(\ell\),
\(\nabla\ell\) and \(V\) but not on \(R\). We may therefore
integrate \eqref{eq:ancient-cutoff-adjoint-N} and
\eqref{eq:ancient-cutoff-adjoint-U} over compact subintervals of
\((t_T,0)\), drop the nonpositive summand in
\eqref{eq:ancient-cutoff-adjoint-U}, and let \(R\to\infty\).
Subsequently letting the endpoints of the considered intervals
approach \(t_T\) and zero, by using the continuity of \(N\) and
\(\varrho_T\) as \(L^1(\R^2)\)-valued functions, as asserted by
Lemma~\ref{lem:ancient-mass} and the strong continuity of the heat
semigroup in \(L^1(\R^2)\), as well as the bounded continuity of
\(h\) and \(\ell\), we conclude that
\begin{equation}\label{eq:ancient-adjoint-N}
 \int_{\R^2}N(\cdot,t_T)h(\cdot,t_T)\dd x
 =\int_{\R^2}N(\cdot,0)e^\varphi\dd x
\end{equation}
and
\begin{equation}\label{eq:ancient-adjoint-duality}
 \int_{\R^2}\varrho_T(\cdot,0)\varphi\dd x
 -\int_{\R^2}\mu_T\ln h(\cdot,t_T)\dd x
 \le\frac14\int_{t_T}^0\int_{\R^2}\varrho_T|V|^2\dd x\dd t.
\end{equation}

\medskip\noindent
\textbf{Step 3. Comparison of the initial terms.}
Since \(\frac{\mu_T}{m_T}\) is a probability density, and since
\(0\le\mu_T\le N(\cdot,t_T)\) and \(h>0\), Jensen's inequality and
\eqref{eq:ancient-adjoint-N} show that
\[
 \frac1{m_T}\int_{\R^2}\mu_T\ln h(\cdot,t_T)\dd x
 \le\ln\bigg\{\frac1{m_T}\int_{\R^2}\mu_Th(\cdot,t_T)\dd x\bigg\}
 \le\ln\bigg\{\frac1{m_T}\int_{\R^2}N(\cdot,0)e^\varphi\dd x
 \bigg\},
\]
so that by \eqref{eq:ancient-adjoint-duality} we have 
\eqref{eq:heat-drift-comparison}.

\medskip\noindent
\textbf{Step 4. Conclusion.}
A combination of \eqref{eq:heat-drift-comparison} with
\eqref{eq:ancient-reference-cost} and
\eqref{eq:ancient-subdensity-mass} shows that
\begin{equation}\label{eq:ancient-entropy-dual}
 \frac1{m_T}\int_{\R^2}\varrho_T(\cdot,0)\varphi\dd x
 -\ln\bigg\{\frac1{m_T}\int_{\R^2}N(\cdot,0)e^\varphi\dd x\bigg\}
 \le\frac{\Gamma_2}{4m_T}\le\frac{\Gamma_2}{2M}
\end{equation}
for all \(T\ge1\) and any \(\varphi\) of the considered type. To
derive a contradiction from this, given \(D>0\) we use that
\(N(\cdot,0)\in L^1(\R^2)\) to fix \(R>0\) such that
\(\int_{\R^2\setminus B_R(0)}N(\cdot,0)\dd x\le\frac M2e^{-D}\), and
let \(\varphi:=D\cdot(1-\eta_R)\). Then since \(0\le\varphi\le D\)
with \(\varphi\equiv0\) in \(B_R(0)\), we have
\[
 \frac1{m_T}\int_{\R^2}N(\cdot,0)e^\varphi\dd x
 \le\frac1{m_T}\cdot\bigg\{M
 +e^D\int_{\R^2\setminus B_R(0)}N(\cdot,0)\dd x\bigg\}
 \le3
 \qquad\text{for all }T\ge1,
\]
while as
\(\|\varrho_T(\cdot,0)\|_{L^\infty(\R^2)}
\le\frac{m_T}{4\pi|t_T|}\le\frac{m_T}{4\pi T}\) and
\(\varphi\equiv D\) in \(\R^2\setminus B_{2R}(0)\), from
\eqref{eq:ancient-subdensity-bounds} we obtain that
\[
 \frac1{m_T}\int_{\R^2}\varrho_T(\cdot,0)\varphi\dd x
 \ge D\cdot\Big\{1-\frac{|B_{2R}(0)|}{4\pi T}\Big\}
 \qquad\text{for all }T\ge1.
\]
On taking \(T\to\infty\) in \eqref{eq:ancient-entropy-dual}, we thus
infer that \(D-\ln3\le\frac{\Gamma_2}{2M}\) for all \(D>0\), which
is absurd. Therefore, \(M=0\) and hence \(N\equiv0\) due to the
nonnegativity of \(N\).

\medskip\noindent
\textbf{Step 5. The special case \( A =\chi(C)\) and
\(F=N\kappa(C)\).} 
In this situation, we have
\(| A |\le\max_{\xi\in[0,b]}|\chi(\xi)|\) and
\(0\le F\le N\cdot\max_{\xi\in[0,b]}\kappa(\xi)\), so that the above  argument shows  that \(N\equiv0\), and  hence 
\(F\equiv0\). Hence, \(C\) is a bounded solution of the heat
equation in \(\R^2\times(-\infty,0]\), for which
\eqref{eq:ancient-heat-constant} implies that
\[
 \|\nabla C(\cdot,t)\|_{L^\infty(\R^2)}
 \le\|\nabla G_{t-t_\star}\|_{L^1(\R^2)}
 \|C(\cdot,t_\star)\|_{L^\infty(\R^2)}
 \le K_0b\cdot(t-t_\star)^{-\frac12}
 \qquad\text{whenever }t_\star<t\le0.
\]
Letting \(t_\star\to-\infty\) here, we obtain that
\(\nabla C\equiv0\), whereupon the heat equation ensures that also
\(C_t\equiv0\).
\end{proof}

For later application both in the whole-plane case and in the
bounded-domain setting, let us state a consequence of
Proposition~\ref{thm:ancient-liouville} in a form which only
requires a weak formulation of the fluid-free system, and thereby
separates the Liouville property from the regularity theory for
ancient limits.

\begin{corollary}\label{cor:weak-liouville}
Assume \eqref{eq:coefficients}  and  
\(b\ge0\). Suppose that \(N\in C^0(\R^2\times(-\infty,0))\) and
\(C\in C^0(\R^2\times(-\infty,0))\) are such that
\(\nabla C\in C^0(\R^2\times(-\infty,0);\R^2)\), that \(N\), \(C\)
and \(\nabla C\) are locally H\"older continuous in
\(\R^2\times(-\infty,0)\), that
\begin{equation}\label{eq:limit-bounds}
 \begin{cases}
 0\le N\le1
 \quad\text{and}\quad
 0\le C\le b
 \quad\text{in }\R^2\times(-\infty,0)
 \qquad\text{as well as}\\[1mm]
 \displaystyle
 \sup_{t<0}\int_{\R^2}N(x,t)\dd x<\infty,
 \end{cases}
\end{equation}
and that
\begin{equation}\label{eq:limit-system}
 \begin{cases}
 \displaystyle
 \int_{-\infty}^0\int_{\R^2}\Big\{N\cdot(\varphi_t+\Delta\varphi)
 +N\chi(C)\nabla C\cdot\nabla\varphi\Big\}\dd x\dd t=0
 \qquad\text{and}\\[3mm]
 \displaystyle
 \int_{-\infty}^0\int_{\R^2}\Big\{C\cdot(\varphi_t+\Delta\varphi)
 -N\kappa(C)\varphi\Big\}\dd x\dd t=0
 \end{cases}
\end{equation}
for all \(\varphi\in C_0^\infty(\R^2\times(-\infty,0))\). Then
\(N\equiv0\) in \(\R^2\times(-\infty,0)\).
\end{corollary}

\begin{proof}
Since \(N\kappa(C)\) is locally H\"older continuous according to our
hypotheses and \eqref{eq:coefficients}, from the second identity in
\eqref{eq:limit-system} and interior parabolic Schauder theory we
obtain \(\gamma\in(0,1)\) such that
\[
 C\in C^{2+\gamma,1+\frac\gamma2}_{\mathrm{loc}}
 \big(\R^2\times(-\infty,0)\big)
 \qquad\text{and hence}\qquad
 V:=\chi(C)\nabla C\in C^{\gamma,\frac\gamma2}_{\mathrm{loc}}
 \big(\R^2\times(-\infty,0);\R^2\big).
\]
An interior estimate for the heat equation with H\"older continuous
divergence-form inhomogeneity, applied to the first identity in
\eqref{eq:limit-system}, thereupon shows that \(\nabla N\) is
locally H\"older continuous in \(\R^2\times(-\infty,0)\). We may
therefore expand the drift term to see that
\[
 N_t-\Delta N
 =-\chi(C)\nabla C\cdot\nabla N
 -N\cdot\big\{\chi'(C)|\nabla C|^2+\chi(C)\Delta C\big\}
\]
in the distributional sense in \(\R^2\times(-\infty,0)\), where
thanks to the H\"older continuity of \(\chi'\) required in
\eqref{eq:coefficients}, the right-hand side is locally H\"older
continuous. A second application of Schauder theory thus yields
\(\gamma'\in(0,1)\) such that
\(N\in C^{2+\gamma',1+\frac{\gamma'}2}_{\mathrm{loc}}
(\R^2\times(-\infty,0))\). Consequently, \((N,C)\) solves the
fluid-free system in the classical sense in
\(\R^2\times(-\infty,0)\), and \(V\) is locally H\"older continuous
there and continuously differentiable with respect to the
spatial variable, with
\(\nabla V=\chi'(C)\nabla C\otimes\nabla C+\chi(C)\nabla^2C\) being
continuous and hence bounded on compact subsets of
\(\R^2\times(-\infty,0)\).

Now given \(t_\star<0\), we let
\[
\widehat N(x,t):=N(x,t+t_\star),\quad 
\widehat C(x,t):=C(x,t+t_\star) \quad \text{ for }\,\, x\in\R^2,  t\le0,
\]
and then obtain that \((\widehat N,\widehat C)\) is a bounded
classical solution of \eqref{eq:ancient-general-system} with
\(A:=\chi(\widehat C)\) and \(F:=\widehat N\kappa(\widehat C)\).
 Since \eqref{eq:limit-bounds} ensures that
\(|A|\le \chi_\star:=\max_{\xi\in[0,b]}|\chi(\xi)|\) and
\(0\le F\le\max_{\xi\in[0,b]}\kappa(\xi)\) as well as
\[
 \sup_{t\le0}\int_{\R^2}F(x,t)\dd x
 \le\max_{\xi\in[0,b]}\kappa(\xi)\cdot\sup_{t<0}\int_{\R^2}N(x,t)\dd x
 <\infty,
\]
we may apply
Proposition~\ref{thm:ancient-liouville} to see that
\(\widehat N\equiv0\), and that thus \(N\equiv0\) in
\(\R^2\times(-\infty,t_\star]\). As \(t_\star<0\) was arbitrary, the
claim follows.
\end{proof}

\subsection{\texorpdfstring{Rescaling at first hitting times}{Rescaling at first hitting times} and the ancient limit.
Proof of Theorem~\texorpdfstring{\ref{thm:main}}{1.1}}
\label{sec:reduction}

Returning to the setting of Section~\ref{sec:fluid-vanishes}, and
hence again assuming \eqref{eq:coefficients}, \eqref{eq:Phi} and
\eqref{eq:init} and letting \(T_{\max}\) and \((n,c,u)\) be as in
Lemma~\ref{prop:local-continuation}, we can now connect a
hypothetical finite-time breakdown of solutions to
\eqref{eq:system}, \eqref{eq:initial-conditions} with the Liouville
property just obtained. Here rescaling at the first
hitting times of the integer levels \(j\) by
\(\|n(\cdot,t)\|_{L^\infty(\R^2)}\) provides a uniform bound throughout the entire
rescaled past, and the main tasks will consist in preserving the
normalized peak in the limit, and in verifying the finite-mass
hypothesis. Neither of these requires any information on the rate
of blow-up.

\begin{lemma}\label{lem:ancient-limit}
Suppose that \(T_{\max}<\infty\), and let \(m_0\) and \(b\) be as in
\eqref{eq:mb}. Then there exist \(N\in C^0(\R^2\times(-\infty,0])\)
and \(C\in C^0(\R^2\times(-\infty,0])\) which satisfy the hypotheses
of Corollary~\ref{cor:weak-liouville}, and which are such that
\begin{equation}\label{eq:ancient-limit-properties}
 N(0,0)=1
 \qquad\text{and}\qquad
 \int_{\R^2}N(x,t)\dd x\le m_0
 \quad\text{for all }t\le0.
\end{equation}
\end{lemma}

\begin{proof}
We proceed in three steps.

\medskip\noindent
\textbf{Step 1. First hitting times and normalization.}
Fix \(t_\star\in(0,T_{\max})\) and an integer
\(j_\star>\|n(\cdot,t_\star)\|_{L^\infty(\R^2)}\). Then since
\(n\in C^0([0,T_{\max});\BUC(\R^2))\), and since
\eqref{eq:local-continuation} holds, for each integer
\(j\ge j_\star\) the first hitting time of the level \(j\)
\begin{equation}\label{eq:record-times}
 t_j:=\min\Big\{t\in[t_\star,T_{\max})\ \Big|\
 \|n(\cdot,t)\|_{L^\infty(\R^2)}=j\Big\}
\end{equation}
is well-defined, and as \(n\) is bounded in
\(\R^2\times(0,T)\) for all \(T\in(0,T_{\max})\), we have
\(t_j\nearrow T_{\max}\) as \(j\to\infty\). We now choose
\(x_j\in\R^2\) such that \(n(x_j,t_j)\ge(1-\frac1j)\cdot j\), and let
\begin{equation}\label{eq:blowup-scale}
 \begin{cases}
 \lambda_j:=j^{-\frac12}
 \qquad\text{and}\\[1mm]
 (N_j,C_j,U_j)(y,s)
 :=\big(\lambda_j^2n,c,\lambda_ju\big)
 \big(x_j+\lambda_jy,t_j+\lambda_j^2s\big),
 \qquad y\in\R^2,\ s\in[-s_j,0],
 \end{cases}
\end{equation}
for \(j\ge j_\star\), where \(s_j:=j\cdot(t_j-t_\star)\to\infty\) as
\(j\to\infty\). As \(\|n(\cdot,t)\|_{L^\infty(\R^2)}\le j\) for all
\(t\in[t_\star,t_j]\) by \eqref{eq:record-times}, and as the planar
change of variables in \eqref{eq:blowup-scale} preserves mass, from
Lemma~\ref{prop:local-continuation} we obtain that
\begin{equation}\label{eq:blowup-bounds}
 \begin{cases}
 0\le N_j\le1
 \quad\text{and}\quad
 0\le C_j\le b
 \quad\text{in }\R^2\times[-s_j,0]
 \qquad\text{as well as}\\[1mm]
 \displaystyle
 \int_{\R^2}N_j(y,s)\dd y=m_0
 \quad\text{for all }s\in[-s_j,0]
 \end{cases}
\end{equation}
and
\begin{equation}\label{eq:blowup-peak}
 1-\frac1j\le N_j(0,0)\le1
\end{equation}
for all \(j\ge j_\star\), and that
\begin{equation}\label{eq:rescaled-scalars}
 \begin{cases}
 \partial_sN_j-\Delta N_j
 =-\nabla\cdot\mathcal G_j,
 \qquad & \mathcal G_j:=N_j\chi(C_j)\nabla C_j+N_jU_j,\\
 \partial_sC_j-\Delta C_j
 =-\mathcal F_j,
 \qquad & \mathcal F_j:=N_j\kappa(C_j)+U_j\cdot\nabla C_j,
 \end{cases}
\end{equation}
in \(\R^2\times(-s_j,0)\). In particular, the rescaling leaves the
coefficient functions \(\chi\) and \(\kappa\) unchanged.

\medskip\noindent
\textbf{Step 2. Uniform estimates up to the hitting time.}
Since \(\lambda_j^{-2}t_j\to\infty\) as \(j\to\infty\),
Lemma~\ref{lem:rescaled-fluid-uniformly-zero} applies so as to
assert that
\begin{equation}\label{eq:blowup-fluid}
 \|U_j\|_{L^\infty(\R^2\times(-T,0))}\to0
 \quad\text{as }j\to\infty
 \qquad\text{for all }T>0.
\end{equation}
We next derive estimates for the scalar components which remain
valid up to the time \(s=0\), as this will enable us to preserve the
information in \eqref{eq:blowup-peak} in the limit. To this end, we
fix \(T>0\) and take \(j_1\ge j_\star\) such that \(s_j\ge T+3\) and
\(|U_j|\le1\) in \(\R^2\times(-T-3,0)\) for all \(j\ge j_1\).
We moreover fix \(\delta\in(0,1)\) small enough such that
\(\pi K_0\delta^\frac12\le\frac12\). To account for the initial
smoothing of the bounded signal, given \(s\in[-T-2,0]\) and
\(j\ge j_1\) we let 
\[
a:=s-\delta\qquad \mbox{and} 
\qquad
 Y_j:=\sup_{\sigma\in(0,\delta]}\sigma^\frac12
 \|\nabla C_j(\cdot,a+\sigma)\|_{L^\infty(\R^2)},
\]
noting that \(Y_j\) is finite, because \(\nabla c\) is bounded in
\(\R^2\times(0,t_j)\) by
Lemma~\ref{prop:local-continuation}. Since
\eqref{eq:rescaled-scalars} implies that
\[
 \nabla C_j(\cdot,a+\sigma)
 =\nabla e^{\sigma\Delta}C_j(\cdot,a)
 -\int_0^\sigma\nabla e^{(\sigma-\rho)\Delta}
 \mathcal F_j(\cdot,a+\rho)\dd\rho
 \qquad\text{for all }\sigma\in(0,\delta],
\]
and since
\(\|\mathcal F_j(\cdot,a+\rho)\|_{L^\infty(\R^2)}
\le\kappa_b+\rho^{-\frac12}Y_j\) for all \(\rho\in(0,\delta]\) by
\eqref{eq:blowup-bounds} and our choice of \(j_1\), from
\eqref{eq:ancient-heat-constant} we obtain that
\begin{align*}
 \sigma^\frac12\|\nabla C_j(\cdot,a+\sigma)\|_{L^\infty(\R^2)}
 &\le K_0b
 +K_0\kappa_b\sigma^\frac12\int_0^\sigma(\sigma-\rho)^{-\frac12}
 \dd\rho
 +K_0Y_j\sigma^\frac12\int_0^\sigma(\sigma-\rho)^{-\frac12}
 \rho^{-\frac12}\dd\rho\\
 &=K_0b+2K_0\kappa_b\sigma+\pi K_0\sigma^\frac12Y_j\\
 &\le K_0\cdot(b+2\kappa_b)+\frac12Y_j
 \qquad\text{for all }\sigma\in(0,\delta].
\end{align*}
Therefore, \(Y_j\le2K_0\cdot(b+2\kappa_b)\), which when evaluated at
\(\sigma=\delta\) shows that
\begin{equation}\label{eq:blowup-gradient}
 \|\nabla C_j(\cdot,s)\|_{L^\infty(\R^2)}\le k_1
 :=2K_0\cdot(b+2\kappa_b)\cdot\delta^{-\frac12}
 \qquad\text{for all \(s\in[-T-2,0]\) and }j\ge j_1.
\end{equation}
In particular, in view of \eqref{eq:blowup-bounds} this entails
that with \(k_2:=(\chi_b+1)\cdot(k_1+1)+\kappa_b\) we have
\begin{equation}\label{eq:blowup-flux}
 |\mathcal G_j|\le k_2
 \quad\text{and}\quad
 |\mathcal F_j|\le k_2
 \qquad\text{in }\R^2\times(-T-2,0)
 \quad\text{for all }j\ge j_1.
\end{equation}
 To derive equicontinuity from these bounds, we fix
\(\gamma\in(0,1)\) and represent \(N_j\) and \(\nabla C_j\)
according to
\[
 N_j(\cdot,s)=e^{\Delta}N_j(\cdot,s-1)
 -\int_0^1\nabla\cdot e^{(1-\sigma)\Delta}
 \mathcal G_j(\cdot,s-1+\sigma)\dd\sigma
\]
and
\[
 \nabla C_j(\cdot,s)=\nabla e^{\Delta}C_j(\cdot,s-1)
 -\int_0^1\nabla e^{(1-\sigma)\Delta}
 \mathcal F_j(\cdot,s-1+\sigma)\dd\sigma
\]
for \(s\in[-T-1,0]\) and \(j\ge j_1\). Since
\(\int_0^1\sigma^{-\frac{1+\gamma}2}\dd\sigma\) is finite, and since
\eqref{eq:ancient-heat-constant} ensures that
\[
 \|G_1(\cdot+z)-G_1\|_{L^1(\R^2)}
 \le|z|\cdot\|\nabla G_1\|_{L^1(\R^2)}\le K_0|z|
 \qquad\text{for all }z\in\R^2,
\]
which controls the spatial increments of
\(e^{\Delta}N_j(\cdot,s-1)\), combining \eqref{eq:kernel-shift} with
\eqref{eq:blowup-flux} and \eqref{eq:blowup-bounds} we thus find
\(k_3>0\) such that for
\(g_j\in\{N_j,\partial_1C_j,\partial_2C_j\}\) we have
\begin{equation}\label{eq:blowup-hoelder-x}
 \|g_j(\cdot+z,s)-g_j(\cdot,s)\|_{L^\infty(\R^2)}\le k_3|z|^\gamma
 \qquad\text{for all \(z\in\R^2\), \(s\in[-T-1,0]\) and }j\ge j_1,
\end{equation}
where we note that for \(|z|>1\) this trivially results from
\eqref{eq:blowup-bounds} and \eqref{eq:blowup-gradient}. As for time
increments, we use that in the whole plane the gradient commutes
with the heat semigroup, and that hence for any such \(g_j\) and
\(j\), \eqref{eq:blowup-flux}, \eqref{eq:blowup-hoelder-x} and
\eqref{eq:ancient-heat-constant} guarantee that
\begin{align*}
 \|g_j(\cdot,s+\tau)-g_j(\cdot,s)\|_{L^\infty(\R^2)}
 &\le\big\|\big(e^{\tau\Delta}-1\big)g_j(\cdot,s)
 \big\|_{L^\infty(\R^2)}
 +K_0k_2\int_0^\tau\sigma^{-\frac12}\dd\sigma\\
 &\le k_3\int_{\R^2}G_\tau(z)|z|^\gamma\dd z
 +2K_0k_2\tau^\frac12
\end{align*}
for all \(s\in[-T,0)\) and \(\tau\in(0,1]\) such that
\(s+\tau\le0\). Since \(\int_{\R^2}G_\tau(z)|z|^\gamma\dd z\) is a
multiple of
\(\tau^\frac\gamma2\), and since similarly
\[
 \|C_j(\cdot,s+\tau)-C_j(\cdot,s)\|_{L^\infty(\R^2)}
 \le K_0k_1\tau^\frac12+k_2\tau
\]
for all such \(s\), \(\tau\) and \(j\), we conclude that
\begin{equation}\label{eq:blowup-hoelder}
 (N_j)_{j\ge j_1},\quad (C_j)_{j\ge j_1}
 \quad\text{and}\quad (\nabla C_j)_{j\ge j_1}
 \quad\text{are bounded in }
 C^{\gamma,\frac\gamma2}\big(\R^2\times[-T,0]\big).
\end{equation}

\medskip\noindent
\textbf{Step 3. Passage to the limit.}
As \(T>0\) was arbitrary, \eqref{eq:blowup-hoelder} along with the
Arzel\`a--Ascoli theorem and a diagonal extraction procedure yields
a subsequence, not relabeled, along which with some
\(N\in C^0(\R^2\times(-\infty,0])\) and
\(C\in C^0(\R^2\times(-\infty,0])\) fulfilling
\(\nabla C\in C^0(\R^2\times(-\infty,0];\R^2)\) we have
\begin{equation}\label{eq:blowup-convergence}
 N_j\to N,\qquad C_j\to C
 \qquad\text{and}\qquad \nabla C_j\to\nabla C
 \qquad\text{in }C^0_{\mathrm{loc}}\big(\R^2\times(-\infty,0]\big)
 \quad\text{as }j\to\infty.
\end{equation}
Then \(N\), \(C\) and \(\nabla C\) are locally H\"older continuous in
\(\R^2\times(-\infty,0]\) by \eqref{eq:blowup-hoelder}, whereas
\eqref{eq:blowup-bounds}, \eqref{eq:blowup-peak} and Fatou's lemma
imply that \eqref{eq:limit-bounds} and
\eqref{eq:ancient-limit-properties} hold. Moreover, given
\(\varphi\in C_0^\infty(\R^2\times(-\infty,0))\) we obtain from
\eqref{eq:rescaled-scalars} that
\begin{align*}
 &\int_{-\infty}^0\int_{\R^2}\Big\{N_j\cdot(\varphi_s+\Delta\varphi)
 +\mathcal G_j\cdot\nabla\varphi\Big\}\dd y\dd s=0
 \qquad\text{and}\\
 &\int_{-\infty}^0\int_{\R^2}\Big\{C_j\cdot(\varphi_s+\Delta\varphi)
 -\mathcal F_j\varphi\Big\}\dd y\dd s=0
\end{align*}
for all sufficiently large \(j\). Here the contributions which
contain \(U_j\) vanish in the limit \(j\to\infty\) thanks to
\eqref{eq:blowup-fluid}, \eqref{eq:blowup-bounds} and
\eqref{eq:blowup-gradient}, whereas in the remaining terms we may
use \eqref{eq:blowup-convergence} and the continuity of \(\chi\) and
\(\kappa\) to see that \eqref{eq:limit-system} holds.
\end{proof}
Once the solution is known to be global, boundedness of $n$ can be derived without any further use of the Liouville
property. The argument relies on the temporal decay of $c$, which compensates for possible
growth of the velocity field as \(t\to\infty\).
\begin{lemma}\label{lem:plane-bounded}
If \(T_{\max}=\infty\), then there exists \(K>0\) such that
\begin{equation}\label{eq:plane-bounded}
 \|n(\cdot,t)\|_{L^\infty(\R^2)}\le K
 \qquad\text{for all }t>0.
\end{equation}
\end{lemma}

\begin{proof}
We let \(k_1\ge1\) be such that \eqref{eq:planar-l4} holds
with \(K=k_1\), and note that since
\(\|\varphi\|_{L^2(\R^2)}^3\le\|\varphi\|_{L^1(\R^2)}
\|\varphi\|_{L^4(\R^2)}^2\) by the H\"older inequality, this implies
the Nash inequality
\begin{equation}\label{eq:plane-nash}
 \bigg\{\int_{\R^2}\varphi^2\dd x\bigg\}^2
 \le k_1\cdot\bigg\{\int_{\R^2}|\varphi|\dd x\bigg\}^2\cdot
 \int_{\R^2}|\nabla\varphi|^2\dd x
 \qquad\text{for all }\varphi\in L^1(\R^2)\cap W^{1,2}(\R^2).
\end{equation}

\medskip\noindent
\textbf{Step 1. Decay of the signal.}
For \(k\in\{0,1,2,\dots\}\) we let
\(y_k(t):=\int_{\R^2}c^{2^k}(x,t)\dd x\), \(t\ge0\), so that
\(y_0\le\alpha_0:=\int_{\R^2}c_0\dd x\) by \eqref{eq:local-cmass}. Testing the second equation
in \eqref{eq:system} by \(c^{2^k-1}\) and using \eqref{eq:plane-nash} we
obtain for all \(t>0\) and \(k\ge1\)
\begin{equation}\label{eq:plane-c-ode}
 y_k'(t)\le-2\int_{\R^2}\big|\nabla c^{2^{k-1}}\big|^2\dd x
 \le-\frac{2y_k^2(t)}{k_1y_{k-1}^2(t)}.
\end{equation}
By induction, this shows that
\(y_k(t)\le\alpha_kt^{-(2^k-1)}\) for all \(t>0\) and \(k\ge0\), where
\(\alpha_k:=k_12^{k-1}\alpha_{k-1}^2\) for \(k\ge1\), and since
\(\alpha_k^{2^{-k}}\) remains bounded as \(k\to\infty\), we thus find
\(k_2>0\) such that
\begin{equation}\label{eq:plane-c-decay}
 \|c(\cdot,t)\|_{L^\infty(\R^2)}\le\frac{k_2}t
 \qquad\text{for all }t>0.
\end{equation}

\medskip\noindent
\textbf{Step 2. A bound for \(n\) in \(L^4\).}
We let \(\beta:=4(\chi_b+1)^2\) and \(k_3:=4(\chi_b+1)k_2\), so that
\(\beta c^2\le\frac14\) in \(\R^2\times[k_3,\infty)\) by
\eqref{eq:plane-c-decay}. On the basis of the first two equations in
\eqref{eq:system}, in which the convective terms now add up to
\(-\int_{\R^2}u\cdot\nabla\big(n^4e^{\beta c^2}\big)\dd x=0\), a
straightforward computation involving Young's inequality shows that
\begin{align*}
 \frac{\dd}{\dd t}\int_{\R^2}n^4e^{\beta c^2}\dd x
 &\le-\int_{\R^2}n^4e^{\beta c^2}\cdot\Big\{2\beta-3\chi^2(c)
 -\frac43\beta^2c^2\Big\}\cdot|\nabla c|^2\dd x
 -2\beta\int_{\R^2}n^5c\kappa(c)e^{\beta c^2}\dd x\\
 &\le0
 \qquad\text{for all }t>k_3,
\end{align*}
because \(3\chi^2(c)\le\beta\) and \(\frac43\beta^2c^2\le\frac\beta3\) in
\(\R^2\times[k_3,\infty)\). As
\(1\le e^{\beta c^2}\le e^\frac14\) in this region, in view of
\eqref{eq:local-class}, \eqref{eq:local-mass} and the H\"older
inequality this yields \(k_4>0\) such that
\begin{equation}\label{eq:plane-l4}
 \int_{\R^2}n^2(x,t)\dd x+\int_{\R^2}n^4(x,t)\dd x\le k_4
 \qquad\text{for all }t>0.
\end{equation}

\medskip\noindent
\textbf{Step 3. A bound for \(\nabla c\) in \(L^4\).}
As \(f:=n\nabla\Phi\) is bounded in \(L^2(\R^2)\) by
\eqref{eq:plane-l4}, the inequality for the vorticity
\(\omega=\partial_1u_2-\partial_2u_1\) derived in Step~5 of the proof of
Lemma~\ref{prop:local-continuation}, together with Step~3 of that proof
and Young's inequality, provides \(k_5>0\) such that
\(\frac{\dd}{\dd t}\int_{\R^2}\omega^2\dd x
+\int_{\R^2}|\nabla\omega|^2\dd x\le k_5\) for all \(t>0\), and that
hence
\begin{equation}\label{eq:plane-vorticity-weighted}
 \frac{\dd}{\dd t}\bigg\{t^{-\frac32}\int_{\R^2}\omega^2\dd x\bigg\}
 +t^{-\frac52}\int_{\R^2}\omega^2\dd x
 +t^{-\frac32}\int_{\R^2}|\nabla\omega|^2\dd x
 \le k_5t^{-\frac32}
 \qquad\text{for all }t>0.
\end{equation}
We next let \(k_6:=\max_{\xi\in[0,b]}|\kappa'(\xi)|\), so that
\(\kappa(c)\le k_6c\) because \(\kappa(0)=0\). Using the second equation
in \eqref{eq:system} and the identity \(\nabla\cdot u=0\), we obtain
\begin{align*}
 &\frac14\frac{\dd}{\dd t}\int_{\R^2}|\nabla c|^4\dd x
 +\int_{\R^2}|\nabla c|^2|\nabla^2c|^2\dd x\\
 &\qquad\le\int_{\R^2}c\,\partial_{l}\big(|\nabla c|^2\partial_ic\big)\,
 \partial_iu_{l}\dd x
 +\int_{\R^2}n\kappa(c)\,\partial_i\big(|\nabla c|^2\partial_ic\big)
 \dd x\\
 &\qquad\le4\|c\|_{L^\infty(\R^2)}\int_{\R^2}|\nabla c|^2|\nabla^2c|
 \cdot\big\{|\nabla u|+k_6n\big\}\dd x
\end{align*}
for all \(t>0\), where summation over repeated indices
\(i,l\in\{1,2\}\) is understood. Here \eqref{eq:planar-l4}, applied to
the first-order derivatives of \(u\), shows that
\(\int_{\R^2}|\nabla u|^4\dd x
\le4k_1\int_{\R^2}\omega^2\dd x\cdot\int_{\R^2}|\nabla\omega|^2\dd x\).
By Young's inequality, the Cauchy--Schwarz inequality,
\eqref{eq:plane-c-decay} and \eqref{eq:plane-l4}, we thus find
\(k_7>0\) such that
\begin{align}\label{eq:plane-grad-ode}
 \frac{\dd}{\dd t}\Big(\int_{\R^2}|\nabla c|^4\dd x\Big)^\frac12
 &\le k_7\cdot\bigg\{t^{-\frac52}\int_{\R^2}\omega^2\dd x
 +t^{-\frac32}\int_{\R^2}|\nabla\omega|^2\dd x+t^{-2}\bigg\}\notag\\
 &\le k_7\cdot\bigg\{-\frac{\dd}{\dd t}\bigg\{
 t^{-\frac32}\int_{\R^2}\omega^2\dd x\bigg\}
 +k_5t^{-\frac32}+t^{-2}\bigg\}
 \qquad\text{for all }t>0,
\end{align}
where the second inequality is \eqref{eq:plane-vorticity-weighted}.
Fixing \(t_0\in(0,1)\) such that
\(\int_{\R^2}|\nabla c(x,t_0)|^4\dd x<\infty\), and noting that
\(\int_{\R^2}\omega^2(x,t_0)\dd x\) is finite by Step~3 of the proof of
Lemma~\ref{prop:local-continuation}, upon an integration of
\eqref{eq:plane-grad-ode} over \((t_0,t)\) we infer the existence of
\(k_8>0\) fulfilling
\begin{equation}\label{eq:plane-grad}
 \|\nabla c(\cdot,t)\|_{L^4(\R^2)}\le k_8
 \qquad\text{for all }t\ge1.
\end{equation}

\medskip\noindent
\textbf{Step 4. A Moser-type iteration.}
Since \eqref{eq:plane-grad} bounds \(\chi(c)\nabla c\) in
\(L^\infty((1,\infty);L^4(\R^2))\), and since \(\nabla\cdot u=0\),
a Moser-type iteration for the functionals \(\int_{\R^2}n^p\dd x\),
\(p=2^k\), based on \eqref{eq:planar-l4}, \eqref{eq:local-mass} and
the Nash inequality \eqref{eq:plane-nash}, yields
\eqref{eq:plane-bounded} for \(t\ge1\), whereas for \(t\in(0,1)\)
this inequality is a consequence of \eqref{eq:local-class}.
\end{proof}

Our main result on global classical solvability in the whole plane
now follows:
\begin{proof}[Proof of Theorem~\ref{thm:main}]
Assuming that the solution from
Lemma~\ref{prop:local-continuation} had the property that
\(T_{\max}<\infty\), we could take \(N\) and \(C\) from
Lemma~\ref{lem:ancient-limit} and apply
Corollary~\ref{cor:weak-liouville} to see that \(N\equiv0\) in
\(\R^2\times(-\infty,0)\). By continuity of \(N\) in
\(\R^2\times(-\infty,0]\), however, this would contradict the first
property in \eqref{eq:ancient-limit-properties}. Therefore,
\(T_{\max}=\infty\), whence all claimed properties directly result
from Lemma~\ref{prop:local-continuation}  and Lemma~\ref{lem:plane-bounded}.
\end{proof}

\section{The bounded-domain problem.
Proof of Theorem~\texorpdfstring{\ref{thm:bounded-domain}}{1.3}}
\label{sec:bounded-domain}

Throughout this section, we assume that \(\Omega\subset\R^2\) is a
bounded domain with smooth boundary, that \eqref{eq:coefficients}
holds, and that \eqref{eq:bd-init} is
satisfied, and in modification of \eqref{eq:mb} we now let
\[
 m_0:=\int_\Omega n_0\dd x,\qquad
 b:=\|c_0\|_{L^\infty(\Omega)},\qquad
 \chi_b:=\max_{\xi\in[0,b]}|\chi(\xi)|
 \qquad\text{and}\qquad
 \kappa_b:=\max_{\xi\in[0,b]}\kappa(\xi).
\]
We note that since \(\partial_\nu c=0\) on \(\partial\Omega\), the
no-flux condition for the density in \eqref{eq:bd-problem} is
equivalent to the requirement that \(\partial_\nu n=0\) on
\(\partial\Omega\).  

\subsection{Semigroup estimates and local theory}
\label{subsec:bd-local}

Given a bounded domain \(D\subset\R^2\) with smooth boundary, we let
\(\mathbb P_D\) denote the Helmholtz projection on \(L^p(D;\R^2)\),
\(p\in(1,\infty)\), we let \(A_D\) represent the Stokes operator
under homogeneous Dirichlet boundary conditions, and we let
\((e^{-tA_D})_{t\ge0}\) denote the corresponding Stokes semigroup.
Moreover, we let \((e^{t\Delta_D})_{t\ge0}\) denote the Neumann heat
semigroup on \(D\), with kernel \(G_D=G_D(t,x,z)\), and in order to
handle inhomogeneities in divergence form we let
\begin{equation}\label{eq:bd-div-operator}
 \big(e^{t\Delta_D}\nabla\cdot g\big)(x)
 :=-\int_D\nabla_zG_D(t,x,z)\cdot g(z)\dd z,
 \qquad x\in D,\ t>0,
\end{equation}
for \(g\in L^1(D;\R^2)\). If \(g\) is smooth with \(g\cdot\nu=0\) on
\(\partial D\), then this coincides with
\(e^{t\Delta_D}(\nabla\cdot g)\), while in general it involves the
weak divergence determined by
\(-\int_Dg\cdot\nabla\varphi\dd x\), \(\varphi\in C^1(\overline D)\).
Thus, \eqref{eq:bd-div-operator} accommodates the total no-flux
condition in \eqref{eq:bd-problem} without requiring a separate
trace for each of the individual contributions to the density flux.
We finally let
\[
 C^1_N(\overline D)
 :=\big\{\varphi\in C^1(\overline D)\ \big|\
 \partial_\nu\varphi=0\text{ on }\partial D\big\}.
\]
The following lemma collects those properties of these semigroups
which will be needed below.

\begin{lemma}\label{lem:bd-semigroups}
Let \(D\subset\R^2\) be a bounded domain with smooth boundary, and
let \(T>0\).
\begin{itemize}
\item[i)]
For all \(p\in(1,\infty)\) and \(q\in[p,\infty]\) there exists
\(K>0\) such that
\begin{equation}\label{eq:bd-stokes-base}
 \begin{cases}
 \|e^{-tA_D}\mathbb P_D\varphi\|_{L^q(D)}
 \le Kt^{-(\frac1p-\frac1q)}\|\varphi\|_{L^p(D)}
 \qquad\text{and}\\[1mm]
 \|\nabla e^{-tA_D}\mathbb P_D\varphi\|_{L^p(D)}
 \le Kt^{-\frac12}\|\varphi\|_{L^p(D)}
 \end{cases}
\end{equation}
for all \(\varphi\in L^p(D;\R^2)\) and \(t\in(0,T)\), and for each
\(q\in(1,\infty)\) one can find \(K>0\) fulfilling
\begin{equation}\label{eq:bd-stokes-l1}
 \|e^{-tA_D}\mathbb P_D\varphi\|_{L^q(D)}
 \le Kt^{-(1-\frac1q)}\|\varphi\|_{L^1(D)}
 \qquad\text{for all \(\varphi\in L^2(D;\R^2)\) and }t\in(0,T).
\end{equation}
Moreover, whenever \(p\in(1,\infty)\) and \(q\in[p,\infty]\), there
exists \(K>0\) such that
\begin{equation}\label{eq:bd-stokes-div}
 \|e^{-tA_D}\mathbb P_D\nabla\cdot B\|_{L^q(D)}
 \le Kt^{-\frac12-\frac1p+\frac1q}\|B\|_{L^p(D)}
\end{equation}
for all \(B\in C_0^\infty(D;\R^{2\times2})\) and \(t\in(0,T)\),
so that \(e^{-tA_D}\mathbb P_D\nabla\cdot\) admits a continuous
extension to all of \(L^p(D;\R^{2\times2})\) which satisfies the
same estimate.
\item[ii)]
For all \(p\in[1,\infty]\) there exists \(K>0\) such that
\begin{equation}\label{eq:bd-neumann-first}
 \begin{cases}
 \|e^{t\Delta_D}\varphi\|_{L^\infty(D)}
 \le Kt^{-\frac1p}\|\varphi\|_{L^p(D)}
 \qquad\text{and}\\[1mm]
 \|\nabla e^{t\Delta_D}\varphi\|_{L^\infty(D)}
 +\|e^{t\Delta_D}\nabla\cdot g\|_{L^\infty(D)}
 \le Kt^{-\frac12-\frac1p}\cdot
 \big\{\|\varphi\|_{L^p(D)}+\|g\|_{L^p(D)}\big\}
 \end{cases}
\end{equation}
for all \(\varphi\in L^p(D)\), \(g\in L^p(D;\R^2)\) and
\(t\in(0,T)\).
\item[iii)]
There exists \(K>0\) such that
\begin{equation}\label{eq:bd-neumann-C1}
 \|e^{t\Delta_D}\varphi\|_{C^1(\overline D)}
 \le K\|\varphi\|_{C^1(\overline D)}
 \qquad\text{for all \(\varphi\in C^1_N(\overline D)\) and }
 t\in(0,T),
\end{equation}
and for each \(\varphi\in C^1_N(\overline D)\) we have
\(e^{t\Delta_D}\varphi\to\varphi\) in \(C^1(\overline D)\) as
\(t\searrow0\).
\end{itemize}
\end{lemma}

\begin{proof}
i)\,
The analyticity of the Stokes semigroup and the stationary
\(W^{2,p}\) estimate for the Stokes system~\cite{GigaStokes} show
that for each \(p\in(1,\infty)\) there exists \(k_1>0\) such that
\[
 \|e^{-tA_D}\mathbb P_D\varphi\|_{L^p(D)}
 +t\|e^{-tA_D}\mathbb P_D\varphi\|_{W^{2,p}(D)}
 \le k_1\|\varphi\|_{L^p(D)}
\]
for all \(\varphi\in L^p(D;\R^2)\) and \(t\in(0,T)\).
Both inequalities in \eqref{eq:bd-stokes-base} result from this upon
an interpolation by means of the Gagliardo--Nirenberg inequalities
\begin{align*}
 \|\psi\|_{L^q(D)}
 &\le k_2\|\psi\|_{L^p(D)}^{1-\vartheta}
 \|\psi\|_{W^{2,p}(D)}^\vartheta
 \quad\text{with }\vartheta=\frac1p-\frac1q
 \qquad\text{and}\\
 \|\nabla\psi\|_{L^p(D)}
 &\le k_2\|\psi\|_{L^p(D)}^\frac12\|\psi\|_{W^{2,p}(D)}^\frac12,
\end{align*}
valid for all \(\psi\in W^{2,p}(D)\) with some \(k_2>0\). Since
\(e^{-tA_D}\mathbb P_D\) is self-adjoint in \(L^2(D;\R^2)\),
for each \(q\in(1,\infty)\) an application of the first
estimate in \eqref{eq:bd-stokes-base}, with \((p,q)=(q',\infty)\),
where \(q':=\frac q{q-1}\), provides \(k_3>0\) such that
\[
 \|e^{-tA_D}\mathbb P_D\varphi\|_{L^q(D)}
 =\sup_{\|\psi\|_{L^{q'}(D)}\le1}
 \bigg|\int_D\varphi\cdot e^{-tA_D}\mathbb P_D\psi\dd x\bigg|
 \le k_3t^{-(1-\frac1q)}\|\varphi\|_{L^1(D)}
\]
for all \(\varphi\in L^2(D;\R^2)\) and \(t\in(0,T)\), which yields
\eqref{eq:bd-stokes-l1} without any use of an \(L^1\) bound for the
Helmholtz projection. Similarly, since for each
\(\psi\in C_0^\infty(D;\R^2)\) and any \(t>0\) the function
\(e^{-tA_D}\mathbb P_D\psi\) has zero boundary trace, for \(B\) as
in \eqref{eq:bd-stokes-div} we have
\[
 \int_D\big(e^{-tA_D}\mathbb P_D\nabla\cdot B\big)\cdot\psi\dd x
 =-\int_DB:\nabla e^{-tA_D}\mathbb P_D\psi\dd x,
\]
so that since \(p<\infty\), the second inequality in
\eqref{eq:bd-stokes-base}, when applied to
\(p':=\frac p{p-1}\in(1,\infty)\) in place of \(p\), implies that
\(\|e^{-tA_D}\mathbb P_D\nabla\cdot B\|_{L^p(D)}
\le k_4t^{-\frac12}\|B\|_{L^p(D)}\) for all \(t\in(0,T)\) with some
\(k_4>0\). Splitting the time lag into two equal parts and using
the first estimate in \eqref{eq:bd-stokes-base} on the second part
yields \eqref{eq:bd-stokes-div}.

ii)\,
Throughout this part we use  
\(1+t^{-m}\le(1+T^m)t^{-m}\) for all \(t\in(0,T)\) and \(m\ge0\).
Writing \(\overline\varphi:=\frac1{|D|}\int_D\varphi\dd x\) and using that
\(e^{t\Delta_D}\overline\varphi=\overline\varphi\) and
\(|\overline\varphi|\le|D|^{-\frac1p}\|\varphi\|_{L^p(D)}\), we obtain the
first inequality in \eqref{eq:bd-neumann-first} by applying
\cite[Lemma~1.3~(i)]{WinklerAggregation} to \(\varphi-\overline\varphi\).
Moreover, \cite[Lemma~1.3~(ii)]{WinklerAggregation} provides \(k_5>0\)
such that whenever \(1\le q\le r\le\infty\),
\begin{equation}\label{eq:bd-neumann-gradient-qr}
 \|\nabla e^{t\Delta_D}\psi\|_{L^r(D)}
 \le k_5t^{-\frac12-(\frac1q-\frac1r)}\|\psi\|_{L^q(D)}
 \qquad\text{for all \(\psi\in L^q(D)\) and }t\in(0,T),
\end{equation}
which for \(q:=p\) and \(r:=\infty\) controls the first summand on the
left of the second inequality in \eqref{eq:bd-neumann-first}. Finally,
by \eqref{eq:bd-div-operator}, the symmetry of \(G_D\) and the Fubini
theorem,
\[
 \int_D\big(e^{t\Delta_D}\nabla\cdot g\big)\psi\dd x
 =-\int_Dg\cdot\nabla e^{t\Delta_D}\psi\dd x
 \qquad\text{for all }\psi\in L^1(D),
\]
so that \eqref{eq:bd-neumann-gradient-qr}, applied to \(q:=1\) and
\(r:=p'\), the H\"older conjugate of \(p\), yields
\(\|e^{t\Delta_D}\nabla\cdot g\|_{L^\infty(D)}
\le k_5t^{-\frac12-\frac1p}\|g\|_{L^p(D)}\).

iii)\quad
For \(t\in(0,1)\), the inequality
\(\|\nabla e^{t\Delta_D}\varphi\|_{L^\infty(D)}
\le k_6\|\nabla\varphi\|_{L^\infty(D)}\) for
\(\varphi\in C^1_N(\overline D)\), with some \(k_6>0\), is known (\cite[(2.39)]{Mora},
\cite[(1.13)]{WinklerAggregation}), whereas for \(t\in[1,T)\),
\eqref{eq:bd-neumann-first} with \(p=\infty\) shows that
\(\|\nabla e^{t\Delta_D}\varphi\|_{L^\infty(D)}
\le Kt^{-\frac12}\|\varphi\|_{L^\infty(D)}
\le K\|\varphi\|_{L^\infty(D)}\). Together with the maximum principle,
this yields \eqref{eq:bd-neumann-C1}. To verify the claimed continuity
property, we approximate \(\varphi\) in \(C^1(\overline D)\) by
smooth functions satisfying homogeneous Neumann boundary conditions,
which can be achieved by means of an even extension in normal
coordinates. For any such function \(\varphi\), we have
\(e^{t\Delta_D}\varphi-\varphi
=\int_0^te^{\sigma\Delta_D}\Delta\varphi\dd\sigma\) for all \(t>0\),
and \eqref{eq:bd-neumann-first} shows that the right-hand side
herein tends to zero in \(C^1(\overline D)\) as \(t\searrow0\).
\end{proof}

By means of these estimates, a local theory can be developed in
quite the same manner as in
Lemma~\ref{prop:local-continuation}. Here and below, for
\(p\in(1,\infty)\) we let \(L^p_\sigma(\Omega)\) denote the space of
all solenoidal vector fields in \(L^p(\Omega;\R^2)\) which have
vanishing normal trace on \(\partial\Omega\). In accordance with
\eqref{eq:local-mild-n}--\eqref{eq:local-mild-u}, given \(a\ge0\) and
\(h>0\) we call a triple \((n,c,u)\) of functions which have the
regularity properties in \eqref{eq:bd-class} below, with
\([0,T_{\max})\) replaced by \([a,a+h]\), a mild solution of  \eqref{eq:system}, \eqref{eq:bd-problem} on \([a,a+h]\) if
\begin{align}
 n(\cdot,t)&=e^{(t-a)\Delta_\Omega}n(\cdot,a)
 -\int_a^te^{(t-\sigma)\Delta_\Omega}\nabla\cdot
 \big[n(u+\chi(c)\nabla c)\big](\cdot,\sigma)\dd\sigma,
 \label{eq:bd-mild-n}\\
 c(\cdot,t)&=e^{(t-a)\Delta_\Omega}c(\cdot,a)
 -\int_a^te^{(t-\sigma)\Delta_\Omega}
 \big[u\cdot\nabla c+n\kappa(c)\big](\cdot,\sigma)\dd\sigma,
 \label{eq:bd-mild-c}\\
 u(\cdot,t)&=e^{-(t-a)A_\Omega}u(\cdot,a)
 -\int_a^te^{-(t-\sigma)A_\Omega}\mathbb P_\Omega
 \nabla\cdot(u\otimes u)(\cdot,\sigma)\dd\sigma
 \notag\\
 &\quad+\int_a^te^{-(t-\sigma)A_\Omega}\mathbb P_\Omega
 (n\nabla\Phi)(\cdot,\sigma)\dd\sigma
 \label{eq:bd-mild-u}
\end{align}
for all \(t\in[a,a+h]\), where the divergence term in
\eqref{eq:bd-mild-n} is understood in the sense of
\eqref{eq:bd-div-operator}.

\begin{lemma}\label{lem:bd-local}
There exist \(T_{\max}\in(0,\infty]\) and a uniquely determined
triple \((n,c,u)\) of functions
\begin{equation}\label{eq:bd-class}
 \begin{cases}
 n\in C^0\big([0,T_{\max});C^0(\overline\Omega)\big),\\
 c\in C^0\big([0,T_{\max});C^1_N(\overline\Omega)\big)
 \qquad\text{and}\\
 u\in C^0\big([0,T_{\max});L^4_\sigma(\Omega)\big)
 \end{cases}
\end{equation}
which solve  \eqref{eq:system} and  \eqref{eq:bd-problem} in the sense of
\eqref{eq:bd-mild-n}--\eqref{eq:bd-mild-u}, and satisfy $n,c\in  C^{2,1}(\overline{\Omega}\times(0,T_{\max}))$, $u\in C^{2,1}(\overline{\Omega}\times(0,T_{\max});\R^{2})$. Moreover, \(n\ge0\) and
\(0\le c\le b\) in \(\Omega\times(0,T_{\max})\),  
\begin{equation}\label{eq:bd-mass}
 \begin{cases}
 \displaystyle
 \int_\Omega n(x,t)\dd x=m_0,\\[3mm]
 \displaystyle
 \int_\Omega c(x,t)\dd x
 +\int_0^t\int_\Omega n\kappa(c)\dd x\dd\sigma
 =\int_\Omega c_0\dd x,
 \end{cases}
 \qquad\text{for all }t\in(0,T_{\max}),
\end{equation}
and
\begin{equation}\label{eq:bd-ext}
 \text{if \(T_{\max}<\infty\),\quad then\quad}
 \limsup_{t\nearrow T_{\max}}\Big\{
 \|n(\cdot,t)\|_{L^\infty(\Omega)}
 +\|c(\cdot,t)\|_{C^1(\overline\Omega)}
 +\|u(\cdot,t)\|_{L^4(\Omega)}\Big\}=\infty.
\end{equation}
\end{lemma}

The proof of Lemma~\ref{lem:bd-local} is given in
Appendix~\ref{app:bd-local-proof}.

\subsection{Fluid bounds up to \texorpdfstring{\(T_{\max}\)}{Tmax} and
an extensibility criterion}
\label{subsec:bd-fluid}

In what follows, we let \(T_{\max}\) and \((n,c,u)\) be as provided
by Lemma~\ref{lem:bd-local}. Our first step toward a refinement of
\eqref{eq:bd-ext} parallels Lemma~\ref{lem:finite-fluid-l4},
but is arranged so as to cover the case \(T_{\max}=\infty\) as well,
which will be needed when proving boundedness of \(n\). We use that the mean value
of \(n\) only generates a gradient force, and that the deviation of
\(n\) from its mean is controlled in \(L^1(\Omega)\) by the dissipation
of \(\int_\Omega\ln(1+n)\dd x\).

\begin{lemma}\label{lem:bd-fluid}
There
exists \(K>0\) such that
\begin{equation}\label{eq:bd-fluid-l4}
 \int_0^{T_{\max}}\int_\Omega|u(x,t)|^4\dd x\dd t\le K.
\end{equation}
\end{lemma}
\begin{proof}
\textbf{Step 1. Dissipation of \(\int_\Omega\ln(1+n)\dd x\).}
We let
\[
  \mathcal I(t):=\int_\Omega\big|\nabla\ln\big(1+n(x,t)\big)\big|^2\dd x,
 \qquad t\in(0,T_{\max}).
\]
Testing the second equation in \eqref{eq:system} by \(c\) shows that
\(\int_0^{T_{\max}}\int_\Omega|\nabla c|^2\dd x\dd t
\le\frac12b^2|\Omega|\). Similarly, using the no-flux boundary
condition for \(n\) and Young's inequality we see that
\[
 \frac{\dd}{\dd t}\int_\Omega\ln(1+n)\dd x
 = \mathcal I(t)-\int_\Omega\frac n{1+n}\chi(c)\nabla c\cdot\nabla\ln(1+n)\dd x
 \ge\frac12 \mathcal I(t)-\frac{\chi_b^2}2\int_\Omega|\nabla c|^2\dd x
\]
for all \(t\in(0,T_{\max})\), so that since \(0\le\ln(1+n)\le n\), by
\eqref{eq:bd-mass} we obtain
\begin{equation}\label{eq:bd-log-dissipation}
 \int_0^{T_{\max}} \mathcal I(t)\dd t\le2m_0+\frac12\chi_b^2b^2|\Omega|.
\end{equation}

\medskip\noindent
\textbf{Step 2. The deviation of \(n\) from its mean.}
For \(\varphi\in L^1(\Omega)\) we write
\(\overline\varphi:=\frac1{|\Omega|}\int_\Omega\varphi\dd x\), and
relying on the continuity of the embedding
\(W^{1,1}(\Omega)\hookrightarrow L^2(\Omega)\) and the Poincar\'e
inequality we fix \(k_1>0\) such that
\(\|\varphi-\overline\varphi\|_{L^2(\Omega)}
\le k_1\|\nabla\varphi\|_{L^1(\Omega)}\) for all
\(\varphi\in W^{1,1}(\Omega)\). Given \(t\in(0,T_{\max})\), we apply
this to \( \phi:=\sqrt{1+n(\cdot,t)}\), noting that
\(\int_\Omega \phi^2\dd x=|\Omega|+m_0\) by \eqref{eq:bd-mass}, and that
\(\nabla \phi=\frac12 \phi\nabla\ln(1+n)\), whence
\(\|\nabla \phi\|_{L^1(\Omega)}
\le\frac12(|\Omega|+m_0)^\frac12 \mathcal I^\frac12(t)\) by the Cauchy--Schwarz
inequality. As
\(n-( \overline\phi^2-1)=( \phi-\overline\phi)( \phi+\overline\phi)\) with
\(\| \phi+\overline\phi\|_{L^2(\Omega)}\le2\| \phi\|_{L^2(\Omega)}\), and as
\(\|\varphi-\overline\varphi\|_{L^1(\Omega)}
\le2\|\varphi-a\|_{L^1(\Omega)}\) for all \(\varphi\in L^1(\Omega)\)
and \(a\in\R\), we infer that with \(k_2:=2k_1\cdot(|\Omega|+m_0)\),
\begin{equation}\label{eq:bd-mean-l1}
 \Big\|n(\cdot,t)-\frac{m_0}{|\Omega|}\Big\|_{L^1(\Omega)}
 \le2\| \phi-\overline\phi\|_{L^2(\Omega)}\| \phi+\overline\phi \|_{L^2(\Omega)}
 \le k_2 \mathcal I^\frac12(t)
 \qquad\text{for all }t\in(0,T_{\max}).
\end{equation}

\medskip\noindent
\textbf{Step 3. The Stokes response to the buoyant force.}
We let
\[
 w(\cdot,t):=\int_0^te^{-(t-\sigma)A_\Omega}\mathbb P_\Omega
 (n\nabla\Phi)(\cdot,\sigma)\dd\sigma
 \quad\text{and}\quad
 v(\cdot,t):=u(\cdot,t)-w(\cdot,t),
 \quad t\in[0,T_{\max}).
\]
Since \(\frac{m_0}{|\Omega|}\nabla\Phi\) is a gradient and
hence annihilated by \(\mathbb P_\Omega\), we may replace
\(n\nabla\Phi\) with
\( \big(n-\frac{m_0}{|\Omega|}\big)\nabla\Phi\) herein, where by
\eqref{eq:bd-mass} and \eqref{eq:bd-mean-l1},
\begin{equation}\label{eq:bd-force-l1}
 g(t):= \Big\|\Big(n(\cdot,t)-\frac{m_0}{|\Omega|}\Big)
 \nabla\Phi\Big\|_{L^1(\Omega)}
 \le\|\nabla\Phi\|_{L^\infty(\Omega)}\cdot
 \min\big\{2m_0\,,\,k_2 \mathcal I^\frac12(t)\big\}
 \qquad\text{for all }t\in(0,T_{\max}).
\end{equation}
To make this applicable on arbitrarily long time intervals, we let
\( \lambda_\Omega>0\) denote the smallest eigenvalue of \(A_\Omega\), so that
\(\|e^{-tA_\Omega}\psi\|_{L^2(\Omega)}
\le e^{- \lambda_\Omega t}\|\psi\|_{L^2(\Omega)}\) for all
\(\psi\in L^2_\sigma(\Omega)\) and \(t>0\). Writing
\(e^{-tA_\Omega}\mathbb P_\Omega
=e^{-\frac12A_\Omega}e^{-(t-1)A_\Omega}e^{-\frac12A_\Omega}
\mathbb P_\Omega\) for \(t\ge1\), and using \eqref{eq:bd-stokes-l1}
with \(q=2\) as well as the first inequality in
\eqref{eq:bd-stokes-base} with \((p,q)=(2,4)\), while directly applying
\eqref{eq:bd-stokes-l1} with \(q=4\) when \(t\in(0,1)\), in each case
with \(T:=1\), we obtain \(k_3>0\) such that
\begin{equation}\label{eq:bd-stokes-decay}
 \|e^{-tA_\Omega}\mathbb P_\Omega\varphi\|_{L^4(\Omega)}
 \le\rho(t)\|\varphi\|_{L^1(\Omega)}
 \qquad\text{for all \(\varphi\in L^2(\Omega;\R^2)\) and }t>0,
\end{equation}
where \(\rho(t):=k_3t^{-\frac34}\) for \(t\in(0,1)\) and
\(\rho(t):=k_3e^{- \lambda_\Omega t}\) for \(t\ge1\). Then
\(\rho\in L^1((0,\infty))\) and
\(\|w(\cdot,t)\|_{L^4(\Omega)}
\le\int_0^t\rho(t-\sigma)g(\sigma)\dd\sigma\) for all
\(t\in(0,T_{\max})\), so that since \eqref{eq:bd-force-l1} implies that
\(g^4\le4m_0^2k_2^2\|\nabla\Phi\|_{L^\infty(\Omega)}^4\, \mathcal I \) in
\((0,T_{\max})\), Young's convolution inequality and
\eqref{eq:bd-log-dissipation} provide \(k_4>0\) fulfilling
\begin{equation}\label{eq:bd-w-l4}
 \int_0^{T_{\max}}\|w(\cdot,t)\|_{L^4(\Omega)}^4\dd t
 \le\|\rho\|_{L^1((0,\infty))}^4\int_0^{T_{\max}}g^4(t)\dd t
 \le k_4.
\end{equation}

\medskip\noindent
\textbf{Step 4. Conclusion.}
As \( n\nabla\Phi  \) is bounded in \(L^2(\Omega)\) on each
compact subinterval of \([0,T_{\max})\), the function \(w\) belongs
to the energy class associated with the Stokes evolution system and
has zero boundary trace, so that we may test the equation for \(v\)
by \(v\) itself. Since the no-slip boundary condition removes all
boundary terms, and since \eqref{eq:planar-l4} is applicable to the
zero extension of \(v\) to all of \(\R^2\), we may thereupon proceed
exactly as in the proof of Lemma~\ref{lem:finite-fluid-l4} to see
that an analogue of \eqref{eq:fluid-v-ode}
holds with \(\R^2\) replaced
by \(\Omega\), and with a possibly different constant on
its right-hand side. In view of \eqref{eq:bd-w-l4}, Gronwall's
lemma thus yields \(k_5>0\) such that
\[
 \int_\Omega|v(x,t)|^2\dd x\le k_5
 \quad\text{for all }t\in(0,T_{\max})
 \qquad\text{and}\qquad
 \int_0^{T_{\max}}\int_\Omega|\nabla v|^2\dd x\dd t\le k_5,
\]
and that hence also \(v\in L^4(\Omega\times(0,T_{\max}))\) by a second
application of \eqref{eq:planar-l4}. Together with \eqref{eq:bd-w-l4},
this establishes \eqref{eq:bd-fluid-l4}.
\end{proof}

 We next show that a  bound for the density thus controls all quantities appearing in
\eqref{eq:bd-ext}.

\begin{lemma}\label{lem:bd-continuation}
If \(T_{\max}<\infty\), then
\begin{equation}\label{eq:bd-continuation}
 \limsup_{t\nearrow T_{\max}}
 \|n(\cdot,t)\|_{L^\infty(\Omega)}=\infty.
\end{equation}
\end{lemma}

\begin{proof}
Assuming that \(T_{\max}<\infty\), but that
\(\|n(\cdot,t)\|_{L^\infty(\Omega)}\le k_1\) for all
\(t\in(0,T_{\max})\) with some \(k_1>0\), from \eqref{eq:bd-mass} we
obtain that \( f:=n\nabla\Phi\) satisfies
\(\|f(\cdot,t)\|_{L^2(\Omega)}
\le\|\nabla\Phi\|_{L^\infty(\Omega)}\cdot(m_0k_1)^\frac12\) for all
\(t\in(0,T_{\max})\). Since \(A_\Omega\) is positive and
self-adjoint in \(L^2_\sigma(\Omega)\) with
\(\|A_\Omega^\frac12\varphi\|_{L^2(\Omega)}
=\|\nabla\varphi\|_{L^2(\Omega)}\) for all
\(\varphi\in D(A_\Omega^\frac12)\), and since elliptic regularity
theory for the Stokes system and the Gagliardo--Nirenberg inequality
provide \(k_2>0\) fulfilling
\(\|\nabla\varphi\|_{L^4(\Omega)}
\le k_2\|A_\Omega^\frac12\varphi\|_{L^2(\Omega)}^\frac12
\|A_\Omega\varphi\|_{L^2(\Omega)}^\frac12\) for all
\(\varphi\in D(A_\Omega)\), on testing the projected third equation
in \eqref{eq:system} by \(A_\Omega u\) we see that with some
\(k_3>0\), for all \(t\in(0,T_{\max})\) we have
\begin{align*}
 \frac12\frac{\dd}{\dd t}\int_\Omega|A_\Omega^\frac12u|^2\dd x
 +\int_\Omega|A_\Omega u|^2\dd x
 &\le\|f\|_{L^2(\Omega)}\|A_\Omega u\|_{L^2(\Omega)}
 +\|u\|_{L^4(\Omega)}\|\nabla u\|_{L^4(\Omega)}
 \|A_\Omega u\|_{L^2(\Omega)}\\
 &\le\frac12\int_\Omega|A_\Omega u|^2\dd x
 +k_3\|f\|_{L^2(\Omega)}^2
 +k_3\|u\|_{L^4(\Omega)}^4\int_\Omega|A_\Omega^\frac12u|^2\dd x.
\end{align*}
As \(\int_0^{T_{\max}}\|u(\cdot,t)\|_{L^4(\Omega)}^4\dd t\) is finite
by Lemma~\ref{lem:bd-fluid}, Gronwall's lemma shows that
\(A_\Omega^\frac12u\) is bounded in \(L^2(\Omega)\) on, say,
\((\frac12T_{\max},T_{\max})\), and that hence we can find \(k_4>0\)
such that
\begin{equation}\label{eq:bd-u-l4}
 \|u(\cdot,t)\|_{L^4(\Omega)}\le k_4
 \qquad\text{for all }t\in(0,T_{\max}).
\end{equation}
To control the signal gradient, we let
\(y(t):=\|\nabla c(\cdot,t)\|_{L^\infty(\Omega)}\),
\(t\in[0,T_{\max})\), and combine \eqref{eq:bd-mild-c} with
\eqref{eq:bd-neumann-C1} and \eqref{eq:bd-neumann-first},
both applied with \(T:=2\), and with \eqref{eq:bd-u-l4} to find
\(k_5\ge1\) such that whenever
\(a\in[0,T_{\max})\),
\[
 y(t)\le k_5\cdot\big(b+y(a)\big)
 +k_5k_4\int_a^t(t-\sigma)^{-\frac34}y(\sigma)\dd\sigma
 +k_5\kappa_bk_1\cdot(t-a)^\frac12
\]
for all \(t\in(a,T_{\max})\) fulfilling \(t\le a+1\).
Taking \(h\in(0,1]\) small enough such that
\(4k_5k_4h^\frac14\le\frac12\), and using that \(y\) is continuous
on \([0,T_{\max})\) and hence bounded on each compact subinterval
thereof, we thus infer that
\[
 \sup_{t\in[a,t']}y(t)
 \le2k_5\cdot\big(b+y(a)\big)+2k_5\kappa_bk_1
\]
for all \(a\in[0,T_{\max})\) and \(t'\in(a,T_{\max})\) fulfilling
\(t'\le a+h\), where the right-hand side is independent of \(t'\). After finitely
many iterations, we therefore conclude that \(y\) is bounded on
\((0,T_{\max})\). In conjunction with \eqref{eq:bd-u-l4},
our hypothesis on \(n\) and the inequality \(0\le c\le b\), this
contradicts \eqref{eq:bd-ext}.
\end{proof}

\subsection{Rescaling at \texorpdfstring{first hitting times}{first hitting times}.
Vanishing of the rescaled velocity}
\label{subsec:bd-records}

Throughout the remaining part of this section, we  suppose that
  \(T_{\max}\in(0,\infty]\) and the function \(n\) from
Lemma~\ref{lem:bd-local} are such that
\begin{equation}\label{eq:bd-unbounded}
 \limsup_{t\nearrow T_{\max}}
 \|n(\cdot,t)\|_{L^\infty(\Omega)}=\infty,
\end{equation}
which by Lemma~\ref{lem:bd-continuation} is the case whenever
\(T_{\max}<\infty\), but which is not a priori excluded when
\(T_{\max}=\infty\) either. Then fixing \(t_\star\in(0,T_{\max})\) and an
integer \(j_\star>\|n(\cdot,t_\star)\|_{L^\infty(\Omega)}\), as in
\eqref{eq:record-times} we can use \eqref{eq:bd-unbounded} and
the continuity of \(n\) on \([0,T_{\max})\) as a
\(C^0(\overline\Omega)\)-valued function
to see that for each integer \(j\ge j_\star\),
\begin{equation}\label{eq:bd-record-times}
 t_j:=\min\Big\{t\in[t_\star,T_{\max})\ \Big|\
 \|n(\cdot,t)\|_{L^\infty(\Omega)}=j\Big\}
\end{equation}
is well-defined with \(t_j\nearrow T_{\max}\) as \(j\to\infty\), and
by compactness of \(\overline\Omega\) we can pick
\(x_j\in\overline\Omega\) such that \(n(x_j,t_j)=j\). We let
\begin{equation}\label{eq:bd-rescaling}
 \begin{cases}
 \lambda_j:=j^{-\frac12},\qquad
 \Omega_j:=\lambda_j^{-1}\cdot(\Omega-x_j),\\[1mm]
 (N_j,C_j,U_j)(y,s)
 :=\big(\lambda_j^2n,c,\lambda_ju\big)
 \big(x_j+\lambda_jy,t_j+\lambda_j^2s\big),
 \qquad y\in\overline\Omega_j,\ s\in[-s_j,0],
 \end{cases}
\end{equation}
where again \(s_j:=j\cdot(t_j-t_\star)\to\infty\) as \(j\to\infty\).
Then by \eqref{eq:bd-record-times} and Lemma~\ref{lem:bd-local},
\begin{equation}\label{eq:bd-record-bounds}
 \begin{cases}
 0\le N_j\le1
 \quad\text{and}\quad
 0\le C_j\le b
 \quad\text{in } \overline\Omega_j \times[-s_j,0],\\[1mm]
 \displaystyle
 \int_{\Omega_j}N_j(y,s)\dd y=m_0
 \quad\text{for all }s\in[-s_j,0]
 \qquad\text{and}\qquad N_j(0,0)=1,
 \end{cases}
\end{equation}
and writing
\begin{equation}\label{eq:bd-flux-source}
 \mathcal G_j:=N_j\chi(C_j)\nabla C_j+N_jU_j
 \qquad\text{and}\qquad
 \mathcal F_j:=N_j\kappa(C_j)+U_j\cdot\nabla C_j,
\end{equation}
we have
\begin{equation}\label{eq:bd-rescaled-scalar}
 \begin{cases}
 \partial_sN_j-\Delta N_j=-\nabla\cdot\mathcal G_j,
 \qquad & y\in\Omega_j,\ s\in(-s_j,0),\\[1mm]
 \partial_sC_j-\Delta C_j=-\mathcal F_j,
 \qquad & y\in\Omega_j,\ s\in(-s_j,0),\\[1mm]
 \partial_\nu C_j=0,\quad
 (\nabla N_j-\mathcal G_j)\cdot\nu=0,\quad U_j=0,
 \qquad & y\in\partial\Omega_j,\ s\in(-s_j,0).
 \end{cases}
\end{equation}
Moreover, the force before projection is given
by 
\[
f_j(y,s):=\lambda_jN_j(y,s)\nabla\Phi(x_j+\lambda_jy),
\]
 and
satisfies
\begin{equation}\label{eq:bd-force-small}
 \|f_j(\cdot,s)\|_{L^1(\Omega_j)}
 \le\lambda_jm_0\|\nabla\Phi\|_{L^\infty(\Omega)}
 \qquad\text{for all \(s\in[-s_j,0]\) and }j\ge j_\star.
\end{equation}
In what follows, we shall freely translate and rotate the rescaled
spatial coordinates whenever convenient, without changing notation.
Vector fields are then rotated in the same way, and all estimates
remain unaffected.

The key toward an efficient use of the estimates from
Lemma~\ref{lem:bd-semigroups} in this framework is the observation
that these are invariant under the above scaling, so that the
smallness derived from Lemma~\ref{lem:bd-fluid} on shrinking time intervals can be
propagated in quite the same manner as in
Lemma~\ref{lem:rescaled-fluid-uniformly-zero}.

\begin{lemma}\label{lem:bd-rescaled-velocity}
\begin{itemize}
\item[i)]
Let \(T>0\). Then for any choice of the parameters \(p\) and \(q\)
specified in Lemma~\ref{lem:bd-semigroups}~i) and ii), the estimates
in \eqref{eq:bd-stokes-base}--\eqref{eq:bd-neumann-first} hold for
\(D:=\Omega_j\) and all \(t\in(0,T)\) with constants which do not
depend on \(j\ge j_\star\).
\item[ii)]
We have
\begin{equation}\label{eq:bd-rescaled-small}
 \sup_{s\in(-T,0)}\|U_j(\cdot,s)\|_{L^4(\Omega_j)}\to0
 \quad\text{as }j\to\infty
 \qquad\text{for all }T>0.
\end{equation}
\end{itemize}
\end{lemma}

\begin{proof}
i)\quad
For functions \(\varphi\) on \(\Omega_j\), we let
\(\varphi^{(j)}(x):=\varphi(\lambda_j^{-1}(x-x_j))\),
\(x\in\Omega\). Then
\[
 \big(e^{-\tau A_{\Omega_j}}\mathbb P_{\Omega_j}\varphi\big)(y)
 =\big(e^{-\lambda_j^2\tau A_\Omega}\mathbb P_\Omega
 \varphi^{(j)}\big)(x_j+\lambda_jy)
 \qquad\text{for all \(y\in\Omega_j\) and }\tau>0,
\]
and similarly for the Neumann heat semigroup. Thus, for any
\(L^p\)-\(L^q\) estimate involving \(k\in\{0,1\}\) spatial
derivatives, where derivatives are counted regardless of whether
they are applied to the output or appear as a divergence in the
input, the spatial rescaling and the transformation of the time
lag produce the factor
\[
 \lambda_j^{\frac2p-\frac2q+k}\cdot
 (\lambda_j^2\tau)^{-(\frac1p-\frac1q+\frac k2)}
 =\tau^{-(\frac1p-\frac1q+\frac k2)}.
\]
As \(\lambda_j^2\tau\in(0,T)\) whenever \(\tau\in(0,T)\), the claim
results from Lemma~\ref{lem:bd-semigroups} when applied to
\(D:=\Omega\).

ii)\quad
We fix \(T>0\) and note that \(s_j\ge T+2\) for all sufficiently
large \(j\). Since the norm of the velocity in
\(L^4(\Omega\times(\cdot,\cdot))\) is invariant under the scaling in
\eqref{eq:bd-rescaling}, and since
\(t_j-\lambda_j^2(T+2)\to T_{\max}\) as \(j\to\infty\) because
\(t_j\nearrow T_{\max}\) and \(\lambda_j\to0\), from
Lemma~\ref{lem:bd-fluid}, which does not require
\(T_{\max}\) to be finite, we obtain
that
\begin{align*}
 \int_{-T-2}^0\|U_j(\cdot,s)\|_{L^4(\Omega_j)}^4\dd s
 &=\int_{t_j-\lambda_j^2(T+2)}^{t_j}
 \|u(\cdot,t)\|_{L^4(\Omega)}^4\dd t\\
 & \le\int_{t_j-\lambda_j^2(T+2)}^{T_{\max}}
 \|u(\cdot,t)\|_{L^4(\Omega)}^4\dd t \to0
 \qquad\text{as }j\to\infty,
\end{align*}
and that hence there exist \(\sigma_j\in[-T-2,-T-1]\) such that
\(\|U_j(\cdot,\sigma_j)\|_{L^4(\Omega_j)}\to0\) as \(j\to\infty\). As
part~i), applied with \(T+3\) in place of \(T\), asserts
that \eqref{eq:bd-stokes-base},
\eqref{eq:bd-stokes-l1} and \eqref{eq:bd-stokes-div} are available
on \(\Omega_j\) with constants independent of \(j\), the mild
formulation of the equation for \(U_j\), started at \(\sigma_j\),
yields \(k_1\ge1 \) such that
\[
 \|U_j(\cdot,s)\|_{L^4(\Omega_j)}
 \le k_1\|U_j(\cdot,\sigma_j)\|_{L^4(\Omega_j)}
 +k_1\int_{\sigma_j}^s(s-\sigma)^{-\frac34}\cdot\Big\{
 \|U_j(\cdot,\sigma)\|_{L^4(\Omega_j)}^2
 +\|f_j(\cdot,\sigma)\|_{L^1(\Omega_j)}\Big\}\dd\sigma
\]
for all \(s\in[\sigma_j,0]\). In view of \eqref{eq:bd-force-small},
the continuity argument from Step~2 in the proof of
Lemma~\ref{lem:rescaled-fluid-uniformly-zero}, now with
\(\varepsilon_j:=\frac1j+k_1\|U_j(\cdot,\sigma_j)\|_{L^4(\Omega_j)}
+4k_1(T+2)^\frac14\lambda_jm_0\|\nabla\Phi\|_{L^\infty(\Omega)}\) and
with \(T+2\) in place of \(T+3\), therefore applies
so as to yield \eqref{eq:bd-rescaled-small}.
\end{proof}

\subsection{Compactness of the rescaled scalars up to the boundary
and the \texorpdfstring{hitting time}{hitting time}}
\label{sec:bd-scalar-compactness}

Unlike in the whole-plane case,  we do not
upgrade the latter to a uniform smallness property of \(U_j\).
Indeed,   \eqref{eq:bd-rescaled-small} is already
sufficient to obtain compactness of the rescaled scalar components
on closed time intervals ending at the rescaled hitting time \(s=0\), and up
to the moving boundaries. In formulating this, for
\(y,y'\in\overline\Omega_j\) we let \(\rho_j(y,y')\) denote the
intrinsic distance of \(y\) and \(y'\) in \(\overline\Omega_j\),
that is, the infimum of the lengths of all rectifiable paths which
connect \(y\) and \(y'\) within \(\overline\Omega_j\).

\begin{lemma}\label{lem:bd-scalar-compactness}
Let \(T>0\) and \(\gamma\in(0,\frac12)\). Then there exist
\(j_0\ge j_\star\) and \(K>0\) such that for all \(j\ge j_0\),
\begin{equation}\label{eq:bd-scalar-gradient-uniform}
 \|\nabla C_j(\cdot,s)\|_{L^\infty(\Omega_j)}\le K
 \qquad\text{for all }s\in[-T,0],
\end{equation}
and such that for any
\(g_j\in\{N_j,C_j,\partial_1C_j,\partial_2C_j\}\) we have
\begin{equation}\label{eq:bd-hoelder}
 |g_j(y,s)-g_j(y',s')|
 \le K\cdot\Big\{\rho_j^\gamma(y,y')+|s-s'|^\frac\gamma2\Big\}
\end{equation}
for all \(y,y'\in\overline\Omega_j\) and \(s,s'\in[-T,0]\) such that
\(|s-s'|\le1\).
\end{lemma}

\begin{proof}
For \(j\ge j_\star\) and \(\tau>0\), we let \(\mathcal K_j(\tau)\)
denote any of the four operators
\[
 \mathcal K_j(\tau)\in\big\{e^{\tau\Delta_{\Omega_j}},\
 \partial_1e^{\tau\Delta_{\Omega_j}},\
 \partial_2e^{\tau\Delta_{\Omega_j}},\
 e^{\tau\Delta_{\Omega_j}}\nabla\cdot\big\},
\]
and we let \(d:=0\) if
\(\mathcal K_j(\tau)=e^{\tau\Delta_{\Omega_j}}\), and \(d:=1\) in the
three remaining cases. Then the integral kernels of
\(\mathcal K_j(\tau)\), of \(\nabla\mathcal K_j(\tau)\) and of
\(\partial_\tau\mathcal K_j(\tau)\) are obtained from \(G_{\Omega_j}\)
by taking \(d\) spatial derivatives, \(d+1\) spatial derivatives, and
\(d\) spatial derivatives together with one time derivative,
respectively, where for
\(\mathcal K_j(\tau)=e^{\tau\Delta_{\Omega_j}}\nabla\cdot\) one of the
spatial derivatives acts on the second spatial argument. Therefore,
Lemma~\ref{lem:neumann-kernel}~ii), applied with \(T+3\) in place of
\(T\), and the symmetry of \(G_{\Omega_j}\) provide
\(j_1\ge j_\star\) and \(k_0>0\) such that for all \(j\ge j_1\), these
kernels are bounded in modulus by
\[
 k_0\tau^{-1-\frac m2-k}e^{-\frac{|y-z|^2}{k_0\tau}}
 \qquad\text{for all \(y,z\in\overline\Omega_j\) and }
 \tau\in(0,T+3),
\]
with \((m,k)=(d,0)\), \((m,k)=(d+1,0)\) and \((m,k)=(d,1)\),
respectively. Since
\[
 \Big\|e^{-\frac{|\cdot|^2}{k_0\tau}}\Big\|_{L^\frac43(\R^2)}
 =\Big(\frac{3\pi k_0\tau}4\Big)^\frac34
 \qquad\text{for all }\tau>0,
\]
the H\"older inequality shows that whenever \(j\ge j_1\),
\begin{align*}
 &\|\mathcal K_j(\tau)\varphi\|_{L^\infty(\Omega_j)}
 +\tau^\frac12\|\nabla\mathcal K_j(\tau)\varphi\|_{L^\infty(\Omega_j)}
 +\tau\|\partial_\tau\mathcal K_j(\tau)\varphi\|_{L^\infty(\Omega_j)}\\
 &\qquad\le3k_0\Big(\frac{3\pi k_0}4\Big)^\frac34
 \tau^{-\frac14-\frac d2}\|\varphi\|_{L^4(\Omega_j)}
\end{align*}
for all \(\tau\in(0,T+3)\) and any scalar or vector-valued
\(\varphi\in L^4(\Omega_j)\), respectively. If \(d=1\), then the
exponent herein equals \(-\frac34\), whereas if \(d=0\), then we use
that
\(\tau^{-\frac14}=\tau^\frac12\cdot\tau^{-\frac34}
\le(T+3)^\frac12\tau^{-\frac34}\) for all \(\tau\in(0,T+3)\).

As furthermore Lemma~\ref{lem:bd-rescaled-velocity}~i), applied with
\(T+3\) in place of \(T\), asserts that the second estimate in
\eqref{eq:bd-neumann-first} holds for \(D:=\Omega_j\),
\(p\in\{4,\infty\}\) and all \(t\in(0,T+3)\) with constants which do
not depend on \(j\ge j_\star\), we can now fix \(k_1>0\) such that
\[
 k_1\ge3k_0\Big(\frac{3\pi k_0}4\Big)^\frac34(T+3)^\frac12,
\]
and such that whenever \(j\ge j_1\), for \(p\in\{4,\infty\}\) we have
\begin{equation}\label{eq:bd-scalar-gradient-Lp}
 \|\nabla e^{\tau\Delta_{\Omega_j}}\varphi\|_{L^\infty(\Omega_j)}
 +\|e^{\tau\Delta_{\Omega_j}}\nabla\cdot g\|_{L^\infty(\Omega_j)}
 \le k_1\tau^{-\frac12-\frac1p}\cdot\big\{
 \|\varphi\|_{L^p(\Omega_j)}+\|g\|_{L^p(\Omega_j)}\big\}
\end{equation}
for all \(\varphi\in L^p(\Omega_j)\), \(g\in L^p(\Omega_j;\R^2)\) and
\(\tau\in(0,T+3)\), and that, moreover, each of the four operators
\(\mathcal K_j(\tau)\) introduced above satisfies
\begin{equation}\label{eq:bd-scalar-operator-increments}
 \|\mathcal K_j(\tau)\varphi\|_{L^\infty(\Omega_j)}
 +\tau^\frac12\|\nabla\mathcal K_j(\tau)\varphi\|_{L^\infty(\Omega_j)}
 +\tau\|\partial_\tau\mathcal K_j(\tau)\varphi\|_{L^\infty(\Omega_j)}
 \le k_1\tau^{-\frac34}\|\varphi\|_{L^4(\Omega_j)}
\end{equation}
for all \(\tau\in(0,T+3)\) and any scalar or vector-valued
\(\varphi\in L^4(\Omega_j)\), respectively.

\medskip\noindent
\textbf{Step 1. A uniform bound for the signal gradient.}
We let
\[
 E_j:=\sup_{s\in(-T-3,0)}\|U_j(\cdot,s)\|_{L^4(\Omega_j)}
\]
and recall that \(E_j\to0\) as \(j\to\infty\) by
\eqref{eq:bd-rescaled-small}. Given \(s\in[-T-2,0]\) and
\(j\ge j_1\) such that \(s_j\ge T+3\), we let  
\[
 Y_j:=\sup_{\sigma\in(0,1]}\sigma^\frac12
 \|\nabla C_j(\cdot, s-1+\sigma)\|_{L^\infty(\Omega_j)},
\]
which is finite by Lemma~\ref{lem:bd-local}. Since
\eqref{eq:bd-record-bounds} warrants that
\[
 \|N_j\kappa(C_j)\|_{L^\infty(\Omega_j)}\le\kappa_b
 \qquad\text{and}\qquad
 \|U_j\cdot\nabla C_j\|_{L^4(\Omega_j)}
 \le E_j\|\nabla C_j\|_{L^\infty(\Omega_j)}
 \qquad\text{in }(-T-3,0),
\]
from the second equation in \eqref{eq:bd-rescaled-scalar} and
\eqref{eq:bd-scalar-gradient-Lp} we obtain that
\begin{align*}
 \sigma^\frac12
 \|\nabla C_j(\cdot, s-1+\sigma)\|_{L^\infty(\Omega_j)}
 &\le k_1b
 +k_1\kappa_b\sigma^\frac12
 \int_0^\sigma(\sigma- \xi )^{-\frac12}\dd \xi \\
 &\quad+k_1E_jY_j\sigma^\frac12
 \int_0^\sigma(\sigma- \xi )^{-\frac34}
  \xi^{-\frac12} \dd \xi \\
 &\le k_1\cdot(b+2\kappa_b)+k_1k_2E_jY_j
 \qquad\text{for all }\sigma\in(0,1],
\end{align*}
where
\(k_2:=\int_0^1(1-\xi)^{-\frac34}\xi^{-\frac12}\dd\xi\). Taking
\(j_2\ge j_1\) large enough such that \(s_j\ge T+3\) and
\(k_1k_2E_j\le\frac12\) for all \(j\ge j_2\), we thus infer that
\(Y_j\le2k_1\cdot(b+2\kappa_b)\) for any such \(j\), and that
therefore
\begin{equation}\label{eq:bd-gradient-k3}
 \|\nabla C_j(\cdot,s)\|_{L^\infty(\Omega_j)}
 \le k_3:=2k_1\cdot(b+2\kappa_b)
 \qquad\text{for all \(s\in[-T-2,0]\) and }j\ge j_2.
\end{equation}

\medskip\noindent
\textbf{Step 2. Bounds for the flux and the source.}
Since \eqref{eq:bd-record-bounds} entails that
\(\|N_j\|_{L^4(\Omega_j)}^4
\le\|N_j\|_{L^\infty(\Omega_j)}^3\|N_j\|_{L^1(\Omega_j)}\le m_0\),
from \eqref{eq:bd-flux-source}, \eqref{eq:bd-gradient-k3} and
\eqref{eq:bd-rescaled-small} we obtain \(k_4>0\) such that
\begin{equation}\label{eq:bd-scalar-flux-source-L4}
 \begin{cases}
 \|\mathcal G_j(\cdot,s)\|_{L^4(\Omega_j)}
 \le\chi_bm_0^\frac14k_3+E_j\le k_4
 \qquad\text{and}\\[1mm]
 \|\mathcal F_j(\cdot,s)\|_{L^4(\Omega_j)}
 \le\kappa_bm_0^\frac14+E_jk_3\le k_4
 \end{cases}
\end{equation}
for all \(s\in[-T-2,0]\) and \(j\ge j_2\).
Now with 
\[
a:=-T-2,
\]
 the first two equations in
\eqref{eq:bd-rescaled-scalar} can be rewritten in the form
\begin{equation}\label{eq:bd-scalar-duhamel}
 \begin{cases}
 \displaystyle
 N_j(\cdot,s)=e^{(s-a)\Delta_{\Omega_j}}N_j(\cdot,a)
 -\int_a^se^{(s-\sigma)\Delta_{\Omega_j}}\nabla\cdot
 \mathcal G_j(\cdot,\sigma)\dd\sigma,\\[3mm]
 \displaystyle
 C_j(\cdot,s)=e^{(s-a)\Delta_{\Omega_j}}C_j(\cdot,a)
 -\int_a^se^{(s-\sigma)\Delta_{\Omega_j}}
 \mathcal F_j(\cdot,\sigma)\dd\sigma
 \end{cases}
\end{equation}
for \(s\in[a,0]\). Indeed, testing the equation for \(N_j\) against
the Neumann heat kernel transfers the Laplacian to the kernel, and
the boundary terms involving \(\partial_\nu N_j\) and
\(\mathcal G_j\cdot\nu\) cancel due to the total no-flux condition
in \eqref{eq:bd-rescaled-scalar}. We note that by
\eqref{eq:bd-scalar-gradient-Lp} and
\eqref{eq:bd-scalar-flux-source-L4}, the second identity herein may
be differentiated with respect to the spatial variable.

\medskip\noindent
\textbf{Step 3. Moduli of continuity.}
For \(y,y'\in\overline\Omega_j\), the estimates in
\eqref{eq:bd-scalar-operator-increments} imply that for all
\(\varphi\in L^4(\Omega_j)\) and \(\tau\in(0,T+3)\),
\begin{align*}
 \big|\mathcal K_j(\tau)\varphi(y)
 -\mathcal K_j(\tau)\varphi(y')\big|
 &\le k_1\min\Big\{2\tau^{-\frac34}\,,\,
 \rho_j(y,y')\tau^{-\frac54}\Big\}\cdot\|\varphi\|_{L^4(\Omega_j)}\\
 &\le2k_1\rho_j^\gamma(y,y')\tau^{-\frac34-\frac\gamma2}
 \|\varphi\|_{L^4(\Omega_j)},
\end{align*}
where \(\frac34+\frac\gamma2<1\) thanks to our restriction on
\(\gamma\). Similarly, either by adding the operator bounds at two
different times or by integrating the bound for the time
derivative, we obtain that
\[
 \big\|\big(\mathcal K_j(\tau+h)-\mathcal K_j(\tau)\big)\varphi
 \big\|_{L^\infty(\Omega_j)}
 \le k_1\min\Big\{2\tau^{-\frac34}\,,\,
 h\tau^{-\frac74}\Big\}\cdot\|\varphi\|_{L^4(\Omega_j)}
\]
whenever \(\tau>0\) and \(h\in(0,1]\) are such that
\(\tau+h<T+3\). When applied to the integrals in
\eqref{eq:bd-scalar-duhamel}, and to the spatial gradient of the
second of these, the first of these inequalities together with
\eqref{eq:bd-scalar-flux-source-L4} directly yields a spatial
H\"older estimate of the form in \eqref{eq:bd-hoelder}. To compare
the corresponding integrals at times \(s\) and \(s+h\), we estimate
the contribution of the new interval \((s,s+h)\) by a multiple of
\(\int_0^h\tau^{-\frac34}\dd\tau\), and split the integral over the
common past interval \((a,s)\) at time lag \(h\), which leads to a
bound by a multiple of
\[
 \int_0^h\tau^{-\frac34}\dd\tau
 +h\int_h^{T+2}\tau^{-\frac74}\dd\tau
 \le\frac{16}3h^\frac14,
\]
where we note that \(h^\frac14\le h^\frac\gamma2\). We emphasize
that these estimates remain valid when \(s+h=0\), because all
appearing time integrals exclusively involve the past of the
 hitting time, and that this direct argument for time increments avoids any
commutation of \(\nabla\) with the Neumann heat semigroup. 

Finally,
for \(s\in[-T-1,0]\) the time lag in the first summands on the
right-hand sides in \eqref{eq:bd-scalar-duhamel} is at least one,
whence Lemma~\ref{lem:neumann-kernel} together with the boundedness
of \(N_j(\cdot,a)\) and \(C_j(\cdot,a)\) provides bounds for the
spatial and temporal derivatives of these terms, as well as of
\(\nabla e^{(s-a)\Delta_{\Omega_j}}C_j(\cdot,a)\). Combining these
observations establishes \eqref{eq:bd-hoelder} for all
\(j\ge j_0:=j_2\), while
\eqref{eq:bd-scalar-gradient-uniform} has been asserted by
\eqref{eq:bd-gradient-k3} already.
\end{proof}

\begin{remark}
Lemma~\ref{lem:bd-scalar-compactness} provides uniform Hölder estimates
for the rescaled scalar components and the
signal gradient, up to both the moving
boundaries and the rescaled hitting time $s=0$.
Importantly, these estimates require only
the vanishing of the rescaled velocity in
$L^\infty_tL^4_x$, rather than in $L^\infty$.
The intrinsic distance $\rho_j$ accommodates
the geometry of the possibly nonconvex domains
$\Omega_j$, while the uniform kernel estimates
ensure that the constants are independent of $j$.
These properties are essential for constructing
nontrivial ancient limits, including half-plane
limits, while preserving the density peak
and the chemotactic flux.
\end{remark}

\subsection{Interior and half-plane limits.
Proof of Theorem~\texorpdfstring{\ref{thm:bounded-domain}}{1.3}}
\label{sec:bd-half-plane-limit}

We are now prepared to construct a limit object to which the
Liouville property from Corollary~\ref{cor:weak-liouville} can be
applied. Depending on the behavior of
\begin{equation}\label{eq:bd-dj}
 d_j:=\operatorname{dist}(x_j,\partial\Omega),
 \qquad j\ge j_\star,
\end{equation}
relative to the rescaling length \(\lambda_j\), this limit will
either directly be defined in the whole plane, or first be obtained
in a half-plane and then be extended by reflection.

\begin{lemma}\label{lem:bd-limit}
There exist \(y_\star\in\R^2\) as well as functions
\(N\in C^0(\R^2\times(-\infty,0])\) and
\(C\in C^0(\R^2\times(-\infty,0])\) which satisfy the hypotheses of
Corollary~\ref{cor:weak-liouville}, and which are such that
\begin{equation}\label{eq:bd-limit-properties}
 N(y_\star,0)=1
 \qquad\text{and}\qquad
 \int_{\R^2}N(x,t)\dd x\le2m_0
 \quad\text{for all }t\le0.
\end{equation}
\end{lemma}

\begin{proof}
Passing to a subsequence if necessary, we may assume that with
\((d_j)_{j\ge j_\star}\) as in \eqref{eq:bd-dj}, either
\(\frac{d_j}{\lambda_j}\to\infty\) or
\(\frac{d_j}{\lambda_j}\to\ell\) as \(j\to\infty\) with some
\(\ell\ge0\).

\medskip\noindent
\textbf{Step 1. Maximum points far from the boundary in rescaled
coordinates.}
We first consider the case when
\(\frac{d_j}{\lambda_j}\to\infty\) as \(j\to\infty\). Then every
fixed ball centered at the origin is contained in \(\Omega_j\) for
all sufficiently large \(j\), so that intrinsic and Euclidean
distances coincide within any such ball. Therefore,
Lemma~\ref{lem:bd-scalar-compactness}, the Arzel\`a--Ascoli theorem
and a diagonal extraction procedure yield a subsequence along which
\(N_j\to N\), \(C_j\to C\) and \(\nabla C_j\to\nabla C\) in
\(C^0_{\mathrm{loc}}(\R^2\times(-\infty,0])\) with some functions
\(N\) and \(C\) which together with \(\nabla C\) are locally
H\"older continuous, and which due to \eqref{eq:bd-record-bounds}
and Fatou's lemma satisfy \eqref{eq:limit-bounds} as well as
\eqref{eq:bd-limit-properties} with \(y_\star:=0\), even with
\(m_0\) instead of \(2m_0\). Since for each
\(\varphi\in C_0^\infty(\R^2\times(-\infty,0))\), the contributions
of \(U_j\) to the weak formulation of
\eqref{eq:bd-rescaled-scalar} vanish in the limit by
\eqref{eq:bd-rescaled-small}, \eqref{eq:bd-record-bounds} and
\eqref{eq:bd-scalar-gradient-uniform}, we moreover obtain
\eqref{eq:limit-system} in the same manner as in Step~3 in the
proof of Lemma~\ref{lem:ancient-limit}.

\medskip\noindent
\textbf{Step 2. Boundary coordinates and the half-plane limit.}
We next assume that \(\frac{d_j}{\lambda_j}\to\ell\) as
\(j\to\infty\) with some \(\ell\ge0\). For large \(j\), we then let
\(q_j\in\partial\Omega\) be a point nearest to \(x_j\), and observe
that since \(\partial\Omega\) is smooth and compact and thus admits
a uniform tubular neighborhood, we have
\(x_j=q_j+d_j\nu_{\mathrm{in}}(q_j)\), where
\(\nu_{\mathrm{in}}=-\nu\) denotes the inward unit normal. We let
\(\beta_j\) denote an arclength parametrization of \(\partial\Omega\)
near \(q_j\) with \(\beta_j(0)=q_j\), and choose a rotation \(Q_j\)
such that \(Q_je_1=\beta_j'(0)\) and
\(Q_je_2=\nu_{\mathrm{in}}(q_j)\), orienting \(\beta_j\)
accordingly. Translating to \(q_j\) and rotating by
\(Q_j^{\mathsf T}\), which preserves all estimates obtained so far,
and without changing notation for the transformed domains and
functions, we then obtain that the rescaled maximum point is
\((0,\frac{d_j}{\lambda_j})\), and that the domains \(\Omega_j\)
locally approach the half-plane
\[
\mathbb H:=\{z\in\R^2\mid z_2>0\}.
\]
 More precisely, letting
\begin{equation}\label{eq:bd-normal-coordinates}
 \Psi_j(z_1,z_2)
 :=\lambda_j^{-1}Q_j^{\mathsf T}
 \big(\beta_j(\lambda_jz_1)-q_j\big)
 +z_2Q_j^{\mathsf T}
 \nu_{\mathrm{in}}\big(\beta_j(\lambda_jz_1)\big)
\end{equation}
we obtain normal coordinates with the properties that on every
compact rectangle in \(\overline{\mathbb H}\), \(\Psi_j\) is defined
for all sufficiently large \(j\), that \(D\Psi_j\) is uniformly
invertible there, and that
\begin{equation}\label{eq:bd-chart-convergence}
 \Psi_j\to\mathrm{id}
 \qquad\text{in }C^2_{\mathrm{loc}}(\overline{\mathbb H};\R^2)
 \quad\text{as }j\to\infty,
\end{equation}
as can be seen by differentiating
\eqref{eq:bd-normal-coordinates} and using the smoothness of
\(\partial\Omega\). In particular, images of line segments under
\(\Psi_j\) are paths of uniformly controlled length, so that on each
such rectangle, \(\rho_j(\Psi_j(z),\Psi_j(z'))\) is bounded by a
multiple of \(|z-z'|\), and the transformed maximum point is exactly
\(\Psi_j(0,\frac{d_j}{\lambda_j})\).

We now pull back the rescaled scalars by these charts and once more
invoke Lemma~\ref{lem:bd-scalar-compactness} and the
Arzel\`a--Ascoli theorem to obtain a subsequence along which with
some locally H\"older continuous functions \(N\), \(C\) and \(W\) on
\(\overline{\mathbb H}\times(-\infty,0]\) we have
\begin{equation}\label{eq:bd-half-plane-convergence}
 N_j\circ\Psi_j\to N,\qquad
 C_j\circ\Psi_j\to C
 \qquad\text{and}\qquad
 (\nabla C_j)\circ\Psi_j\to W
 \qquad\text{in }C^0_{\mathrm{loc}}
 \big(\overline{\mathbb H}\times(-\infty,0]\big)
\end{equation}
as \(j\to\infty\). Since
\(\nabla_z(C_j\circ\Psi_j)
=D\Psi_j^{\mathsf T}\cdot(\nabla C_j)\circ\Psi_j\), from
\eqref{eq:bd-chart-convergence} it follows that \(W=\nabla C\), and
as on \(\{z_2=0\}\) the boundary condition for \(C_j\) in
\eqref{eq:bd-rescaled-scalar} and \eqref{eq:bd-normal-coordinates}
ensure that
\[
 \partial_2(C_j\circ\Psi_j)
 =\big((\nabla C_j)\circ\Psi_j\big)\cdot
 Q_j^{\mathsf T}\nu_{\mathrm{in}}\big(\beta_j(\lambda_jz_1)\big)=0,
\]
we moreover obtain that
\begin{equation}\label{eq:bd-limit-signal-normal}
 \partial_2C(z_1,0,t)=0
 \qquad\text{for all \(z_1\in\R\) and }t\le0.
\end{equation}
Apart from that, the uniform convergence up to the time zero, along
with the hypothesis that \(\frac{d_j}{\lambda_j}\to\ell\), implies
that
\begin{equation}\label{eq:bd-half-plane-peak}
 N\big((0,\ell),0\big)=1,
\end{equation}
which is valid also if \(\ell=0\), while for each compact rectangle
\(\Pi \subset\mathbb H\) and any \(t\le0\),
\[
 \int_{\Pi}N(z,t)\dd z
 =\lim_{j\to\infty}\int_{\Pi}(N_j\circ\Psi_j)(z,t)\cdot
 \big|\det D\Psi_j(z)\big|\dd z\le m_0
\]
due to \eqref{eq:bd-record-bounds}, so that
\begin{equation}\label{eq:bd-half-plane-mass}
 \int_{\mathbb H}N(z,t)\dd z\le m_0
 \qquad\text{for all }t\le0.
\end{equation}

\medskip\noindent
\textbf{Step 3. Passing the boundary conditions through the weak
equations.}
In order to preserve the no-flux condition for the density in a weak
form, without any need for a classical normal trace of \(\nabla N\)
at this stage, we fix
\(\varphi\in C_0^\infty(\overline{\mathbb H}\times(-\infty,0))\)
such that \(\partial_2\varphi=0\) on \(\{z_2=0\}\), and for large
\(j\) we let \(\varphi_j:=\varphi\circ\Psi_j^{-1}\) on the image of a
rectangle which contains the spatial support of \(\varphi\),
extended by zero to all of \(\overline\Omega_j\times(-\infty,0)\).
As the \(z_2\)-direction at the wall corresponds to the inward unit
normal on \(\partial\Omega_j\), we then have
\(\partial_\nu\varphi_j=0\) on \(\partial\Omega_j\), so that on
testing \eqref{eq:bd-rescaled-scalar} by \(\varphi_j\) we infer
that
\begin{equation}\label{eq:bd-scalars-weak-neumann}
 \begin{cases}
 \displaystyle
 \int_{-\infty}^0\int_{\Omega_j}\Big\{
 N_j\cdot(\partial_s\varphi_j+\Delta\varphi_j)
 +\mathcal G_j\cdot\nabla\varphi_j\Big\}\dd y\dd s=0,\\[3mm]
 \displaystyle
 \int_{-\infty}^0\int_{\Omega_j}\Big\{
 C_j\cdot(\partial_s\varphi_j+\Delta\varphi_j)
 -\mathcal F_j\varphi_j\Big\}\dd y\dd s=0.
 \end{cases}
\end{equation}
Indeed, the boundary integral appearing in the course of the
integrations by parts in the equation for \(N_j\) is
\[
 \int_{-\infty}^0\int_{\partial\Omega_j}\Big\{
 (\nabla N_j-\mathcal G_j)\cdot\nu\,\varphi_j
 -N_j\partial_\nu\varphi_j\Big\}\dd \mathcal H^1 \dd s,
\]
and hence vanishes, and the same is true for the corresponding
integral in the equation for \(C_j\), since both \(C_j\) and
\(\varphi_j\) satisfy homogeneous Neumann boundary conditions. To
transform \eqref{eq:bd-scalars-weak-neumann} to the fixed
half-plane, we write 
\[
J_j:=|\det D\Psi_j|,\qquad  \mbox{ and }\qquad
 \mathcal M_j:=(D\Psi_j)^{\mathsf T}D\Psi_j,
 \]
  and note that then
\[
 (\nabla_y\varphi_j)\circ\Psi_j
 =D\Psi_j^{-\mathsf T}\nabla_z\varphi
 \qquad\text{and}\qquad
 (\Delta_y\varphi_j)\circ\Psi_j
 =J_j^{-1}\nabla_z\cdot
 \big(J_j\mathcal M_j^{-1}\nabla_z\varphi\big),
\]
where \(J_j\to1\) and \(\mathcal M_j\to I\) in \(C^1\) on the
support of \(\varphi\) by \eqref{eq:bd-chart-convergence}. As the
integrals containing \(U_j\) are bounded by a multiple of
\(\sup_s\|U_j(\cdot,s)\|_{L^4(\Omega_j)}\), with the supremum being
taken over the temporal support of \(\varphi\), and thus vanish in
the limit by \eqref{eq:bd-rescaled-small}, from
\eqref{eq:bd-half-plane-convergence} we therefore obtain that
\begin{equation}\label{eq:bd-limit-half-plane-weak}
 \begin{cases}
 \displaystyle
 \int_{-\infty}^0\int_{\mathbb H}\Big\{
 N\cdot(\varphi_t+\Delta\varphi)
 +N\chi(C)\nabla C\cdot\nabla\varphi\Big\}\dd z\dd t=0,\\[3mm]
 \displaystyle
 \int_{-\infty}^0\int_{\mathbb H}\Big\{
 C\cdot(\varphi_t+\Delta\varphi)
 -N\kappa(C)\varphi\Big\}\dd z\dd t=0
 \end{cases}
\end{equation}
for any such \(\varphi\).

\medskip\noindent
\textbf{Step 4. Even reflection at the level of the weak
equations.}
We  let  \(\mathcal R:=\operatorname{diag}(1,-1)\) denote the reflection \((z_1,z_2)\mapsto(z_1,-z_2)\) across \(\{z_2=0\}\) and
\[
 \widetilde N(z,t):=N(z_1,|z_2|,t)
 \qquad\text{and}\qquad
 \widetilde C(z,t):=C(z_1,|z_2|,t),
 \qquad z=(z_1,z_2)\in\R^2,\ t\le0.
\]
Then \(\widetilde C(\cdot,t)\) is locally Lipschitz continuous, and
its weak gradient satisfies
\begin{equation}\label{eq:bd-reflection-gradient}
 \nabla\widetilde C(z,t)=\nabla C(z,t)
 \qquad\text{and}\qquad
 \nabla\widetilde C(\mathcal Rz,t)=\mathcal R\nabla C(z,t)
 \qquad\text{for all \(z\in\mathbb H\) and }t\le0,
\end{equation}
so that its tangential component is even and its normal component
is odd with respect to \(z_2\). Accordingly, writing
\[
V:=\chi(C)\nabla C\qquad\mbox{ and } \qquad F:=N\kappa(C)
\] in
\(\mathbb H\times(-\infty,0)\), for
\(\widetilde V:=\chi(\widetilde C)\nabla\widetilde C\) and
\(\widetilde F:=\widetilde N\kappa(\widetilde C)\) we have
\(\widetilde V(\mathcal Rz,t)=\mathcal RV(z,t)\) and
\(\widetilde F(\mathcal Rz,t)=F(z,t)\) for all \(z\in\mathbb H\) and
\(t<0\). Now given an arbitrary
\(\psi\in C_0^\infty(\R^2\times(-\infty,0))\), we let
\[
 \varphi(z,t):=\psi(z,t)+\psi(\mathcal Rz,t),
 \qquad z\in\overline{\mathbb H},\ t<0,
\]
and observe that \(\varphi\) is admissible in
\eqref{eq:bd-limit-half-plane-weak}, because
\(\partial_2\varphi(z_1,0,t)
=\partial_2\psi(z_1,0,t)-\partial_2\psi(z_1,0,t)=0\) for all
\(z_1\in\R\) and \(t<0\). Since
\begin{align*}
 \nabla\varphi(z,t)
 &=\nabla\psi(z,t)+\mathcal R\nabla\psi(\mathcal Rz,t)
 \qquad\text{and}\\
 (\partial_t+\Delta)\varphi(z,t)
 &=(\partial_t+\Delta)\psi(z,t)
 +(\partial_t+\Delta)\psi(\mathcal Rz,t)
\end{align*}
for all \(z\in\mathbb H\) and \(t<0\), splitting integrals over
\(\R^2\) into their parts over the two half-planes and substituting
\(z\mapsto\mathcal Rz\) in the lower half-plane shows that
\begin{align*}
 \int_{-\infty}^0\int_{\R^2}\widetilde N\cdot
 (\psi_t+\Delta\psi)\dd z\dd t
 &=\int_{-\infty}^0\int_{\mathbb H}N\cdot
 (\varphi_t+\Delta\varphi)\dd z\dd t,\\
 \int_{-\infty}^0\int_{\R^2}\widetilde N\widetilde V\cdot
 \nabla\psi\dd z\dd t
 &=\int_{-\infty}^0\int_{\mathbb H}NV\cdot\big\{\nabla\psi(z,t)
 +\mathcal R\nabla\psi(\mathcal Rz,t)\big\}\dd z\dd t\\
 &=\int_{-\infty}^0\int_{\mathbb H}NV\cdot\nabla\varphi\dd z\dd t
 \qquad\text{and}\\
 \int_{-\infty}^0\int_{\R^2}\Big\{\widetilde C\cdot
 (\psi_t+\Delta\psi)-\widetilde F\psi\Big\}\dd z\dd t
 &=\int_{-\infty}^0\int_{\mathbb H}\Big\{C\cdot
 (\varphi_t+\Delta\varphi)-F\varphi\Big\}\dd z\dd t.
\end{align*}
Therefore, \eqref{eq:bd-limit-half-plane-weak} implies that
\begin{equation}\label{eq:bd-reflected-system}
 \begin{cases}
 \displaystyle
 \int_{-\infty}^0\int_{\R^2}\Big\{
 \widetilde N\cdot(\psi_t+\Delta\psi)
 +\widetilde N\chi(\widetilde C)\nabla\widetilde C\cdot\nabla\psi
 \Big\}\dd z\dd t=0
 \qquad\text{and}\\[3mm]
 \displaystyle
 \int_{-\infty}^0\int_{\R^2}\Big\{
 \widetilde C\cdot(\psi_t+\Delta\psi)
 -\widetilde N\kappa(\widetilde C)\psi\Big\}\dd z\dd t=0
 \end{cases}
\end{equation}
for all \(\psi\in C_0^\infty(\R^2\times(-\infty,0))\), which means
that \((\widetilde N,\widetilde C)\) satisfies
\eqref{eq:limit-system}. In particular, no measure supported on
\(\{z_2=0\}\) appears in either of these identities, and we
underline that this has been deduced from the weak formulation in
\eqref{eq:bd-limit-half-plane-weak} alone, without any reference to
a classical Neumann boundary condition for \(N\).

It remains to observe that even reflection preserves the local
H\"older continuity of \(N\) and \(C\), and of the tangential
component of \(\nabla C\), and that also the normal component of
\(\nabla\widetilde C\) is locally H\"older continuous in
\(\R^2\times(-\infty,0]\), because \eqref{eq:bd-limit-signal-normal}
warrants that for points \(z\) and \(z'\) on opposite sides of
\(\{z_2=0\}\), the corresponding difference is bounded by a multiple
of \(|z_2|^\gamma+|z_2'|^\gamma\), and hence of \(|z-z'|^\gamma\),
for some \(\gamma\in(0,1)\). As moreover
\(0\le\widetilde N\le1\) and \(0\le\widetilde C\le b\) by
\eqref{eq:bd-record-bounds}, and as
\[
 \int_{\R^2}\widetilde N(z,t)\dd z
 =2\int_{\mathbb H}N(z,t)\dd z\le2m_0
 \qquad\text{for all }t\le0
\]
by \eqref{eq:bd-half-plane-mass}, in view of
\eqref{eq:bd-half-plane-peak} we conclude that
\((\widetilde N,\widetilde C)\) has all the claimed properties if we
let \(y_\star:=(0,\ell)\).
\end{proof}

Our main result on global solvability in bounded domains can now be
obtained in precisely the same manner as its whole-plane
counterpart.

\begin{proof}[Proof of Theorem~\ref{thm:bounded-domain}]
 Let \(T_{\max}\) and \((n,c,u)\) be as in
Lemma~\ref{lem:bd-local}. If \(n\) were unbounded in
\(\Omega\times(0,T_{\max})\), then since \eqref{eq:bd-class} ensures
boundedness of \(n\) in \(\Omega\times(0,T)\) for all
\(T\in(0,T_{\max})\), the hypothesis \eqref{eq:bd-unbounded} would be
satisfied, so that  with \(y_\star\), \(N\) and \(C\) taken
from Lemma~\ref{lem:bd-limit} we could draw on
Corollary~\ref{cor:weak-liouville} to infer that \(N\equiv0\) in
\(\R^2\times(-\infty,0)\), which by continuity of \(N\) would be
incompatible with the first property in
\eqref{eq:bd-limit-properties}.  Consequently, \(n\) is
bounded in \(\Omega\times(0,T_{\max})\), which in view of
Lemma~\ref{lem:bd-continuation} implies that \(T_{\max}=\infty\), and
which thereby also yields the claimed bound for \(n\). The remaining
properties have been asserted by Lemma~\ref{lem:bd-local}. 
\end{proof}

\appendix
\section{Proof of Lemma~\texorpdfstring{\ref{prop:local-continuation}}{2.2}}
\label{app:local-proof}

In this appendix we provide the proof of
Lemma~\ref{prop:local-continuation} on local solvability and
extensibility in the whole plane. Accordingly, we assume
\eqref{eq:coefficients}, \eqref{eq:Phi} and \eqref{eq:init}, and we
let \(m_0\), \(b\) and \(\kappa_b\) be as in \eqref{eq:mb}, and
\((\eta_R)_{R>0}\) as in \eqref{eq:cutoff}.

\begin{proof}[Proof of Lemma~\ref{prop:local-continuation}]
Lemma~\ref{lem:kernels} provides \(k_1>0\) such that
\begin{equation}\label{eq:local-kernel-norms}
 \begin{cases}
 \|\nabla G_t\|_{L^1(\R^2)}
 +\|\nabla\mathbb G_t\|_{L^1(\R^2)}
 +\|\mathbb G_t\|_{L^2(\R^2)}\le k_1t^{-\frac12}
 \qquad\text{and}\\[1mm]
 \|\mathbb G_t\|_{L^4(\R^2)}\le k_1t^{-\frac34}
 \end{cases}
 \qquad\text{for all }t>0,
\end{equation}
so that no \(L^\infty\) bound for \(\P\) will be needed below.
Moreover, we extend \(\chi\) and \(\kappa\) from \([0,b]\) to bounded
and Lipschitz continuous functions on \(\R\) with \(\kappa\ge0\), and
interpret \eqref{eq:local-mild-n} and \eqref{eq:local-mild-c}
accordingly. Since Step~2 will show that \(0\le c\le b\), this does
not affect the solution.

\medskip\noindent
\textbf{Step 1. Local mild solutions.}
We let \(X\) denote the space of all triples \((n,c,u)\) of functions
on \(\R^2\)  with the spatial regularity
	prescribed  in \eqref{eq:local-class}
and with \(\nabla\cdot u=0\), normed by
\begin{align*}
 \|(n,c,u)\|_X
 &:=\|n\|_{L^1(\R^2)}+\|n\|_{L^\infty(\R^2)}
 +\|c\|_{L^1(\R^2)}+\|c\|_{L^\infty(\R^2)}
 +\|\nabla c\|_{L^\infty(\R^2)}\\
 &\quad\ +\|u\|_{L^2(\R^2)}+\|u\|_{L^\infty(\R^2)},
\end{align*}
so that for \(a\ge0\) and \(h>0\), the mild solutions of
\eqref{eq:system} on \([a,a+h]\) introduced in
Section~\ref{sec:local} are precisely those
\((n,c,u)\in C^0([a,a+h];X)\) which satisfy
\eqref{eq:local-mild-n}--\eqref{eq:local-mild-u} for all
\(t\in[a,a+h]\). On a ball of radius \(R>0\) in \(C^0([a,a+h];X)\), the functions
\(n(u+\chi(c)\nabla c)\), \(uc\) and \(n\kappa(c)\) are Lipschitz
continuous with values in \(L^1(\R^2)\cap L^\infty(\R^2)\),
\(u\cdot\nabla c=\nabla\cdot(uc)\) with values in \(L^\infty(\R^2)\),
and \(u\otimes u\) and \(n\nabla\Phi\) with values in
\(L^2(\R^2)\cap L^\infty(\R^2)\), so that by
\eqref{eq:local-kernel-norms} and \eqref{eq:oseen-l2}, the nonlinear
part of the mild map is bounded and Lipschitz continuous there with
constants not exceeding \(k_2(R)\cdot(h+h^\frac12)\) for some
\(k_2(R)>0\). As convolution with \(\mathbb G_t\in L^2(\R^2)\) takes
\(L^2(\R^2)\) into \(\BUC(\R^2)\) even when \(\nabla\Phi\) fails to be
uniformly continuous, and as all appearing time singularities are
integrable, this map takes values in \(C^0([a,a+h];X)\). The
contraction mapping principle thus yields a mild solution on
\([a,a+h]\), unique by a restart on shorter intervals, for some
\(h>0\) depending only on the norm of the data in \(X\), on the
extended coefficients and on \(\|\nabla\Phi\|_{L^\infty(\R^2)}\).
Since \eqref{eq:local-mild-u} preserves the identity
\(\nabla\cdot u=0\), a standard extension procedure provides
\(T_{\max}\in(0,\infty]\) such that
\begin{equation}\label{eq:local-ext-X}
 \text{if \(T_{\max}<\infty\),\quad then\quad}
 \limsup_{t\nearrow T_{\max}}\|(n,c,u)(\cdot,t)\|_X=\infty.
\end{equation}

\medskip\noindent
\textbf{Step 2. Positivity and mass balances.}
Let \(T\in(0,T_{\max})\). Since \(u+\chi(c)\nabla c\) is bounded in
\(\R^2\times(0,T)\), the density flux belongs to
\(L^2(\R^2\times(0,T))\), so that a heat energy estimate shows that
\(n\) lies in \(L^2((0,T);W^{1,2}(\R^2))\). Testing the first
equation in \eqref{eq:system} by \(n_-:=\max\{-n,0\}\), as can be
justified by passing to the limit in regularized divergence-form
equations, we thus obtain
\[
 \frac12\frac{\dd}{\dd t}\int_{\R^2}n_-^2\dd x
 +\int_{\R^2}|\nabla n_-|^2\dd x
 \le\|u+\chi(c)\nabla c\|_{L^\infty(\R^2)}
 \|n_-\|_{L^2(\R^2)}\|\nabla n_-\|_{L^2(\R^2)}
\]
for all \(t\in(0,T)\), and hence \(n_-\equiv0\) by Young's inequality
and Gronwall's lemma. In the same manner, writing
\(n\kappa(c)=\alpha c\) with some bounded function \(\alpha\), as
possible since \(\kappa\) is Lipschitz continuous with
\(\kappa(0)=0\), we find that \(c\ge0\), whereupon testing by
\((c-b)_+\) yields \(c\le b\), because \(n\kappa(c)\ge0\) and the
divergence-free transport term does not contribute. Finally, testing
the first two equations in \eqref{eq:system} by the cut-off
functions \(\eta_R\) from \eqref{eq:cutoff} produces, apart from
correspondingly localized versions of the terms appearing in
\eqref{eq:local-mass} and \eqref{eq:local-cmass}, only integrals
containing derivatives of \(\eta_R\), which by
\eqref{eq:cutoff}, \eqref{eq:local-class} and the identity
\(\nabla\cdot u=0\) are bounded by a multiple of \(R^{-2}+R^{-1}\)
for fixed \(t\in(0,T_{\max})\). As \(0\le n\kappa(c)\le\kappa_bn\),
both mass identities follow by dominated convergence on letting
\(R\to\infty\).

\medskip\noindent
\textbf{Step 3. Energy regularity of the velocity.}
Let \(T\in(0,T_{\max})\), so that \(f:=n\nabla\Phi\) is bounded in
\(L^2(\R^2)\) on \((0,T)\). We apply spatial difference quotient
operators \(D_\zeta\), \(\zeta\in\R^2\setminus\{0\}\), to
\eqref{eq:local-mild-u}, and use \eqref{eq:local-kernel-norms}, the
inequality \(\|D_\zeta(u\otimes u)\|_{L^2(\R^2)}
\le2\|u\|_{L^\infty(\R^2)}\|D_\zeta u\|_{L^2(\R^2)}\), and the bound
\(\|D_\zeta\mathbb G_t*f\|_{L^2(\R^2)}
\le k_3t^{-\frac12}\|f\|_{L^2(\R^2)}\), which by Plancherel's theorem
holds with some \(k_3>0\) independent of \(\zeta\), to find \(k_4>0\)
such that \(Y_\zeta(t):=\|D_\zeta u(\cdot,t)\|_{L^2(\R^2)}\) satisfies
\[
 Y_\zeta(t)\le Y_\zeta(a)
 +k_4\int_a^t(t-\sigma)^{-\frac12}\cdot
 \big\{Y_\zeta(\sigma)+1\big\}\dd\sigma
 \qquad\text{whenever }0\le a<t\le T.
\]
Since \(Y_\zeta(0)\) does not exceed \(\|\nabla u_0\|_{L^2(\R^2)}\),
absorbing the convolution term on successive short intervals shows
that \(\nabla u\) is bounded in \(L^2(\R^2)\) on \((0,T)\). For the
vorticity \(\omega:=\partial_1u_2-\partial_2u_1\), both \(u\omega\)
and \(f\) thus belong to \(L^2(\R^2\times(0,T))\), whence the heat
energy estimate for the vorticity equation yields
\(\nabla\omega\in L^2(\R^2\times(0,T))\).

\medskip\noindent
\textbf{Step 4. Classical regularity at positive times.}
Let \(\gamma\in(0,1)\). Since \eqref{eq:kernel-shift} and
corresponding shift estimates for \(\nabla\mathbb G_t\) in
\(L^1(\R^2)\) and for \(\mathbb G_t\) in \(L^2(\R^2)\) involve
integrable time singularities, the mild formulas, when also applied
over short time increments, show that \(n,c,\nabla c\) and \(u\) are
H\"older continuous in space and time with exponents \(\gamma\) and
\(\frac\gamma2\), uniformly on compact subsets of \((0,T_{\max})\).
Interior parabolic Schauder estimates hence yield
\(c\in C^{2+\gamma,1+\frac\gamma2}_{\mathrm{loc}}
(\R^2\times(0,T_{\max}))\) and, when applied to the density equation
first in divergence form and then after expanding the flux,
classical regularity of \(n\). As for the velocity, the
representation of \(\mathbb G_t\) and the Gaussian scaling show that
for \(k\in\{2,3\}\), \(\nabla^k\mathbb G_t\) has vanishing integral
and satisfies
\(\int_{\R^2}|z|^\gamma|\nabla^k\mathbb G_t(z)|\dd z
\le k_5t^{\frac{\gamma-k}2}\) for all \(t>0\) with some \(k_5>0\).
Differentiating \eqref{eq:local-mild-u}, subtracting the value of
\(u\otimes u\) at the evaluation point, and splitting time integrals
at the lag \(|z|^2\) when estimating increments at spatial
separation \(|z|\le1\), we thus see that the tensor part of
\(\nabla u\) is H\"older continuous in space with exponent
\(\gamma\). As \(f\) is bounded in \(L^q(\R^2)\) for each
\(q\in(2,\infty)\), uniformly on compact time intervals, the same
splitting applies to the force term, now based on
\eqref{eq:oseen-derivatives} in \(L^{q'}(\R^2)\) with
\(q>\frac2{1-\gamma}\), and the semigroup formula over short time
increments shows that \(\nabla u\) is H\"older continuous also in
time.

Consequently, \(g:=n\nabla\Phi-(u\cdot\nabla)u\) is locally H\"older
continuous in \(\R^2\times(0,T_{\max})\), bounded in \(L^2(\R^2)\)
uniformly on compact subsets of \((0,T_{\max})\), and H\"older
continuous in time, with some exponent \(\sigma_0>0\), as an
\(L^\infty(\R^2)\)-valued function. Standard estimates for singular
integral operators of order zero thus show that the pressure
gradient \((I-\P)g\) is locally H\"older continuous in space and,
upon splitting the principal-value integral at the radii
\(h^\frac{\sigma_0}\gamma\) and \(h^{-\sigma_0}\) for time increments
of length \(h\in(0,1)\), also in time, the three resulting parts
being of order \(h^{\sigma_0}\), \(h^{\sigma_0}\ln\frac1h\) and
\(h^{\sigma_0}\) by the cancellation property of the kernel, its
bound \(K|z|^{-2}\) and the Cauchy--Schwarz inequality, where
\(\gamma\) is reduced if necessary. Interior Schauder estimates
applied to \(u_t-\Delta u=g-\nabla p\) thus complete the derivation
of classical regularity.

\medskip\noindent
\textbf{Step 5. The extensibility criterion.}
Suppose that \(T_{\max}<\infty\), but that with some \(k_6>0\) we
have \(\|n(\cdot,t)\|_{L^\infty(\R^2)}\le k_6\) for all
\(t\in(0,T_{\max})\). Then
\(\|f(\cdot,t)\|_{L^2(\R^2)}
\le\|\nabla\Phi\|_{L^\infty(\R^2)}\cdot(m_0k_6)^\frac12\) for all
\(t\in(0,T_{\max})\) by \eqref{eq:local-mass}, so that the standard
energy inequality for the third equation in \eqref{eq:system} and
Gronwall's lemma bound \(u\) in \(L^2(\R^2)\). As the divergence-free
transport term in the vorticity equation
\(\omega_t-\Delta\omega+u\cdot\nabla\omega
=\partial_1f_2-\partial_2f_1\) does not contribute to the associated
energy identity, we moreover have
\[
 \frac12\frac{\dd}{\dd t}\int_{\R^2}\omega^2\dd x
 +\int_{\R^2}|\nabla\omega|^2\dd x
 \le\|f\|_{L^2(\R^2)}\|\nabla\omega\|_{L^2(\R^2)}
 \qquad\text{for all }t\in(0,T_{\max}),
\]
both testing procedures being justified by means of spatial cut-offs
and regularization in the energy spaces from Step~3. By Young's
inequality, the identity
\(\|\nabla u\|_{L^2(\R^2)}=\|\omega\|_{L^2(\R^2)}\) for
divergence-free fields from \(W^{1,2}(\R^2;\R^2)\), and
\eqref{eq:planar-l4}, we thus find \(k_7>0\) such that for all
\(t\in(0,T_{\max})\), the norms of \(f(\cdot,t)\) in \(L^2(\R^2)\), of
\(u(\cdot,t)\) in \(W^{1,2}(\R^2)\) and of
\((u\cdot\nabla)u(\cdot,t)\) in \(L^\frac43(\R^2)\) do not exceed
\(k_7\). Rewriting the tensor term in
\eqref{eq:local-mild-u} in the form
\(-\mathbb G_{t-\sigma}*(u\cdot\nabla)u\), for fixed
\(a\in(0,T_{\max})\) we therefore infer from
\eqref{eq:local-kernel-norms} that with some \(k_8>0\),
\begin{equation}\label{eq:local-u-bound}
 \|u(\cdot,t)\|_{L^\infty(\R^2)}
 \le\|u(\cdot,a)\|_{L^\infty(\R^2)}
 +k_1k_7\int_a^t\Big\{(t-\sigma)^{-\frac34}
 +(t-\sigma)^{-\frac12}\Big\}\dd\sigma
 \le k_8
\end{equation}
for all \(t\in(a,T_{\max})\). Accordingly, by
\eqref{eq:local-mild-c} and \eqref{eq:local-kernel-norms},
\(y(t):=\|\nabla c(\cdot,t)\|_{L^\infty(\R^2)}\),
\(t\in[a,T_{\max})\), satisfies
\[
 y(t)\le y(a')+k_1\int_{a'}^t(t-\sigma)^{-\frac12}
 \cdot\big\{k_8y(\sigma)+\kappa_bk_6\big\}\dd\sigma
 \qquad\text{whenever }a\le a'<t<T_{\max}.
\]
Fixing \(h>0\) such that \(2k_1k_8h^\frac12\le\frac12\), by
continuity of \(y\) we conclude that
\(\sup_{t\in[a',t']}y(t)\le2y(a')+4k_1\kappa_bk_6h^\frac12\) whenever
\(a\le a'<t'<T_{\max}\) and \(t'\le a'+h\), so that \(y\) is bounded
on \([a,T_{\max})\) after finitely many iterations. Together with
\eqref{eq:local-mass}, \eqref{eq:local-cmass}, the inequality
\(0\le c\le b\), the bound for \(u\) in \(L^2(\R^2)\) and
\eqref{eq:local-u-bound}, this implies that
\(\|(n,c,u)(\cdot,t)\|_X\) remains bounded as \(t\nearrow T_{\max}\),
which contradicts \eqref{eq:local-ext-X} and thereby establishes
\eqref{eq:local-continuation}.
\end{proof}

\section{Proof of Lemma~\texorpdfstring{\ref{lem:bd-local}}{5.2}}
\label{app:bd-local-proof}

We next prove the bounded-domain counterpart
Lemma~\ref{lem:bd-local}. Here we adopt the standing assumptions and
the notation from Section~\ref{sec:bounded-domain}. In particular,
\(\Omega\subset\R^2\) is a bounded domain with smooth boundary,
\eqref{eq:coefficients} and \eqref{eq:bd-init} hold, and \(m_0\) and
\(b\) are as defined at the beginning of that section. The Neumann
heat kernel estimates from Lemma~\ref{lem:neumann-kernel} which are
used below will be established independently in
Appendix~\ref{app:neumann-kernel}.

\begin{proof}[Proof of Lemma~\ref{lem:bd-local}]
As in Appendix~\ref{app:local-proof}, we extend \(\chi\) to a bounded \(C^{1,\theta}\) function on \(\R\) with bounded derivative, and extend
	\(\kappa\) to a bounded, nonnegative Lipschitz function on \(\R\) satisfying \(\kappa(0)=0\). These extensions do not affect the solution, since \(0\le c\le b\) will be established below.
Given \(a\ge0\) and \(h>0\), we consider mild solutions of  \eqref{eq:system} and  \eqref{eq:bd-problem} on \([a,a+h]\) in the sense of
\eqref{eq:bd-mild-n}--\eqref{eq:bd-mild-u}. On a ball of radius
\(R>0\) in the space of all functions with regularity properties as
in \eqref{eq:bd-class} on \([a,a+h]\), normed by
\(\sup_{t\in[a,a+h]}\{\|n(\cdot,t)\|_{L^\infty(\Omega)}
+\|c(\cdot,t)\|_{C^1(\overline\Omega)}
+\|u(\cdot,t)\|_{L^4(\Omega)}\}\), the functions
\(n\chi(c)\nabla c\) and \(n\kappa(c)\) are Lipschitz continuous with
values in \(L^\infty(\Omega)\), \(nu\) and \(u\cdot\nabla c\) with
values in \(L^4(\Omega)\), \(u\otimes u\) with values in
\(L^2(\Omega)\), and \(n\nabla\Phi\) with values in \(L^1(\Omega)\).
As the corresponding estimates in \eqref{eq:bd-neumann-first},
\eqref{eq:bd-stokes-div} and \eqref{eq:bd-stokes-l1} involve time
singularities not stronger than \(t^{-\frac34}\), the nonlinear part
of the mild map is bounded and Lipschitz continuous on this ball
with constants not exceeding \(k_1(R)\cdot(h+h^\frac12+h^\frac14)\)
for some \(k_1(R)>0\). Since the linear terms are strongly continuous
in the chosen spaces by Lemma~\ref{lem:bd-semigroups}, the
contraction mapping principle provides a unique mild solution on
\([a,a+h]\) for some \(h>0\) depending only on the norm of the data
at the starting time, on the coefficients and on \(\Omega\), and a
standard extension argument yields \(T_{\max}\in(0,\infty]\) such
that \eqref{eq:bd-ext} holds.

At positive times, restarting \eqref{eq:bd-mild-u} on time intervals
with successively increased positive left endpoints, from
Lemma~\ref{lem:bd-semigroups}~i) we first obtain bounds for \(u\) in
\(L^8(\Omega)\), as the kernels acting on the tensor in
\(L^2(\Omega)\) and on the force in \(L^1(\Omega)\) both involve the
integrable factor \(t^{-\frac78}\), and then in \(L^\infty(\Omega)\),
with factors \(t^{-\frac34}\) and \(t^{-\frac14}\) for tensor and
force in \(L^4(\Omega)\). Fixing \(p\in(4,\infty)\) and
\(\frac1p<\beta<\alpha<\frac12\), from the analyticity of the Stokes
semigroup and \eqref{eq:bd-stokes-div} we next infer that
\(A_\Omega^\alpha u\) is bounded in \(L^p(\Omega)\), since
\(t^{-\alpha-\frac12}\) is integrable, and that with some \(k_2>0\),
\[
 \big\|A_\Omega^\beta\big(u(\cdot,t+h)-u(\cdot,t)\big)
 \big\|_{L^p(\Omega)}
 \le k_2\cdot\big(h^{\alpha-\beta}+h^{\frac12-\beta}\big),
\]
the summands controlling
\(A_\Omega^\beta(e^{-hA_\Omega}-1)u(\cdot,t)\) and the contribution
of the time interval \((t,t+h)\), respectively. As
\(D(A_\Omega^\beta)\) is continuously embedded into
\(C^\delta(\overline\Omega)\) for some \(\delta>0\)
\cite{GigaStokesFractional}, \(u\) is H\"older continuous in
\(\overline\Omega\times[t_\star,T]\) whenever
\(0<t_\star<T<T_{\max}\). 
Consequently, the scalar flux and the scalar source are bounded, so that
the kernel estimates from Lemma~\ref{lem:neumann-kernel} below yield
H\"older continuity of \(n\), \(c\) and \(\nabla c\) on compact subsets of
\(\overline\Omega\times(0,T_{\max})\).
Boundary Schauder estimates, applied to the signal equation and to
the density equation, the latter first in divergence form and then
after expanding the flux, thereupon show that \(c\) and \(n\) are
classical solutions, and the regularity theory for the Stokes system
under no-slip boundary conditions, applied with H\"older continuous
drift \(u\) and force \(n\nabla\Phi\), yields classical regularity
of the velocity and the pressure.

Since \(\nabla\cdot u=0\) in \(\Omega\) and \(u=0\) on
\(\partial\Omega\), and since the boundary terms stemming from
diffusion and taxis cancel by the no-flux conditions in
\eqref{eq:bd-problem}, the tests from Step~2 in the proof of
Lemma~\ref{prop:local-continuation} can be repeated with \(\R^2\)
replaced by \(\Omega\) to show that \(n\ge0\) and \(0\le c\le b\),
whereas \eqref{eq:bd-mass} results from an integration of the first
two equations in \eqref{eq:system} over \(\Omega\).
\end{proof}

\section{Neumann heat kernel estimates on rescaled domains}
\label{app:neumann-kernel}

In this appendix we provide the derivative estimates for Neumann
heat kernels which have been used in
Section~\ref{sec:bounded-domain} and in
Appendix~\ref{app:bd-local-proof}, and which in particular remain
uniform when the underlying domain is dilated.

\begin{lemma}\label{lem:neumann-kernel}
Let \(\Omega\subset\R^2\) be a bounded domain with smooth boundary.
\begin{itemize}
\item[i)]
There exist \(t_\Omega>0\) and \(K>0\) such that the Neumann heat
kernel \(G_\Omega\) of \(\Omega\) satisfies
\begin{equation}\label{eq:bd-neumann-kernel-derivatives}
 \big|\partial_t^kD_x^\alpha G_\Omega(t,x,z)\big|
 \le Kt^{-1-\frac{|\alpha|}2-k}e^{-\frac{|x-z|^2}{Kt}}
 \qquad\text{for all \(x,z\in\overline\Omega\) and }
 t\in(0,t_\Omega)
\end{equation}
whenever \((|\alpha|,k)\in\{(0,0),(1,0),(2,0),(0,1),(1,1)\}\), as
well as
\begin{equation}\label{eq:bd-neumann-kernel-mixed}
 \big|\nabla_x\nabla_zG_\Omega(t,x,z)\big|
 \le Kt^{-2}e^{-\frac{|x-z|^2}{Kt}}
 \qquad\text{for all \(x,z\in\overline\Omega\) and }
 t\in(0,t_\Omega).
\end{equation}
\item[ii)]
Let \((x_j)_{j\in\mathbb N}\subset\overline\Omega\) and
\((\lambda_j)_{j\in\mathbb N}\subset (0,1] \) be such that
\(\lambda_j\to0\) as \(j\to\infty\), and let
\(\Omega_j:=\lambda_j^{-1}\cdot(\Omega-x_j)\), \(j\in\mathbb N\).
Then for all \(T>0\) there exists \(j_0\in\mathbb N\) such that
whenever \(j\ge j_0\), the estimates in
\eqref{eq:bd-neumann-kernel-derivatives} and
\eqref{eq:bd-neumann-kernel-mixed} hold with \(\Omega\) replaced by
\(\Omega_j\), with the same constant \(K\), and for all
\(t\in(0,T)\). The same is true for images of \(\Omega_j\) under
rigid motions.
\end{itemize}
\end{lemma}

\begin{proof}
i)\quad
It is well-known~\cite{ChoulliKayserOuhabaz} that there exist
\(t_\Omega>0\) and \(k_1>0\) such that
\begin{equation}\label{eq:bd-neumann-gaussian}
 |G_\Omega(t,x,z)|\le k_1t^{-1}e^{-\frac{|x-z|^2}{k_1t}}
 \qquad\text{for all \(x,z\in\overline\Omega\) and }
 t\in(0,t_\Omega).
\end{equation}
To derive \eqref{eq:bd-neumann-kernel-derivatives} from this, we fix
\(z\in\overline\Omega\) and apply local parabolic estimates to
\(G_\Omega(\cdot,\cdot,z)\), which solves the homogeneous heat
equation under homogeneous Neumann boundary conditions. Indeed, on
a cylinder of radius comparable to \(\sqrt t\) around \((x,t)\)
which is contained in the time interval \([\frac t2,t]\),
\eqref{eq:bd-neumann-gaussian} yields \(k_2>0\) and \(k_3>0\) such
that
\[
 \sup\Big\{|G_\Omega(\sigma,x',z)|\ \Big|\
 x'\in\overline\Omega,\ |x'-x|\le k_2\sqrt t,\
 \sigma\in\big[\tfrac t2,t\big]\Big\}
 \le k_3t^{-1}e^{-\frac{|x-z|^2}{k_3t}},
\]
where if this cylinder intersects \(\partial\Omega\), we replace it
with a boundary cylinder centered at a nearby boundary point. After
flattening the boundary and dilating the cylinder to unit size, we
obtain a uniformly parabolic equation with smooth coefficients,
the local norms of which are bounded independently of \(x\) and
\(t\), because \(\Omega\) is fixed and smooth. The homogeneous local
parabolic estimates for one and two spatial derivatives and for one
time derivative thus provide the corresponding factors
\(t^{-\frac12}\) and \(t^{-1}\), and applying the first-order
spatial estimate to \(\partial_tG_\Omega\) on a smaller cylinder
yields the case \((|\alpha|,k)=(1,1)\). By symmetry of
\(G_\Omega\), the same estimates hold for derivatives with respect
to \(z\). The inequality in \eqref{eq:bd-neumann-kernel-mixed}
finally follows from the semigroup identity
\[
 \nabla_x\nabla_zG_\Omega(t,x,z)
 =\int_\Omega\nabla_xG_\Omega\big(\tfrac t2,x,w\big)\otimes
 \nabla_zG_\Omega\big(\tfrac t2,w,z\big)\dd w,
\]
since the product of the two first-order derivative bounds can be
integrated by extending the integral of the Gaussian majorant to
all of \(\R^2\), after possibly diminishing \(t_\Omega\) and
enlarging \(K\).

ii)\quad
Since
\[
 G_{\Omega_j}(\tau,y,z)
 =\lambda_j^2G_\Omega\big(\lambda_j^2\tau,
 x_j+\lambda_jy,x_j+\lambda_jz\big)
 \qquad\text{for all \(y,z\in\overline\Omega_j\) and }\tau>0,
\]
from \eqref{eq:bd-neumann-kernel-derivatives} we obtain that
\begin{align*}
 \big|\partial_\tau^kD_y^\alpha G_{\Omega_j}(\tau,y,z)\big|
 &\le K\lambda_j^{2+|\alpha|+2k}\cdot
 (\lambda_j^2\tau)^{-1-\frac{|\alpha|}2-k}
 e^{-\frac{\lambda_j^2|y-z|^2}{K\lambda_j^2\tau}}
 =K\tau^{-1-\frac{|\alpha|}2-k}e^{-\frac{|y-z|^2}{K\tau}}
\end{align*}
for all \(y,z\in\overline\Omega_j\) and any \(\tau>0\) fulfilling
\(\lambda_j^2\tau<t_\Omega\). As for each \(T>0\) we have
\(\lambda_j^2T\le t_\Omega\) for all sufficiently large \(j\), and
as the same computation applies to
\eqref{eq:bd-neumann-kernel-mixed} and is not affected by rigid
motions, this proves the claim.
\end{proof}
 
\subsection*{Acknowledgements}
\noindent J. Ahn is supported by NRF grant nos. RS-2024-00336346 and RS-2025-24523482.
K. Kang is supported by NRF grant nos. RS-2024-00336346 and RS-2024-00406821.
J. Lee is supported by NRF grant No. RS-2026-25472425.

\subsection*{Declaration of competing interest}
\noindent The authors have no competing interests to declare.

\subsection*{Data availability}
\noindent No data was used for the research described in the article.

\subsection*{Declaration of generative AI and AI-assisted technologies in the manuscript preparation process}
{\emergencystretch=1.5em
\noindent During the course of this research, the authors used ChatGPT (OpenAI) to explore possible proof strategies, including approaches to the bounded-domain problem and certain key estimates for the whole-plane problem, such as the logarithmic non-concentration estimate in Lemma~\ref{lem:ancient-log-concentration}. The tool also assisted in checking intermediate computations. All suggestions were critically examined, and the final mathematical arguments were independently verified by the authors, who take full responsibility for the results and the content of this manuscript.\par}

\end{document}